\documentclass[11pt]{amsart}
\usepackage[utf8]{inputenc} 
\usepackage[T1]{fontenc}    
\usepackage[backref=page]{hyperref}       
\usepackage{url}            
\usepackage{booktabs}       
\usepackage{amsfonts}       
\usepackage{nicefrac}       
\usepackage{microtype}      
\usepackage{enumerate}
\usepackage{tikz}
\usetikzlibrary{shapes.geometric}
\usepackage{tikz-3dplot}
\usepackage{wrapfig}
\tdplotsetmaincoords{70}{110} 

\usepackage{lineno}

\hypersetup{
  colorlinks   = true, 
  urlcolor     = teal, 
  linkcolor    = teal, 
  citecolor   = teal, 
  backref = page
}

\usepackage[color=teal!70!white, bordercolor=teal, textsize=tiny, obeyFinal]{todonotes}

\usepackage{marvosym}
\usepackage{amsmath}
\usepackage{amsgen}
\usepackage{amsbsy}
\usepackage{amsopn}
\usepackage{amsthm}
\usepackage{amscd}
\usepackage{amsfonts}
\usepackage{amssymb}
\usepackage{mathrsfs}
\usepackage[capitalize]{cleveref}

\usepackage{ifsym}

\usepackage[marginratio=1:1,height=8in,width=6in,tmargin=1.5in]{geometry}
\usepackage{tikz-cd}
\usepackage{epigraph}

\usepackage[usestackEOL]{stackengine}
\renewcommand{\epigraphsize}{\small}
\newcommand{\mytextformat}{\epigraphsize\itshape}
\newcommand{\mysourceformat}{\epigraphsize\scshape}

\let\originalepigraph\epigraph 
\renewcommand\epigraph[2]{%
  \setbox0=\hbox{\stackon{\textit{\mytextformat\Longstack{#1}}}%
    {\mysourceformat\scshape\Longstack{#2}}}%
  \ifdim\wd0>.8\linewidth\wd0=.8\linewidth\fi%
  \setlength{\epigraphwidth}{\wd0}%
  \originalepigraph{\textit{#1}}{\textsc{#2}}%
}

\usepackage{color}

\usepackage{graphicx}
\usepackage{comment}

\usepackage{latexsym}

\definecolor{lime}{HTML}{A6CE39}

\DeclareRobustCommand{\orcidicon}{%
    \begin{tikzpicture}
    \draw[lime, fill=lime] (0,0) 
    circle [radius=0.13 ] 
    node[white] {{\fontfamily{qag}\selectfont \tiny ID}};
    \draw[white, fill=white] (-0.08,0.095) 
    circle [radius=0.006];
    \end{tikzpicture}
    \hspace{-2mm}
}

\newtheorem{Theorem}{Theorem}
\newtheorem{Lemma}[Theorem]{Lemma}

\newtheorem{Proposition}[Theorem]{Proposition}

\newtheorem{Example}{Example}
\newtheorem{Remark}{Remark}

\newcommand{\abs}[1]{\left| #1 \right|}
\newcommand{\norm}[1]{\left\| #1 \right\|}
\newcommand{\inner}[1]{\left\langle #1 \right\rangle}

\newcommand{\grad}{\nabla}

\DeclareMathOperator{\Aut}{Aut}

\DeclareMathOperator{\NCD}{\mathsf{CD}}
\DeclareMathOperator{\RCD}{\mathsf{RCD}}

\DeclareMathOperator{\diam}{\mathrm{diam}}

\newcommand{\R}{\mathbf{R}}

\newcommand{\cout}[1]{}

\newcommand{\restr}{\mathbin{\raisebox{\depth}{\scalebox{1.5}{$\llcorner$}}}}

\renewcommand{\hat}{\widehat}

\newtheorem{MainTheorem}{Theorem}

\crefname{MainTheorem}{Theorem}{Theorems}
\Crefname{MainTheorem}{Theorem}{Theorems}
\crefname{Theorem}{Theorem}{Theorems}
\Crefname{Theorem}{Theorem}{Theorems}
\crefname{Corollary}{Corollary}{Corollaries}
\Crefname{Corollary}{Corollary}{Corollaries}
\crefname{Proposition}{Proposition}{Propositions}
\Crefname{Proposition}{Proposition}{Propositions}
\crefname{Lemma}{Lemma}{Lemmas}
\Crefname{Lemma}{Lemma}{Lemmas}
\crefname{lemma}{Lemma}{Lemmas}
\Crefname{lemma}{Lemma}{Lemmas}
\crefname{Definition}{Definition}{Definitions}
\Crefname{Definition}{Definition}{Definitions}
\crefname{Example}{Example}{Examples}
\Crefname{Example}{Example}{Examples}
\crefname{Remark}{Remark}{Remarks}
\Crefname{Remark}{Remark}{Remarks}
\crefname{appendix}{Appendix}{Appendices}
\Crefname{appendix}{Appendix}{Appendices}
\DeclareMathOperator{\Var}{Var}
\DeclareMathOperator{\conv}{conv}
\DeclareMathOperator{\aff}{aff}
\DeclareMathOperator{\relint}{relint}
\DeclareMathOperator{\dist}{dist}

\begin{document}

\title[Canonical midspheres, distortion, and polyhedral spectra]{Canonical midsphere realizations, packing \\ distortion, and spectral geometry of polyhedral graphs}

\author[P. Su\'arez-Serrato]{P. Su\'arez-Serrato\href{https://orcid.org/0000-0002-1138-0921}{\orcidicon} \\  \today}

\address{University of California, Santa Barbara, Anisq'Oyo - Isla Vista, California}

\address{{\it on leave from:} Instituto de Matem\'aticas, Universidad Nacional Aut\'onoma de M\'exico UNAM, Mexico Tenochtitlan}


\begin{abstract}
We analyze the centered canonical midsphere realization of a planar three-connected graph and determine how its circle-packing geometry controls vertex degrees, circumradius, combinatorial distortion, and random-walk spectra.
Using primal and dual spherical cap packings together with an explicit Fibonacci transfer of the Ring Lemma, we prove that bounded maximum degree alone uniformly bounds the canonical circumradius of every planar three-connected triangulation, removing circumradius assumptions from edgewise conductance comparability and conformal Poincar\'e inequalities.
We establish two-sided combinatorial bounds on the logarithm of packing distortion via the conformal modulus of nested separating cycles below and graph diameter above, show that distortion controls simple random-walk spectral gaps relative to canonical paths, and exhibit sharp bipyramid, stacked-antiprism, and antiprism-tentacle families.
We conclude with exact algebraic canonical realizations of the first geodesic icosahedron and all stacked triangular antiprisms, interval-certified higher geodesic realizations, uniform acuteness of subdivided icosahedra, and intrinsic boundary diameters of regular hypercubes, cross-polytopes, and simplices.
\end{abstract}

\maketitle

\section{Introduction}\label{sec:intro}

Convex polyhedra live at the intersection of geometry, combinatorics, and analysis.
From the seminal study of regular solids, to Schlegel's polyhedral projections \cite{Schlegel:1886}, and Steinitz's characterization of three-dimensional polyhedral graphs \cite{Steinitz:1922}, the subject has grown into two rich modern traditions.
In discrete linear optimization, Dantzig's simplex method \cite{Dantzig:63} walks along vertices and edges of high-dimensional polytopes, motivating worst-case diameter questions \cite{Klee-Minty:72, Kalai:04, Santos:12} alongside circle-packing eigenvalue bounds \cite{Rodin-Sullivan:87, Spielman-Teng:07, Kelner:06, Kelner-Lee-Price-Teng:11}.
In probability and theoretical computer science, closely related random walks on polytopal skeletons drive canonical-path, expansion, and spectral mixing analyses \cite{Diaconis-Stroock:91, Mihail:89, Kaibel:04, Leroux-Rademacher:24, Anari-Liu-OveisGharan-Vinzant:24}.
From the perspective of synthetic metric geometry, Alexandrov's intrinsic theory of convex surfaces \cite{Buyalo:76, Burago-Burago-Ivanov:01, Alexandrov:05} show that every convex polytope boundary behaves globally like a non-negatively curved space, notwithstanding its flat facets and sharp ridges.
Sharp spectral comparison on non-negatively curved Alexandrov spaces \cite{Qian-Zhang-Zhu:13, Cavalletti-Mondino:17} and discrete Laplace--Beltrami operators on polyhedral surfaces \cite{Dziuk:88, Pinkall-Polthier:93, Bobenko-Springborn:07} connect this intrinsic curvature directly to finite-element eigenvalues on triangulated boundaries.

This convergence invites two natural quantitative questions mixing discrete geometry and spectral graph theory.
First, how much of the continuous non-negative boundary curvature and Laplace--Beltrami spectral geometry of a convex polyhedron survives when we pass to its vertex-edge graph via a canonical midsphere realization?
Second, how does the unevenness of the canonical circle packing depend on graph combinatorics, and when does packing distortion create genuinely discrete obstructions to random-walk mixing?
Paired with conforming finite-element transfer, explicit Ring-Lemma estimates \cite{Hansen:88, Aharonov:97}, and spherical isoperimetry \cite{Osserman:78}, Springborn's centered canonical midsphere realization \cite{Springborn:05} lets us answer both questions quantitatively without ambient coordinate ambiguity.
\begin{wrapfigure}{r}{0.35\textwidth}
    \centering
    \includegraphics[width=\linewidth]{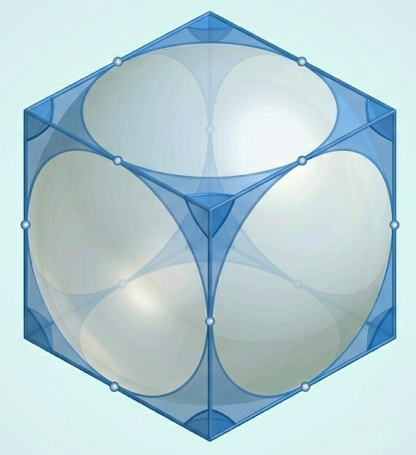}
    \label{fig:cube-midsphere}
\end{wrapfigure}

To formulate our setup from \Cref{subsec:polytope-alexandrov}, fix an ambient integer dimension $d \ge 3$ and a full-dimensional compact convex polytope $P$ in Euclidean space $\R^d$.
Its vertex-edge $1$-skeleton graph $G = G(P) = (V, E)$ has vertex count $N_V := \abs{V}$, maximum vertex degree $\delta_{\max}$, and combinatorial graph diameter $\Delta = \Delta(P)$ (\Cref{subsec:polytope-alexandrov}).
We equip the polytope boundary $\partial P$ with its intrinsic shortest-path metric $d_{\partial P}$, intrinsic boundary diameter $D_{\partial P}$, and normalized surface probability measure $\mu$ (\Cref{subsec:polytope-alexandrov}).
By Buyalo \cite{Buyalo:76} and Burago, Burago, and Ivanov \cite{Burago-Burago-Ivanov:01}, the intrinsic boundary $(\partial P, d_{\partial P})$ is a compact non-branching Alexandrov space of dimension $d - 1$ and curvature at least $0$ (\Cref{thm:boundary-alexandrov-cd}).
Consequently, the theorems of Petrunin \cite{Petrunin:11}, Zhang and Zhu \cite{Zhang-Zhu:10}, Qian, Zhang, and Zhu \cite{Qian-Zhang-Zhu:13}, and Cavalletti and Mondino \cite{Cavalletti-Mondino:17} imply the sharp continuum spectral lower bound $\lambda_1(\partial P) \ge \pi^2 / D_{\partial P}^2$ (\Cref{thm:boundary-alexandrov-cd,subsec:surface-fem}).
On any finite intrinsic Euclidean triangulation $\mathcal{T}$ of a polyhedral surface $\partial P \subset \R^3$, \Cref{prop:surface-spectral-transfer} transfers this continuum bound without loss to the piecewise-linear conforming finite-element first eigenvalue $\lambda_1^{P_1}(\mathcal{T})$.
It also controls the mass-lumped cotangent Rayleigh quotient $\lambda_1^{\mathrm{cot}}(\mathcal{T})$ with factor $1 / 4$.
In this setting Bobenko and Springborn \cite{Bobenko-Springborn:07} provide non-negative intrinsic Delaunay edge weights (\Cref{subsec:surface-fem}).

In dimension three, canonical midsphere realizations remove all coordinate ambiguity.
Building on Steinitz \cite{Steinitz:1922}, the circle-packing midsphere theorems of Schramm \cite{Schramm:92}, Brightwell and Scheinerman \cite{Brightwell-Scheinerman:93}, and Springborn \cite{Springborn:05} construct a canonical polyhedron $P_{\mathrm{can}}(G) \subset \R^3$ for every planar $3$-connected graph $G = (V, E)$ with $N_V \ge 4$.
Its edges are all tangent to the unit midsphere $S^2(0, 1)$ at tangency points summing to zero, making $P_{\mathrm{can}}(G)$ unique up to orthogonal transformations (\Cref{sec:canonical-midspheres}).
Each vertex $v \in V$ determines a tangent length $t_v := \sqrt{\norm{v}_2^2 - 1} > 0$, a primal spherical vertex cap $\mathcal{V}_v \subset S^2(0, 1)$ of angular radius $\alpha_v := \arctan t_v \in (0, \pi / 2)$, the canonical Euclidean circumradius $R_{\mathrm{can}}(G) := \max_{v \in V} \norm{v}_2$, the canonical intrinsic boundary diameter $D_{\mathrm{can}}(G) := D_{\partial P_{\mathrm{can}}(G)}$, and the tangent-length packing-distortion ratio $\tau(G) := t_{\max}(G) / t_{\min}(G)$ (\Cref{sec:canonical-midspheres}).
\begin{wrapfigure}{r}{0.35\textwidth}
    \centering
    \includegraphics[width=\linewidth]{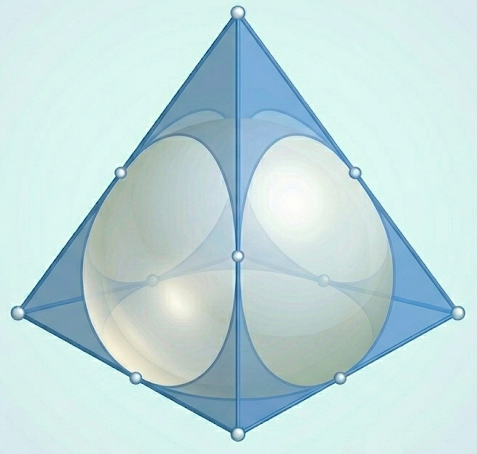}
    \label{fig:tetra-midsphere}
\end{wrapfigure}

Our first main result, \Cref{thm:canonical-midsphere-ring-circumradius} in \Cref{sec:canonical-midspheres}, establishes universal cap-packing inequalities, an explicit spherical Ring Lemma, and uniform circumradius control under bounded degree.
Disjointness of the open primal spherical caps $\{\mathcal{V}_v^\circ\}_{v \in V}$ bounds the maximum degree by 
$\delta_{\max} < \pi / \arcsin((1 + \tau(G))^{-1}) < \pi(1 + \tau(G))$,
 the minimum tangent length by $t_{\min}(G)^2 \le 12 / N_V$, and the circumradius (\Cref{thm:canonical-midsphere-ring-circumradius}) by: $$R_{\mathrm{can}}(G)^2 \le 1 + 12\tau(G)^2 / N_V$$

In the case of triangulations, dual facet-cap covering arguments imply the companion bounds (\Cref{thm:canonical-midsphere-ring-circumradius}) $$t_{\max}(G)^2 \ge 12 / (7 N_V - 8),\quad  \text{and} \quad \sum_{v \in V} t_v^2 \ge 12 / (3 + 2\delta_{\max}).$$
 
Mapping a vertex neighborhood to the upper half-plane via a Cayley transform and inverting into the sharp Euclidean Ring Lemma of Hansen \cite{Hansen:88} and Aharonov \cite{Aharonov:97} produces an explicit Fibonacci ratio bound $\kappa_{\mathrm{ring}}(\delta_0, R_0)$ for adjacent tangent lengths (\Cref{thm:canonical-midsphere-ring-circumradius}).

Combining that explicit Ring Lemma with Springborn's tangency-centroid balancing proves that bounded maximum degree $\delta_{\max} \le \delta_0$ alone implies an explicit uniform circumradius bound $R_{\mathrm{can}}(G) \le R_{\max}(\delta_0)$ on every planar $3$-connected triangulation.
Consequently, no prior circumradius hypothesis is needed in the spherical Ring Lemma (\Cref{thm:canonical-midsphere-ring-circumradius}).

Our second main result, \Cref{thm:combinatorial-log-tau} in \Cref{subsec:combinatorial-tau}, develops a two-sided combinatorial theory for the logarithm of packing distortion $\log\tau(G)$.
For any simple cycle $C$ in $G$, the great-circle cycle polygon $\Gamma(C)$ lies inside $\bigcup_{u \in V(C)} \mathcal{V}_u$ and strictly separates all remaining open primal caps into complementary spherical domains (\Cref{lem:cycle-cap-isoperimetric}).
Applying the spherical isoperimetric inequality \cite{Osserman:78, Burago-Zalgaller:88} along any nested family $C_1, \dots, C_m$ ($m \ge 3$) of pairwise vertex-disjoint simple cycles forces geometric area contraction across layers and establishes the conformal-modulus lower bound
\[
\log\tau(G)
\ge \frac{1}{4}\sum_{r=2}^{m-1}\log\!\left(1 + \frac{4}{\abs{C_r}}\right)
- \frac{1}{2}\log\!\left(\frac{7 N_V - 8}{3}\right)
\]
for every planar $3$-connected triangulation $G$ (\Cref{thm:combinatorial-log-tau}).
In the opposite direction, telescoping the unconditional bounded-degree Ring Lemma along a shortest graph path furnishes the upper bound $\log\tau(G) \le \Delta(G)\log\kappa_{\mathrm{ring}}(\delta_0)$ (\Cref{thm:combinatorial-log-tau}).
Both bounds match up to constant factors on stacked triangular antiprisms $A_L$ with $\log\tau(A_L) = \Theta(L)$ and on antiprism-tentacle triangulations $H_{n, n}$ with $\log\tau(H_{n, n}) = \Theta(\sqrt{N_V})$, whereas on concentric grid subdivisions the harmonic sum $\sum_{r=1}^n r^{-1}$ cancels $\log N_V$ (\Cref{thm:combinatorial-log-tau,ex:canonical-bipyramid-and-antiprism}).

Our third main result, \Cref{thm:canonical-spectral-bounds} in \Cref{subsec:spectral-bounds}, translates these canonical midsphere bounds into realization-independent spectral geometry on $G$.
Pairing planar-slice perimeter control $D_{\mathrm{can}}(G) \le \pi R_{\mathrm{can}}(G)$ (\Cref{lem:planar-slice-diameter}) and conforming $P_1$ transfer (\Cref{prop:surface-spectral-transfer}) with the circle-packing upper bounds of Spielman and Teng \cite{Spielman-Teng:07} and Kelner \cite{Kelner:06} frames the canonical Delaunay, weighted-skeleton, and simple random-walk spectral gaps (\Cref{thm:canonical-spectral-bounds}).
On every planar $3$-connected triangulation with $N_V \ge 4$, the simple random-walk spectral gap $\gamma(K_{\mathrm{RW}}(G))$ obeys
\[
\gamma\bigl(K_{\mathrm{RW}}(G)\bigr)
\ge \frac{3}{(7 N_V - 8)\,\tau(G)^3\bigl(1 + 12\tau(G)^2 / N_V\bigr)}
\]
(\Cref{thm:canonical-spectral-bounds}).
As analyzed in \Cref{rem:diaconis-stroock-comparison}, this estimate improves asymptotically upon the Diaconis--Stroock canonical-path bound $(\abs{E}\Delta)^{-1}$ \cite{Diaconis-Stroock:91} throughout the moderate-distortion regime $\tau(G) \ll \Delta^{1/3}$, corresponding to $\tau(G) \ll N_V^{1/6}$ on quasi-uniform triangulations, and achieves optimal inverse-vertex scaling $\Theta_{\tau_0}(N_V^{-1})$ whenever $\tau(G) \le \tau_0$.
Under bounded degree $\delta_{\max} \le \delta_0$ alone, with no circumradius hypothesis, \Cref{thm:canonical-spectral-bounds} establishes explicit edgewise conductance comparability and a conformal Poincar\'e inequality for the squared-tangent conformal probability measure $\mu_{\mathrm{conf}}(\{v\}) \propto t_v^2$.
In \Cref{ex:canonical-bipyramid-and-antiprism}, unbounded-degree bipyramids $B_q$ obstruct the canonical finite-element-to-walk transfer, bounded-degree stacked antiprisms $A_L$ obstruct inverse-vertex mixing via exponential distortion at bounded circumradius, and antiprism-tentacle triangulations $H_{n, s}$ prove that bounded distortion $\tau(G)$ is sufficient yet not necessary for $\Theta(N_V^{-1})$ mixing.

In \Cref{sec:exact-realizations}, we construct explicit canonical realizations and acute spherical subdivisions.
We construct an exact closed-form realization $P_{\mathrm{can}}(A_L)$ over $\mathbf{Q}(\sqrt{2}, \sqrt{3})$ for every $L \ge 3$ with an algebraic supporting-hyperplane certificate of outer convexity and face structure (\Cref{prop:canonical-AL-witness}), an exact $42$-vertex realization $P_{\mathrm{can}}(I_1)$ over $\mathbf{Q}(\sqrt{5})$ (\Cref{prop:canonical-I1-witness}), and Krawczyk interval-certified realizations $P_{\mathrm{can}}(I_2)$ and $P_{\mathrm{can}}(I_3)$ (\Cref{prop:canonical-I2-I3-interval}).
We also prove facet coincidence and uniform strict acuteness for all dyadic geodesic icosahedra $I_k$ (\Cref{lem:geodesic-icosahedron-acuteness}), contrasting this with the asymptotic right-angle degeneration of dyadic geodesic octahedra $O_k$ at degree-$4$ vertices (\Cref{rem:octahedron-subdivision-degeneration}).
In \Cref{sec:intrinsic-diameters}, we determine exact intrinsic boundary diameters for all hypercubes $Q_d$, the $3$-cross-polytope $\beta_3$, and the regular $3$-simplex $T_3$, together with explicit unfolding brackets for $\beta_d$ and $T_d$ in dimensions $d \ge 4$ (\Cref{thm:regular-intrinsic-diameters,rem:open-intrinsic-diameters}).
Finally, \Cref{sec:literature-open} places our results alongside metric uniformization \cite{Kelner-Lee-Price-Teng:11}, discrete Laplace--Beltrami operators, and polytopal expansion and diameter literature \cite{Kaibel:04, Leroux-Rademacher:24, Bonifas:14, Dadush-Hahnle:16, Narayanan-Shah-Srivastava:24, Bonnet:26}.

The paper is organized as follows.
\Cref{sec:preliminaries} covers polyhedral boundary preliminaries and conforming surface transfer, \Cref{sec:canonical-midspheres} treats canonical midspheres, the explicit Ring Lemma, and bounded circumradius, and \Cref{sec:combinatorial-tau-spectral} develops combinatorial $\log\tau(G)$ theory and spectral bounds.
\Cref{sec:exact-realizations} constructs exact realizations and proves geodesic acuteness, \Cref{sec:intrinsic-diameters} computes intrinsic diameters of regular polytopes, and \Cref{sec:literature-open} collects literature comparisons and open problems.

\subsection*{Creative Statement}
This paper was motivated by a question posed to the author by Jes\'us de Loera in the winter of 2024, and the work on this manuscript started then.
After 5 different versions written by hand (some which have grown into different independent projects), the current paper is the outcome of successive iterations of reviews of an earlier draft, relying on help by Gemini models Argon, Carbon and Neon to improve details and presentation, and getting them refereed by Claude Opus 5.5. 
This methodology, ping-ponging between models, for 7 consecutive rounds, ended in the current version. 
The human author then revised, and verified the contents, taking complete responsibility for all contents here.
Moreover, an extensive Lean formalisation, that includes results from previous versions, is available\footnote{https://github.com/psuarezserrato/PositiveRoughRicci-Polytopes}.

\section{Polyhedral boundaries and conforming surface spectral transfer}\label{sec:preliminaries}

We record our notation for convex polytopes, intrinsic boundary Alexandrov geometry, and classical planar-slice diameter bounds in \Cref{subsec:polytope-alexandrov}.
We then establish the $2$-dimensional conforming $P_1$ finite-element and intrinsic Delaunay spectral transfer needed for canonical $3$-polytopes in \Cref{subsec:surface-fem}.

\subsection{Convex polytopes and their Alex\-an\-drov boundary}\label{subsec:polytope-alexandrov}

Throughout the paper, let $P \subset \R^d$ with $d \ge 3$ be a full-dimensional compact convex $d$-polytope, whose boundary $\partial P$ has Hausdorff dimension $d - 1 \ge 2$.
Write $V = V(P)$ with $N_V := \abs{V}$ for the vertex set, $E = E(P)$ for the edge set, $\mathcal{F}(P)$ with $n_{\mathcal{F}} := \abs{\mathcal{F}(P)}$ for the facet set, and $\delta_{\max} :=\allowbreak \max_{v \in V} \deg_G(v)$ for the maximum vertex degree.
The \textbf{$1$-skeleton} $G = G(P) = (V, E)$ carries the combinatorial graph distance $d_G(u, v)$ and combinatorial diameter $\Delta = \Delta(P) :=\allowbreak \max_{u, v \in V} d_G(u, v)$.
By radial projection onto a circumscribing $(d - 1)$-sphere followed by stereographic projection from a point avoiding the projected $1$-skeleton, $G(P)$ embeds topologically into $\R^{d-1}$ without edge crossings, following Schlegel \cite{Schlegel:1886} and Ziegler \cite[Chapter~5]{Ziegler:95}.

Equip $\partial P$ with its \textbf{intrinsic geodesic metric} $d_{\partial P}(x, y)$, defined as the infimum of Euclidean lengths of rectifiable curves in $\partial P$ joining $x$ to $y$, and with its normalized probability measure $$\mu :=\allowbreak \mathcal{H}^{d-1}(\partial P)^{-1}\,\allowbreak\mathcal{H}^{d-1} \restr \partial P.$$
Write $D_{\partial P} := \diam(\partial P, d_{\partial P})$ for the intrinsic boundary diameter and $D_V := \diam(V, d_{\partial P}) \le D_{\partial P}$ for the intrinsic vertex diameter.
Let $\ell_{\min} := \min_{e \in E} \norm{e}_2$ and $\ell_{\max} := \max_{e \in E} \norm{e}_2$ denote the extremal Euclidean edge lengths, and let $d_G^{\mathrm{path}}$ denote the Euclidean-weighted shortest-path metric on $G(P)$; immediately $\ell_{\min}\Delta(P) \le \diam(V, d_G^{\mathrm{path}})$.

\begin{Theorem}[Alexandrov structure and continuum spectral gap of $\partial P$]\label{thm:boundary-alexandrov-cd}
Let $P \subset \R^d$ with $d \ge 3$ be a full-dimensional compact convex $d$-polytope.
\begin{enumerate}
\item The intrinsic boundary $(\partial P, d_{\partial P})$ is a compact, non-branching, $(d - 1)$-dimensional Alexandrov space of curvature at least $0$, and $(\partial P, d_{\partial P}, \mu)$ satisfies the synthetic curvature-dimension conditions $\NCD(0, d - 1)$ and $\RCD(0, d - 1)$.
\item The continuum Laplace--Beltrami spectral gap
\begin{multline*}
\lambda_1(\partial P) = \lambda_1(\partial P, d_{\partial P}, \mu) \\
:= \inf\left\{ \frac{\int_{\partial P} \abs{\grad u}^2\,d\mu}{\int_{\partial P} u^2\,d\mu} : u \in \mathrm{Lip}(\partial P) \setminus \{0\},\; \int_{\partial P} u\,d\mu = 0 \right\},
\end{multline*}
where the local Lipschitz slope is defined by
\[
\abs{\grad u}(x) := \limsup_{y \to x} \frac{\abs{u(y) - u(x)}}{d_{\partial P}(y, x)},
\]
satisfies the sharp lower bound
\begin{equation}\label{eq:continuum-alexandrov-gap}
\lambda_1(\partial P, d_{\partial P}, \mu) \ge \frac{\pi^2}{D_{\partial P}^2}.
\end{equation}
\end{enumerate}
\end{Theorem}

\begin{proof}
Because $P \subset \R^d$ has non-empty interior and $d \ge 3$, Buyalo \cite{Buyalo:76} and Theorem~10.2.6 of Burago, Burago, and Ivanov \cite{Burago-Burago-Ivanov:01} show that $(\partial P, d_{\partial P})$ is a $(d - 1)$-dimensional Alexandrov space of curvature at least $0$; see also Alexandrov \cite{Alexandrov:05} for three-dimensional polyhedra.
Global non-branching follows from Section~10.1.2 and Theorem~10.3.1 of \cite{Burago-Burago-Ivanov:01}.
Theorems of Petrunin \cite{Petrunin:11} and Zhang and Zhu \cite{Zhang-Zhu:10} then establish $\NCD(0, d - 1)$ on $(\partial P, d_{\partial P}, \mu)$, while Kuwae, Machigashira, and Shioya \cite{Kuwae-Machigashira-Shioya:01} and Gigli, Kuwada, and Ohta \cite{Gigli-Kuwada-Ohta:13} identify the Dirichlet energy with the local Lipschitz slope and upgrade $\NCD(0, d - 1)$ to $\RCD(0, d - 1)$.
Finally, Theorem~1.2 of Qian, Zhang, and Zhu \cite{Qian-Zhang-Zhu:13} and Theorem~1.4 of Cavalletti and Mondino \cite{Cavalletti-Mondino:17} imply \Cref{eq:continuum-alexandrov-gap}.
\end{proof}

We next recall the classical planar-slice upper bound relating intrinsic boundary diameter to circumradius (compare with Schneider \cite[Section~5.3]{Schneider:14}).

\begin{Lemma}[Classical planar-slice boundary diameter bound]\label{lem:planar-slice-diameter}
Let $P \subset \R^d$ with $d \ge 3$ be a compact convex $d$-polytope contained in a closed Euclidean ball $B^d(x_0, R_{\mathrm{out}}(P))$.
Then its intrinsic boundary diameter obeys
\begin{equation}\label{eq:cauchy-planar-slice}
D_{\partial P} \le \pi\, R_{\mathrm{out}}(P).
\end{equation}
\end{Lemma}

\begin{proof}
Fix distinct points $x, y \in \partial P$ and choose an affine $2$-plane $\Pi \subset \R^d$ passing through $x$, $y$, and an interior point of $P$.
Then $Q_\Pi := P \cap \Pi$ is a compact convex polygon contained in the planar disk $B^d(x_0, R_{\mathrm{out}}(P)) \cap \Pi$ of radius at most $R_{\mathrm{out}}(P)$, with $x, y \in \partial_{\mathrm{rel}} Q_\Pi \subset \partial P$.
By planar perimeter monotonicity for nested convex bodies in Schneider \cite[Section~5.3]{Schneider:14}, the relative boundary $\partial_{\mathrm{rel}} Q_\Pi$ has length at most $2\pi R_{\mathrm{out}}(P)$.
Taking the shorter of the two boundary arcs between $x$ and $y$ proves \Cref{eq:cauchy-planar-slice}.
\end{proof}

\subsection{Conforming $P_1$ and intrinsic Delaunay transfer on polyhedral surfaces}\label{subsec:surface-fem}

We now specialize to convex $3$-polytopes $P \subset \R^3$ and summarize the exact triangle mass-lumping and conforming spectral transfer from $(\partial P, d_{\partial P}, \mu)$ to intrinsic triangulations and the $1$-skeleton $G(P)$.
We begin with the elementary barycentric identities on a single Euclidean triangle.
Let $\aff(\sigma) := \bigl\{\sum_{i=0}^{2} \lambda_i v_i : \lambda_0, \lambda_1, \lambda_2 \in \R,\; \sum_{i=0}^{2} \lambda_i = 1\bigr\}$ denote the affine hull of $\sigma$.

\begin{Lemma}[Triangle finite-element mass, lumping, and gradient identities]\label{lem:triangle-fem-identities}
Let $\sigma = \conv(v_0, v_1, v_2) \subset \R^3$ be a non-degenerate Euclidean triangle with barycentric coordinates $\beta_0, \beta_1, \beta_2 \colon \sigma \to [0, 1]$, interior angles $\alpha_0, \alpha_1, \alpha_2$, and altitudes $a_i(\sigma) > 0$ from $v_i$ to its opposite side.
For $g \colon \{v_0, v_1, v_2\} \to \R$, write $g_i := g(v_i)$ and $\tilde{g} := \sum_{i=0}^2 g_i \beta_i$.
\begin{enumerate}
\item Then $\int_\sigma \tilde{g}\,d\mathcal{H}^2 = \frac{\mathcal{H}^2(\sigma)}{3}(g_0 + g_1 + g_2)$,
\[
\int_\sigma \tilde{g}^2\,d\mathcal{H}^2
= \frac{\mathcal{H}^2(\sigma)}{12}\!\left(\sum_{i=0}^2 g_i^2 + \Bigl(\sum_{i=0}^2 g_i\Bigr)^2\right)
\ge \frac{\mathcal{H}^2(\sigma)}{12}\sum_{i=0}^2 g_i^2,
\]
and the following identity holds true
\begin{equation}\label{eq:mass-lumping-identity}
\frac{1}{3}\sum_{i=0}^2 g_i^2
- \frac{1}{12}\!\left(\sum_{i=0}^2 g_i^2 + \Bigl(\sum_{i=0}^2 g_i\Bigr)^2\right)
= \frac{1}{12}\sum_{0 \le i < j \le 2} (g_i - g_j)^2.
\end{equation}
\item Let $$\aff(\sigma) := \bigl\{\sum_{i=0}^{2} \lambda_i v_i : \lambda_0, \lambda_1, \lambda_2 \in \R,\; \sum_{i=0}^{2} \lambda_i = 1\bigr\}$$ denote the affine hull of $\sigma$. 
On $\aff(\sigma)$, $\norm{\grad \beta_i}_2 = a_i(\sigma)^{-1}$, while $$-\mathcal{H}^2(\sigma)\inner{\grad \beta_i, \grad \beta_j} = \frac{1}{2}\cot\alpha_k$$ for distinct $\{i, j, k\} = \{0, 1, 2\}$.

Hence the Dirichlet energy satisfies the next exact cotangent identity
\begin{equation}\label{eq:simplex-exact-stiffness}
\mathcal{H}^2(\sigma)\,\norm{\grad \tilde{g}}_2^2
= \sum_{0 \le i < j \le 2} \frac{1}{2}\cot(\alpha_{ij})\,(g_i - g_j)^2.
\end{equation}
Here $\alpha_{ij}$ is the angle opposite side $v_i v_j$, together with the altitude upper bound
\begin{equation}\label{eq:simplex-altitude-bound}
\norm{\grad \tilde{g}}_2^2
\le \frac{1}{3}\left(\sum_{i=0}^2 a_i(\sigma)^{-2}\right) \sum_{0 \le i < j \le 2} (g_i - g_j)^2.
\end{equation}
\end{enumerate}
\end{Lemma}

\begin{proof}
Pulling back to the standard $2$-simplex $$\{(t_1, t_2) \in [0, 1]^2 : t_1 + t_2 \le 1\}$$ with constant Jacobian $2\mathcal{H}^2(\sigma)$ evaluates $\int_\sigma \beta_i\,d\mathcal{H}^2 = \frac{1}{3}\mathcal{H}^2(\sigma)$ and $$\int_\sigma \beta_i \beta_j\,d\mathcal{H}^2 = \frac{1 + \delta_{ij}}{12}\mathcal{H}^2(\sigma).$$
Expanding $$\sum_{0 \le i < j \le 2}(g_i - g_j)^2 = 3\sum_{i=0}^2 g_i^2 - (\sum_{i=0}^2 g_i)^2$$ and dividing by $12$ establishes \Cref{eq:mass-lumping-identity} and Part~(1).

For Part~(2), let $n_i$ be the outward unit normal in $\aff(\sigma)$ to the side opposite $v_i$.
Then $\grad \beta_i = -n_i / a_i(\sigma)$ has norm $a_i(\sigma)^{-1}$, and for distinct $i, j, k$ the inward angle between $-n_i$ and $-n_j$ equals $\pi - \alpha_k$, therefore $$-\inner{\grad \beta_i, \grad \beta_j} = \frac{\cos\alpha_k}{a_i a_j} = \frac{\cot\alpha_k}{2\mathcal{H}^2(\sigma)}.$$
Because $\sum_{j=0}^2 \grad \beta_j = 0$, expanding $\norm{\sum_{i=0}^2 g_i \grad \beta_i}_2^2$ establishes \Cref{eq:simplex-exact-stiffness}.
Finally, writing $\bar{g} := \frac{1}{3}(g_0 + g_1 + g_2)$ and applying Cauchy--Schwarz to $\grad \tilde{g} = \sum_{i=0}^2 (g_i - \bar{g})\grad \beta_i$ together with $\sum_{i=0}^2 (g_i - \bar{g})^2 = \frac{1}{3}\sum_{i < j}(g_i - g_j)^2$ proves \Cref{eq:simplex-altitude-bound}.
\end{proof}

Following Bobenko and Springborn \cite{Bobenko-Springborn:07}, a \textbf{finite intrinsic Euclidean triangulation} or \textbf{$\Delta$-complex} $\mathcal{T}$ of $(\partial P, d_{\partial P})$ is a finite cover $\partial P = \bigcup_{\sigma \in \mathcal{T}} \sigma$ by closed Euclidean triangles whose disjoint open interiors $\sigma^\circ$ have full $\mu$-measure.
Each cell $\sigma \in \mathcal{T}$ carries a reference triangle $\hat{\sigma} = \conv(\hat{v}_0, \hat{v}_1, \hat{v}_2) \subset \R^2$ and a continuous map $\iota_\sigma \colon \hat{\sigma} \to \sigma$ restricting to a local isometry $\hat{\sigma}^\circ \to (\sigma^\circ, d_{\partial P})$ with isometric edge gluings.
Write $V(\mathcal{T})$ for the vertex set, $E(\mathcal{T})$ for the developed $1$-cells, and $L_T(\mathcal{T}) := \max_{\sigma \in \mathcal{T}} \max_{i < j} \norm{\hat{v}_i - \hat{v}_j}_2$ for the maximum intrinsic edge length.

For $f \colon V(\mathcal{T}) \to \R$, define its piecewise-affine extension $\tilde{f}$ on each $\sigma \in \mathcal{T}$ by $\tilde{f}(\iota_\sigma(\hat{x})) := \sum_{i=0}^2 f(\iota_\sigma(\hat{v}_i))\hat{\beta}_i(\hat{x})$.
Isometric edge gluings make $\tilde{f}$ continuous on $\partial P$; along any unit-speed $d_{\partial P}$-geodesic, finiteness of $\mathcal{T}$ implies that $\tilde{f}$ is $L$-Lipschitz with $L := \max_{\sigma \in \mathcal{T}} \norm{\grad(\tilde{f} \circ \iota_\sigma)}_2$, and local isometry on each $\sigma^\circ$ identifies $\abs{\grad \tilde{f}} = \norm{\grad(\tilde{f} \circ \iota_\sigma)}_2$ $\mu$-almost everywhere.
Set $\mathcal{M}^{\mathcal{T}}(f) := \int_{\partial P} \tilde{f}^2\,d\mu$, define the barycentric vertex probability measure
\[
m_{\mathrm{bar}}^{\mathcal{T}}(\{v\})
:= \frac{1}{3\,\mathcal{H}^2(\partial P)} \sum_{\sigma \in \mathcal{T}} \sum_{i : \iota_\sigma(\hat{v}_i) = v} \mathcal{H}^2(\hat{\sigma}),
\]
and following Dziuk \cite{Dziuk:88} and Pinkall and Polthier \cite{Pinkall-Polthier:93}, define the conforming $P_1$ Dirichlet energy
\begin{equation}\label{eq:p1-dirichlet-cotan}
\mathcal{E}_{P_1}^{\mathcal{T}}(f)
:= \int_{\partial P} \abs{\grad \tilde{f}}^2\,d\mu
= \sum_{e \in E(\mathcal{T})} w_e^{\mathrm{cot}}(\mathcal{T})\bigl(f(e_+) - f(e_-)\bigr)^2,
\end{equation}
where $w_e^{\mathrm{cot}}(\mathcal{T}) := \frac{1}{2\mathcal{H}^2(\partial P)}\sum_{\sigma \ni e}\cot(\alpha_{\sigma, e})$ sums half-cotangents of opposite angles and parallel developed edges aggregate into $W_{uv}^{\mathrm{cot}}(\mathcal{T}) := \sum_{e \sim \{u, v\}} w_e^{\mathrm{cot}}(\mathcal{T})$.
Write $\lambda_1^{P_1}(\mathcal{T})$ for the minimum of $\mathcal{E}_{P_1}^{\mathcal{T}}(f) / \mathcal{M}^{\mathcal{T}}(f)$ over non-zero $f \colon V(\mathcal{T}) \to \R$ of $m_{\mathrm{bar}}^{\mathcal{T}}$-mean zero, and write $\lambda_1^{\mathrm{cot}}(\mathcal{T})$ for the minimum of $\mathcal{E}_{P_1}^{\mathcal{T}}(f) / \Var_{m_{\mathrm{bar}}^{\mathcal{T}}}(f)$ over non-constant $f$.

For positive symmetric conductances $c = (c_{uv})_{\{u, v\} \in E}$ and a positive probability measure $m_{\mathrm{bar}}$ on $V$, set
\[
\lambda_1(G, c, m_{\mathrm{bar}})
:= \min_{f \text{ non-constant}} \frac{\sum_{\{u, v\} \in E} c_{uv}\bigl(f(u) - f(v)\bigr)^2}{\Var_{m_{\mathrm{bar}}}(f)}.
\]
Define the maximum weighted degree ratio and reversible Markov kernel by
\begin{align*}
M_{\mathrm{deg}}(P, c, m_{\mathrm{bar}}) &:= \max_{u \in V} \frac{1}{m_{\mathrm{bar}}(\{u\})}\sum_{v \sim u} c_{uv}, \\
K_{\mathrm{std}}(u, v) &:= \frac{c_{uv}}{M_{\mathrm{deg}}\,m_{\mathrm{bar}}(\{u\})} \qquad (u \sim v),
\end{align*}
with holding probability $K_{\mathrm{std}}(u, u) := 1 - \sum_{v \sim u} K_{\mathrm{std}}(u, v)$.
This is reversible with respect to $m_{\mathrm{bar}}$, and its Dirichlet-form spectral gap equals 
$$\gamma(K_{\mathrm{std}}) = \lambda_1(G, c, m_{\mathrm{bar}}) / M_{\mathrm{deg}}$$
 by the variational characterization in Diaconis and Stroock \cite[Section~2]{Diaconis-Stroock:91}.
For the unweighted simple random walk $K_{\mathrm{RW}}(u, v) := \deg_G(u)^{-1}\mathbf{1}_{u \sim v}$ with stationary law $\pi_{\mathrm{RW}}(\{u\}) := \deg_G(u) / (2\abs{E})$, set
\begin{align*}
\mathcal{E}_{\mathrm{RW}}(f) &:= \frac{1}{2\abs{E}}\sum_{uv \in E}\bigl(f(u) - f(v)\bigr)^2, \\
\gamma(K_{\mathrm{RW}}) &:= \min_{f \text{ non-constant}} \frac{\mathcal{E}_{\mathrm{RW}}(f)}{\Var_{\pi_{\mathrm{RW}}}(f)}.
\end{align*}

\begin{Proposition}[Conforming surface transfer and intrinsic Delaunay positivity]\label{prop:surface-spectral-transfer}
Let $P \subset \R^3$ be a compact convex $3$-polytope with $1$-skeleton $G = (V, E)$ and intrinsic boundary diameter $D_{\partial P}$.
\begin{enumerate}
\item \emph{Conforming $P_1$ bound.}
For every finite intrinsic Euclidean triangulation $\mathcal{T}$ of $(\partial P, d_{\partial P})$,
\begin{equation}\label{eq:prop-p1}
\lambda_1^{P_1}(\mathcal{T}) \ge \lambda_1(\partial P, d_{\partial P}, \mu) \ge \frac{\pi^2}{D_{\partial P}^2}.
\end{equation}
\item \emph{Mass lumping and intrinsic Delaunay weights.}
For every $m_{\mathrm{bar}}^{\mathcal{T}}$-mean-zero function $f \colon V(\mathcal{T}) \to \R$,
\[
0 \le \Var_{m_{\mathrm{bar}}^{\mathcal{T}}}(f) - \mathcal{M}^{\mathcal{T}}(f) \le \frac{1}{4}\,L_T(\mathcal{T})^2\,\mathcal{E}_{P_1}^{\mathcal{T}}(f).
\]
Consequently, $\lambda_1^{\mathrm{cot}}(\mathcal{T}) \le \lambda_1^{P_1}(\mathcal{T})$ and
\begin{equation}\label{eq:prop-cot}
\lambda_1^{\mathrm{cot}}(\mathcal{T})
\ge \max\!\left\{\frac{\pi^2}{4\,D_{\partial P}^2},\; \frac{\pi^2}{D_{\partial P}^2 + \frac{1}{4}\pi^2 L_T(\mathcal{T})^2}\right\}.
\end{equation}
Moreover, $\partial P$ admits an intrinsic Delaunay $\Delta$-complex $\mathcal{T}_{\mathrm{Del}}(\partial P)$ on vertex set $V(P)$ whose cotangent weights obey $w_e^{\mathrm{Del}} \ge 0$ and $W_{uv}^{\mathrm{Del}} \ge 0$.
\item \emph{Path-comparison conductances on the $1$-skeleton.}
Let $\mathcal{T}$ be a vertex-preserving pulling triangulation of the facets of $P$; for each triangle $\sigma \in \mathcal{T}$ and pair $\{x, y\} \subset V(\sigma)$, fix a shortest path $\gamma_{xy}$ in the boundary graph of the carrier facet $F(\sigma)$.
Defining positive edge conductances on $E(G)$ by
\begin{equation}\label{eq:routed-conductances}
c_{ab}^{\mathcal{T}}
:= \sum_{\sigma \in \mathcal{T}} \frac{\mathcal{H}^2(\sigma)}{3\,\mathcal{H}^2(\partial P)}
\left(\sum_{w \in V(\sigma)} a_w(\sigma)^{-2}\right)
\sum_{\substack{\{x, y\} \subset V(\sigma) \\ \{a, b\} \in \gamma_{xy}}} \abs{\gamma_{xy}} > 0,
\end{equation}
we obtain $\lambda_1(G, c^{\mathcal{T}}, m_{\mathrm{bar}}^{\mathcal{T}}) \ge \lambda_1^{\mathrm{cot}}(\mathcal{T}) \ge \pi^2 / (4 D_{\partial P}^2)$.
When $P$ is simplicial, $\mathcal{T} = \mathcal{F}(P)$, each path $\gamma_{xy}$ is the single edge $xy$, and \Cref{eq:routed-conductances} simplifies to
\[
c_{ab} = \frac{1}{3\,\mathcal{H}^2(\partial P)}\sum_{\sigma \ni \{a, b\}} \mathcal{H}^2(\sigma)\sum_{w \in V(\sigma)} a_w(\sigma)^{-2}.
\]
\end{enumerate}
\end{Proposition}

\begin{proof}
For Part~(1), \Cref{lem:triangle-fem-identities}(1) implies 
$$\int_{\partial P} \tilde{f}\,d\mu = \sum_{v \in V(\mathcal{T})} f(v) m_{\mathrm{bar}}^{\mathcal{T}}(\{v\})$$ 
and $\mathcal{M}^{\mathcal{T}}(f) \ge \frac{1}{4}\Var_{m_{\mathrm{bar}}^{\mathcal{T}}}(f) > 0$ for every non-zero $m_{\mathrm{bar}}^{\mathcal{T}}$-centered $f$.
Restricting \Cref{eq:continuum-alexandrov-gap} to $\tilde{f} \in \mathrm{Lip}(\partial P)$ establishes \Cref{eq:prop-p1}.

For Part~(2), summing \Cref{eq:mass-lumping-identity} over $\sigma \in \mathcal{T}$ for $g_\sigma(i) := f(\iota_\sigma(\hat{v}_i))$, we obtain
\[
\Var_{m_{\mathrm{bar}}^{\mathcal{T}}}(f) - \mathcal{M}^{\mathcal{T}}(f)
= \frac{1}{12}\sum_{\sigma \in \mathcal{T}} \frac{\mathcal{H}^2(\hat{\sigma})}{\mathcal{H}^2(\partial P)}\sum_{0 \le i < j \le 2}\bigl(g_\sigma(i) - g_\sigma(j)\bigr)^2 \ge 0.
\]
As $(g_\sigma(i) - g_\sigma(j))^2 \le L_T(\mathcal{T})^2 \norm{\grad(\tilde{f} \circ \iota_\sigma)}_2^2$ across all three pairs $\{i, j\}$, summing over $\sigma \in \mathcal{T}$ we obtain $\Var_{m_{\mathrm{bar}}^{\mathcal{T}}}(f) - \mathcal{M}^{\mathcal{T}}(f) \le \frac{1}{4} L_T(\mathcal{T})^2 \mathcal{E}_{P_1}^{\mathcal{T}}(f)$.
Combining this inequality with $\mathcal{M}^{\mathcal{T}}(f) \ge \frac{1}{4}\Var_{m_{\mathrm{bar}}^{\mathcal{T}}}(f)$ and \Cref{eq:prop-p1} proves \Cref{eq:prop-cot}.
Existence of the intrinsic Delaunay $\Delta$-complex $\mathcal{T}_{\mathrm{Del}}(\partial P)$ with $w_e^{\mathrm{Del}} \ge 0$ follows from Propositions~4, 10, 12, and~17 of Bobenko and Springborn \cite{Bobenko-Springborn:07}.

For Part~(3), triangulating each polygonal facet by pulling a chosen vertex produces a vertex-preserving triangulation $\mathcal{T}$ of $\partial P$ \cite{Lee:97, DeLoera-Rambau-Santos:10}.
Applying Cauchy--Schwarz along each path $\gamma_{xy}$ inside \Cref{eq:simplex-altitude-bound} implies 
$$\mathcal{E}_{P_1}^{\mathcal{T}}(f) \le \sum_{\{a, b\} \in E} c_{ab}^{\mathcal{T}}(f(a) - f(b))^2.$$ 
Therefore the lower bound on $\lambda_1(G, c^{\mathcal{T}}, m_{\mathrm{bar}}^{\mathcal{T}})$ now follows via \Cref{eq:prop-cot}.
\end{proof}

\begin{Remark}[Symmetry preservation by orbit averaging]\label{rem:orbit-averaging-pulling}
When $P \subset \R^3$ is non-simplicial, averaging over the Euclidean symmetry group $\Aut(P)$ defines $\bar{m}_{\mathrm{bar}} := \abs{\Aut(P)}^{-1}\sum_{g \in \Aut(P)} m_{\mathrm{bar}}^{g\mathcal{T}}$ and $\bar{c}_{ab} := \abs{\Aut(P)}^{-1}\sum_{g \in \Aut(P)} c_{ab}^{g\mathcal{T}}$.
Setting
\[
\rho_{\mathrm{sym}} := \max_{g \in \Aut(P),\,v \in V} \frac{\bar{m}_{\mathrm{bar}}(\{v\})}{m_{\mathrm{bar}}^{g\mathcal{T}}(\{v\})} \ge 1,
\]
Part~(3) of \Cref{prop:surface-spectral-transfer} implies $\lambda_1(G, \bar{c}, \bar{m}_{\mathrm{bar}}) \ge \pi^2 / (4\rho_{\mathrm{sym}} D_{\partial P}^2)$, where $\rho_{\mathrm{sym}} = 1$ whenever $P$ is vertex-transitive and $m_{\mathrm{bar}}^{g\mathcal{T}}$ is uniform.
\end{Remark}

\section{Canonical midspheres, cap packing, explicit Ring Lemma, and bounded circumradius}\label{sec:canonical-midspheres}

We now specialize to dimension $d = 3$, where canonical midspheres select a unique geometric realization of every polyhedral graph.
After reviewing the classical existence and centering theory and establishing the stereographic neighbor-disk identities, we prove \Cref{thm:canonical-midsphere-ring-circumradius}, combining universal cap-packing inequalities with an explicit Fibonacci spherical Ring Lemma and an unconditional bounded-degree circumradius theorem.

By Steinitz's theorem, a finite simple graph $G = (V, E)$ is isomorphic to the $1$-skeleton of a convex $3$-polytope $P \subset \R^3$ if and only if $G$ is planar and $3$-connected; see Steinitz \cite{Steinitz:1922} and Ziegler \cite[Chapter~4]{Ziegler:95}.
By the polyhedral Koebe--Andreev--Thurston circle-packing theorem proved by Schramm \cite{Schramm:92} and Brightwell and Scheinerman \cite{Brightwell-Scheinerman:93}, every planar $3$-connected graph admits a convex polyhedral realization in $\R^3$ whose edges are all tangent to a midsphere.
Springborn \cite{Springborn:05} proved that centering the midsphere at the centroid of the edge-tangency points makes this canonical realization unique up to rescaling and orthogonal transformations.
No universal midsphere theorem holds in dimensions $d \ge 4$.
Schulte \cite{Schulte:87} constructed non-inscribable and non-edge-scribable $4$-polytopes, Eppstein, Kuperberg, and Ziegler \cite{Eppstein-Kuperberg-Ziegler:03} showed that stacked $4$-polytopes on at least seven vertices admit no midsphere, and Chen and Padrol \cite{Chen-Padrol:17} established general $k$-scribability obstructions.

Fix a planar $3$-connected graph $G = (V, E)$ with $N_V = \abs{V} \ge 4$ and maximum degree $\delta_{\max}$.
Normalize its centered canonical realization $P_{\mathrm{can}}(G) \subset \R^3$ by unit midsphere radius $r_{\mathrm{mid}} = 1$ and vanishing tangency centroid $\sum_{e \in E} p_e = 0$, where $p_e \in S^2(0, 1)$ is the tangency point of edge $e \in E$.
Non-coplanarity of $\{p_e\} \subset S^2(0, 1)$ implies $0 \in \operatorname{int}(P_{\mathrm{can}}(G))$ and $\norm{v}_2 > 1$ for every vertex $v \in V$.
Set $\hat{v} := v / \norm{v}_2 \in S^2(0, 1)$, define the vertex tangent length $t_v := \sqrt{\norm{v}_2^2 - 1} > 0$ and angular cap radius $\alpha_v := \arctan t_v \in (0, \pi / 2)$, and write
\begin{gather*}
t_{\max}(G) := \max_{v \in V} t_v,
\qquad
t_{\min}(G) := \min_{v \in V} t_v,
\qquad
\tau(G) := \frac{t_{\max}(G)}{t_{\min}(G)} \ge 1, \\
R_{\mathrm{can}}(G) := \max_{v \in V} \norm{v}_2 = \sqrt{1 + t_{\max}(G)^2} > 1,
\qquad
D_{\mathrm{can}}(G) := D_{\partial P_{\mathrm{can}}(G)}.
\end{gather*}
Each edge $e = uv \in E$ has Euclidean length $\ell_{uv} = t_u + t_v$, and its tangency point $p_{uv}$ satisfies $\inner{p_{uv}, u} = \inner{p_{uv}, v} = 1$.
For each vertex $v \in V$, define the closed \textbf{primal spherical vertex cap} $\mathcal{V}_v := \{x \in S^2(0, 1) : \inner{x, v} \ge 1\}$ of center $\hat{v}$, angular radius $\alpha_v$, and open interior $\mathcal{V}_v^\circ$.
For each facet $F \in \mathcal{F}(P_{\mathrm{can}}(G))$ with outward unit normal $n_F$ and support height $s_F := \dist(0, \aff(F)) \in (0, 1)$, define the closed \textbf{dual facet cap} $\mathcal{U}_F := \{x \in S^2(0, 1) : \inner{x, n_F} \ge s_F\}$ with open interior $\mathcal{U}_F^\circ$.

We first collect the stereographic neighbor-disk identities and dual-cap covering geometry used throughout \Cref{sec:canonical-midspheres,sec:combinatorial-tau-spectral}.
Identify $\R^2 \cong \mathbf{C}$ and write $\mathbf{D} := \{z \in \mathbf{C} : \abs{z} < 1\}$ for the open unit disk.

\begin{Lemma}[Primal-dual cap packings and stereographic neighbor identities]\label{lem:cap-packing-dual-cover}
Let $G = (V, E)$ be a planar $3$-connected graph with $N_V \ge 4$ and centered canonical realization $P_{\mathrm{can}}(G) \subset \R^3$.
\begin{enumerate}
\item The open primal caps $\{\mathcal{V}_v^\circ\}_{v \in V}$ are pairwise disjoint. 
Similarly, the open dual caps $\{\mathcal{U}_F^\circ\}_{F \in \mathcal{F}(P_{\mathrm{can}}(G))}$ are pairwise disjoint.
For every edge $uv \in E$, the closed caps $\mathcal{V}_u$ and $\mathcal{V}_v$ are externally tangent at $p_{uv}$ with $d_{S^2}(\hat{u}, \hat{v}) = \alpha_u + \alpha_v$.
\item Fix a vertex $v \in V$ of degree $k := \deg_G(v) \ge 3$ with cyclic neighbors $w_1, \dots, w_k$ in the planar embedding of $G$.
Rotate $+\hat{v}$ to $+e_3$, project $S^2(0, 1) \setminus \{+e_3\}$ stereographically onto $\mathbf{C}$, and rescale by $r_v := \tan(\alpha_v / 2)$.
This map sends $\mathcal{V}_v$ onto $\{z \in \mathbf{C} : \abs{z} \ge 1\} \cup \{\infty\}$ and sends $\{\mathcal{V}_{w_i}\}_{i=1}^k$ onto pairwise interior-disjoint closed disks $B_i' = \overline{B_{\R^2}(z_i', \rho_i')} \subset \overline{\mathbf{D}}$ internally tangent to $\partial \mathbf{D}$ at distinct points $e^{i\theta_1}, \dots, e^{i\theta_k}$ in cyclic order.
Here $\Delta\theta_i := \theta_{i+1} - \theta_i \in (0, \pi)$ (indices modulo $k$) satisfies $\sum_{i=1}^k \Delta\theta_i = 2\pi$, the normalized radius ratios $x_i := \rho_i' / (1 - \rho_i') > 0$ obey
\begin{equation}\label{eq:stereo-xi-formula}
x_i
= \frac{\sin\alpha_{w_i}}{\sin(\alpha_v + \alpha_{w_i})}
= \frac{t_{w_i}\sqrt{1 + t_v^2}}{t_v + t_{w_i}},
\end{equation}
and for all $i \neq j$ one has $\sin^2((\theta_j - \theta_i) / 2) \ge x_i x_j$, with equality at $j = i + 1$ whenever $w_i w_{i+1} \in E$.
Moreover, whenever $w_i w_{i+1} \in E$, the tangency point $q_i := B_i' \cap B_{i+1}'$ satisfies
\begin{equation}\label{eq:stereo-tangency-radius}
1 - \abs{q_i}^2
= \frac{4\, x_i x_{i+1}}{2\, x_i x_{i+1} + x_i + x_{i+1}}
= \frac{4}{2 + x_i^{-1} + x_{i+1}^{-1}}.
\end{equation}
\item When $G$ is a triangulation, the vertex stars $\mathcal{K}_v := \mathcal{V}_v \cup \bigcup_{F \ni v} \mathcal{U}_F$ cover $S^2(0, 1)$ with overlap multiplicity at most $4$ outside a null set, and every triangular facet $F = uvw$ obeys
\begin{equation}\label{eq:dual-cap-area-ub}
\mathcal{H}^2(\mathcal{U}_F)
\le 2\pi\, r_{\mathrm{in}}(F)^2
\le \frac{2\pi}{3}\min\bigl\{t_u^2 + t_v^2 + t_w^2,\; t_{\max}(G)^2\bigr\}.
\end{equation}
\end{enumerate}
\end{Lemma}

\begin{proof}
For Part~(1), define the polar polyhedron $P_{\mathrm{can}}(G)^*$ as $\{y \in \R^3 : \inner{y, x} \le 1 \text{ for all } x \in P_{\mathrm{can}}(G)\}$; it is also convex and tangent to $S^2(0, 1)$ at $\{p_e\}_{e \in E}$.
Each circle $\partial \mathcal{V}_v$ is the incircle of the dual facet $F_v^* \subset \partial P_{\mathrm{can}}(G)^*$ lying in $H_v := \{x \in \R^3 : \inner{x, v} = 1\}$, so radial projection from $0 \in \operatorname{int}(P_{\mathrm{can}}(G)^*)$ keeps $\{\mathcal{V}_v^\circ\}_{v \in V}$ pairwise disjoint, with $\mathcal{V}_u$ and $\mathcal{V}_v$ meeting at $p_{uv}$ whenever $uv \in E$.
For a convex subset $K \subset \R^3$, write $\relint(K)$ for its \textbf{relative interior}, that is, its interior within its affine hull $\aff(K)$, equivalently $K \setminus \partial_{\mathrm{rel}} K$.
Similarly, for each facet $F \in \mathcal{F}(P_{\mathrm{can}}(G))$, every $x \in \mathcal{U}_F^\circ$ satisfies $\frac{s_F}{\inner{x, n_F}} x \in \relint(F)$ because the incircle of $F$ is $F \cap S^2(0, 1) = \partial \mathcal{U}_F$, making $\{\mathcal{U}_F^\circ\}_{F \in \mathcal{F}}$ pairwise disjoint.

For Part~(2), in the plane $H_v = \{x \in \R^3 : \inner{x, v} = 1\}$, the edges $[v, w_i]$ pass through $p_{vw_i} \in \partial \mathcal{V}_v$.
Because $0 \in \operatorname{int}(P_{\mathrm{can}}(G))$, the ray from $v$ through $0$ meets $H_v$ at the circle center $\norm{v}_2^{-2} v \in \relint\conv(p_{vw_1}, \dots, p_{vw_k})$.
No open semicircle of $\partial \mathcal{V}_v$ can therefore avoid $\{p_{vw_1}, \dots, p_{vw_k}\}$, forcing $\Delta\theta_i \in (0, \pi)$ for every $i$.
For a point $x \in S^2(0, 1)$, let $\theta := d_{S^2}(x, +e_3) \in [0, \pi]$ denote its spherical distance from $+e_3$.
Under stereographic projection from $+e_3$ rescaled by $r_v = \tan(\alpha_v / 2)$, such a point maps to a complex number of modulus $r_v \cot(\theta / 2)$.
In particular, the vertex cap $\mathcal{V}_v = \{\theta \le \alpha_v\}$ maps onto $\{z \in \mathbf{C} : \abs{z} \ge 1\} \cup \{\infty\}$.
Each neighbor cap $\mathcal{V}_{w_i}$ meets the meridian through its center in the interval $\theta \in [\alpha_v, \alpha_v + 2\alpha_{w_i}]$, so it maps onto a closed disk $B_i' \subset \overline{\mathbf{D}}$ internally tangent to $\partial \mathbf{D}$ at $e^{i\theta_i}$.
Its antipodal radial endpoint lies at signed radius $1 - 2\rho_i' = r_v \cot(\frac{\alpha_v}{2} + \alpha_{w_i})$, from which trigonometric expansion establishes
\[
x_i = \frac{\rho_i'}{1 - \rho_i'}
= \frac{1 - r_v\cot(\alpha_v / 2 + \alpha_{w_i})}{1 + r_v\cot(\alpha_v / 2 + \alpha_{w_i})}
= \frac{\sin\alpha_{w_i}}{\sin(\alpha_v + \alpha_{w_i})}
= \frac{t_{w_i}\sqrt{1 + t_v^2}}{t_v + t_{w_i}},
\]
proving \Cref{eq:stereo-xi-formula}.
Each disk $B_i'$ has center $z_i' = (1 - \rho_i') e^{i\theta_i}$ and radius $\rho_i'$.
Because distinct disks $B_i'$ and $B_j'$ have disjoint open interiors, the distance between their centers is at least the sum of their radii, namely $\abs{z_i' - z_j'}^2 \ge (\rho_i' + \rho_j')^2$, which rearranges to
\[
4(1 - \rho_i')(1 - \rho_j')\sin^2\!\left(\frac{\theta_j - \theta_i}{2}\right)
\ge 4\rho_i'\rho_j'.
\]
This implies $\sin^2((\theta_j - \theta_i) / 2) \ge x_i x_j$ with equality at $j = i + 1$ when $B_i'$ and $B_{i+1}'$ are tangent.
At tangency, $q_i = (\rho_{i+1}' z_i' + \rho_i' z_{i+1}') / (\rho_i' + \rho_{i+1}')$ with $\cos\Delta\theta_i = 1 - 2 x_i x_{i+1}$.
Substituting $\rho_m' = x_m / (1 + x_m)$ and expanding $\abs{q_i}^2$ produces
\[
\abs{q_i}^2 = \frac{x_i + x_{i+1} - 2 x_i x_{i+1}}{x_i + x_{i+1} + 2 x_i x_{i+1}}.
\]
Then subtracting from $1$ establishes \Cref{eq:stereo-tangency-radius}.

For Part~(3), any point $y \in F \setminus B^3(0, 1)$ on a facet $F \in \mathcal{F}(P_{\mathrm{can}}(G))$ lies in a corner triangle $\conv(u, p_{e_1}, p_{e_2})$ for some $u \in V(F)$ and hence projects radially into $\mathcal{V}_u$, whereas $F \cap B^3(0, 1)$ projects into $\mathcal{U}_F$.
Thus $S^2(0, 1) = \bigcup_{v \in V} \mathcal{V}_v \cup \bigcup_{F \in \mathcal{F}} \mathcal{U}_F$.
When $G$ is a triangulation, each facet cap $\mathcal{U}_F$ belongs to three stars $\mathcal{K}_u, \mathcal{K}_v, \mathcal{K}_w$, while primal caps and dual caps are each pairwise interior-disjoint.
So $\{\mathcal{K}_v\}_{v \in V}$ covers $S^2(0, 1)$ with overlap multiplicity at most $4$ outside a null set.
Finally, for $F = uvw$, the inradius satisfies $r_{\mathrm{in}}(F)^2 = 1 - s_F^2 = \frac{t_u t_v t_w}{t_u + t_v + t_w}$ by Heron's formula.
Therefore 
$$
\mathcal{H}^2(\mathcal{U}_F) = 2\pi(1 - s_F) \le 2\pi(1 - s_F^2) = 2\pi r_{\mathrm{in}}(F)^2.
$$
By the arithmetic--geometric mean inequality, $(t_u t_v t_w)^{1/3} \le (t_u + t_v + t_w) / 3$, and by Cauchy--Schwarz, $(t_u + t_v + t_w)^2 \le 3(t_u^2 + t_v^2 + t_w^2)$.
Combining both estimates yields
\[
r_{\mathrm{in}}(F)^2
= \frac{t_u t_v t_w}{t_u + t_v + t_w}
\le \frac{(t_u + t_v + t_w)^2}{27}
\le \frac{t_u^2 + t_v^2 + t_w^2}{9}
< \frac{t_u^2 + t_v^2 + t_w^2}{3}.
\]
Moreover, because $t_u, t_v, t_w \le t_{\max}(G)$, each pairwise product is at most $t_{\max}(G)^2$, so $t_u t_v t_w \le t_x\, t_{\max}(G)^2$ for every $x \in \{u, v, w\}$.
Summing over $x \in \{u, v, w\}$ we obtain $3 t_u t_v t_w \le (t_u + t_v + t_w)\, t_{\max}(G)^2$.
Thus $r_{\mathrm{in}}(F)^2 \le \frac{1}{3}\, t_{\max}(G)^2$, and 
multiplying by $2\pi$ we find \Cref{eq:dual-cap-area-ub}.
\end{proof}

We now prove our explicit spherical Ring Lemma for a single vertex neighborhood, replacing compactness with the sharp Euclidean Ring Lemma of Hansen \cite{Hansen:88} and Aharonov \cite{Aharonov:97}.
Define the Fibonacci sequence by $F_1 := 1$, $F_2 := 1$, and $F_{m+1} := F_m + F_{m-1}$ for $m \ge 2$.
For every integer $\delta_0 \ge 3$ and every real threshold $X > 0$, define the explicit positive constant
\begin{equation}\label{eq:xmin-explicit}
\begin{split}
x_{\min}(\delta_0, X)
&:= \frac{1}{2(F_{2\delta_0 - 3} - 1)} \\
&\quad \times \min\!\left\{\frac{\sin(\pi / \delta_0)}{\sin^2(\pi / \delta_0) + (\delta_0 - 2)^2},\; \frac{X}{X^2 + (\delta_0 - 2)^2}\right\}.
\end{split}
\end{equation}

\begin{Lemma}[Explicit Fibonacci lower bound for stereographic neighbor ratios]\label{lem:explicit-horocycle-ring}
Let $G = (V, E)$ be a planar $3$-connected triangulation, fix $v \in V$ of degree $k = \deg_G(v) \in \{3, \dots, \delta_0\}$, and let $x_1, \dots, x_k$ be the neighbor ratios in \Cref{lem:cap-packing-dual-cover}(2).
If $\max_{1 \le i \le k} x_i \le X$, then every $i \in \{1, \dots, k\}$ obeys $x_i \ge x_{\min}(\delta_0, X)$.
\end{Lemma}

\begin{proof}
Choose $M \in \{1, \dots, k\}$ maximizing $x_M = \max_{1 \le i \le k} x_i$.
Because $\sum_{i=1}^k \Delta\theta_i = 2\pi$, at least one index satisfies $\Delta\theta_i \ge 2\pi / k$, so $\sin(\Delta\theta_i / 2) = \sqrt{x_i x_{i+1}} \le x_M$ implies $x_M \in [\sin(\pi / k), X]$.
Rotate $\overline{\mathbf{D}}$ so that $e^{i\theta_M} = 1$, and relabel the remaining $k - 1$ disks $B_1', \dots, B_{k-1}'$ in counter-clockwise order of their tangency points $e^{i\varphi_1}, \dots, e^{i\varphi_{k-1}}$ ($0 < \varphi_1 < \dots < \varphi_{k-1} < 2\pi$).
Because $G$ is a triangulation, $B_1'$ and $B_{k-1}'$ are externally tangent to $B_M'$, and $B_j'$ is externally tangent to $B_{j+1}'$ for $1 \le j \le k - 2$.

Apply the Cayley M\"obius transformation $T(z) := i(1 + z) / (1 - z)$, which maps $\mathbf{D}$ conformally onto the upper half-plane $\mathbf{H}^2 := \{w \in \mathbf{C} : \operatorname{Im} w > 0\}$, sends $1 \mapsto \infty$, and sends each $e^{i\varphi_j} \mapsto c_j := -\cot(\varphi_j / 2) \in \R$.
Because $\varphi_1 = \Delta\theta_M \in (0, \pi)$ and $2\pi - \varphi_{k-1} = \Delta\theta_{M-1} \in (0, \pi)$, we have $c_1 < 0 < c_{k-1}$.
Writing $z = (w - i) / (w + i)$ gives $1 - \abs{z}^2 = 4\operatorname{Im} w / \abs{w + i}^2$, and for $B_M'$ (whose boundary obeys $1 - \abs{z}^2 = x_M^{-1}\abs{1 - z}^2$) this simplifies to $\operatorname{Im} w = H := x_M^{-1}$.
Hence $T(B_M') = \{w \in \mathbf{C} : \operatorname{Im} w \ge H\}$.
Likewise, for each $1 \le j \le k - 1$, the boundary equation $1 - \abs{z}^2 = x_j^{-1}\abs{e^{i\varphi_j} - z}^2$ transforms into $\abs{w - c_j}^2 = d_j \operatorname{Im} w$ with Euclidean diameter
\begin{equation}\label{eq:horocycle-diameter}
d_j := \frac{x_j}{\sin^2(\varphi_j / 2)} = x_j(1 + c_j^2) \le H.
\end{equation}
Thus $D_j := T(B_j')$ ($1 \le j \le k - 1$) are pairwise interior-disjoint closed Euclidean disks in the strip $\{0 \le \operatorname{Im} w \le H\}$, tangent to $\R$ at $c_1 < \dots < c_{k-1}$ with $d_1 = d_{k-1} = H$ and $D_j$ externally tangent to $D_{j+1}$, so $c_{j+1} - c_j = \sqrt{d_j d_{j+1}}$.

Set $x_0 := (c_1 + c_2) / 2$.
Because $c_2 - c_1 = \sqrt{H d_2}$ and $c_1 < x_0 < c_2 \le c_j$ for every $j \ge 2$, every index $j \in \{1, \dots, k - 1\}$ satisfies $(c_j - x_0)^2 \ge (c_2 - c_1)^2 / 4 = H d_2 / 4$.
Fix any $\varepsilon$ with $0 < \varepsilon < \min\{H / 2,\; d_2 / 4\}$ and define the inversion pole $p_\varepsilon := x_0 + i(H - \varepsilon)$.
Writing $z_j := c_j + i(d_j / 2)$ for the center of $D_j$, the power of $p_\varepsilon$ with respect to $D_j$ obeys
\[
\abs{z_j - p_\varepsilon}^2 - (d_j / 2)^2
= (c_j - x_0)^2 + (H - \varepsilon)(H - \varepsilon - d_j)
\ge \frac{H d_2}{4} - \varepsilon(H - \varepsilon)
> 0,
\]
since $d_j \le H$ and $\varepsilon < d_2 / 4$.
Hence $p_\varepsilon$ lies strictly outside every closed disk $D_j$, at distance $H - \varepsilon > 0$ from $\{\operatorname{Im} w \le 0\}$ and distance $\varepsilon > 0$ from $\{\operatorname{Im} w \ge H\}$.

Apply the M\"obius inversion $g_\varepsilon(w) := (w - p_\varepsilon)^{-1}$.
It maps $\{\operatorname{Im} w \le 0\}$ onto a closed disk $C_0$ of center $i r_0$ and radius $r_0 := \bigl(2(H - \varepsilon)\bigr)^{-1}$, maps $\{\operatorname{Im} w \ge H\}$ onto a closed disk $C_M$ of radius $(2\varepsilon)^{-1}$ externally tangent to $C_0$ at $0$, and maps $D_1, \dots, D_{k-1}$ onto pairwise interior-disjoint closed disks $C_1, \dots, C_{k-1}$ externally tangent to $C_0$ at $g_\varepsilon(c_1), \dots, g_\varepsilon(c_{k-1})$, with radii
\[
r_j
= \frac{d_j / 2}{\abs{z_j - p_\varepsilon}^2 - (d_j / 2)^2}
= \frac{d_j / 2}{(c_j - x_0)^2 + (H - \varepsilon)(H - \varepsilon - d_j)}.
\]
Set $t_j := (c_j - x_0) / (H - \varepsilon)$ for $1 \le j \le k - 1$, so $t_1 < 0 < t_2 < \dots < t_{k-1}$.
Because $\varepsilon < H / 2$ and $d_2 \le H$, we have $2(H - \varepsilon) > H \ge \sqrt{H d_2}$, so $0 < t_2 = -t_1 = \sqrt{H d_2} / \bigl(2(H - \varepsilon)\bigr) < 1$.
Around the center $i r_0$ of $C_0$, the tangency point $0$ lies at central angle $-\pi / 2$ (equivalently $3\pi / 2$) and each $g_\varepsilon(c_j)$ lies at angle $\pi / 2 - 2\arctan t_j$.
In clockwise order $(0, g_\varepsilon(c_1), \dots, g_\varepsilon(c_{k-1}), 0)$, the consecutive angular gaps around $\partial C_0$ are $\pi + 2\arctan t_1 < \pi$, $2(\arctan t_2 - \arctan t_1) = 4\arctan t_2 < \pi$, $2(\arctan t_{j+1} - \arctan t_j) < \pi$ for $2 \le j \le k - 2$, and $\pi - 2\arctan t_{k-1} < \pi$, summing to $2\pi$.
Thus $C_M, C_1, \dots, C_{k-1}$ form a closed tangent $k$-ring of pairwise interior-disjoint disks surrounding $C_0$.

By the sharp Euclidean Ring Lemma of Hansen \cite{Hansen:88} and Aharonov \cite{Aharonov:97}, every disk $C_j$ has radius $r_j \ge r_0 / (F_{2k - 3} - 1) = \bigl(2(H - \varepsilon)(F_{2k - 3} - 1)\bigr)^{-1}$.
Substituting the formula for $r_j$ and multiplying by $2(H - \varepsilon)$ gives
\[
\frac{1}{F_{2k - 3} - 1}
\le \frac{(H - \varepsilon)\, d_j}{(c_j - x_0)^2 + (H - \varepsilon)(H - \varepsilon - d_j)}.
\]
If $d_j = H$, then $d_j \ge H / \bigl(2(F_{2k - 3} - 1)\bigr)$ holds immediately.
If $d_j < H$, choosing $\varepsilon < \min\{H / 2,\; d_2 / 4,\; H - d_j\}$ makes $H - \varepsilon - d_j > 0$; dropping $(c_j - x_0)^2 \ge 0$ in the denominator cancels $H - \varepsilon$ and yields $(F_{2k - 3} - 1)^{-1} \le d_j / (H - \varepsilon - d_j)$.
Letting $\varepsilon \to 0^+$ implies $(F_{2k - 3} - 1)^{-1}(H - d_j) \le d_j$.
Since $F_{2k - 3} \ge 2$ for $k \ge 3$ gives $F_{2k - 3} \le 2(F_{2k - 3} - 1)$, we conclude that $d_j \ge H / F_{2k - 3} \ge H / \bigl(2(F_{2k - 3} - 1)\bigr)$.

Now recall $c_1 < 0 < c_{k-1}$ and $d_r \le H$, which imply
\[
\abs{c_j} < c_{k-1} - c_1 = \sum_{r=1}^{k-2} \sqrt{d_r d_{r+1}} \le (k - 2) H = \frac{k - 2}{x_M}.
\]
Substituting this estimate and $d_j \ge H / \bigl(2(F_{2k - 3} - 1)\bigr)$ into \Cref{eq:horocycle-diameter}, we obtain
\[
x_j
= \frac{d_j}{1 + c_j^2}
> \frac{1}{2(F_{2k - 3} - 1)}\,\frac{x_M}{x_M^2 + (k - 2)^2}.
\]
Because $s \mapsto s / (s^2 + (k - 2)^2)$ is quasiconcave on $(0, \infty)$, its minimum on $[\sin(\pi / k), X]$ occurs at an endpoint.
Every factor in the resulting lower bound decreases with $k \ge 3$. 
Notice that $F_{2k - 3} - 1$ increases, $X / (X^2 + (k - 2)^2)$ decreases, and the reciprocal $\sin(\pi / k) + (k - 2)^2 / \sin(\pi / k)$ increases because $(k - 2)^2 / \sin(\pi / k)$ grows by more than $3$ at each step while $\sin(\pi / k)$ drops by less than $1$.
Therefore every $j \in \{1, \dots, k - 1\}$ satisfies $x_j \ge x_{\min}(\delta_0, X)$, and finally $x_M \ge \sin(\pi / k) \ge \sin(\pi / \delta_0) > x_{\min}(\delta_0, X)$.
\end{proof}

\begin{Remark}[Completely self-contained horocycle bound]\label{rem:ring-lemma-elementary-selfcontained}
Even without invoking Hansen \cite{Hansen:88} and Aharonov \cite{Aharonov:97}, an elementary six-line induction directly bounds $u_j := \sqrt{H / d_j} \ge 1$ in the proof of \Cref{lem:explicit-horocycle-ring}.
Indeed, pairwise disjointness of $D_a$ and $D_b$ for $1 \le a < b \le n := k - 1$ reads $\sum_{j=a}^{b-1} (u_j u_{j+1})^{-1} \ge (u_a u_b)^{-1}$ with $u_1 = u_n = 1$.
Choosing $r \in \{2, \dots, n - 1\}$ minimizing $u_r$ among interior entries implies $u_r^2 \le (u_1 + u_n) u_r + (n - 3) u_1 u_n$ whenever $u_r > M := \max(u_1, u_n)$, hence $u_r \le (1 + \sqrt{n - 2}) M$; splitting into $(u_1, \dots, u_r)$ and $(u_r, \dots, u_n)$ yields $u_j \le \prod_{m=1}^{k-3}(1 + \sqrt{m})$ for all $j$ (exact at $k = 3, 4$).
Hansen and Aharonov sharpen this super-exponential factor to the exponential Fibonacci constant $F_{2k - 3} - 1$ used in \Cref{eq:xmin-explicit}.
\end{Remark}

We can now state and prove our first main theorem, combining cap-packing bounds, the explicit spherical Ring Lemma, and the unconditional bounded-degree circumradius bound.

\begin{MainTheorem}[Cap packing, explicit spherical Ring Lemma, and uniform bounded-degree circumradius]\label{thm:canonical-midsphere-ring-circumradius}
Let $G = (V, E)$ be a planar $3$-connected graph with $N_V = \abs{V} \ge 4$, maximum degree $\delta_{\max}$, and centered canonical midsphere realization $P_{\mathrm{can}}(G) \subset \R^3$ of circumradius $R_{\mathrm{can}}(G)$ and distortion $\tau(G) = t_{\max}(G) / t_{\min}(G)$.
\begin{enumerate}
\item \emph{Universal cap-packing inequalities.}
Disjointness of the open primal caps $\{\mathcal{V}_v^\circ\}_{v \in V}$ implies
\begin{align}
\delta_{\max} &< \frac{\pi}{\arcsin\bigl((1 + \tau(G))^{-1}\bigr)} < \pi\bigl(1 + \tau(G)\bigr), \label{eq:cap-degree-bound}\\
t_{\min}(G)^2 &\le \frac{4(N_V - 1)}{(N_V - 2)^2} \le \frac{12}{N_V}, \label{eq:cap-tmin-bound}\\
R_{\mathrm{can}}(G)^2 &= 1 + t_{\max}(G)^2 \le 1 + \frac{12\,\tau(G)^2}{N_V}. \label{eq:cap-Rcan-bound}
\end{align}
When $G$ is a triangulation, dual-cap covering further implies
\begin{equation}\label{eq:cap-tmax-sum-bounds}
\sum_{v \in V} t_v^2 \ge \frac{12}{3 + 2\delta_{\max}},
\qquad
t_{\max}(G)^2 \ge \frac{12}{7 N_V - 8},
\end{equation}
and whenever $R_{\mathrm{can}}(G) \le R_0$ one also has $\sum_{v \in V} t_v^2 \le 2 R_0(R_0 + 1)$.

\item \emph{Explicit spherical Ring Lemma.}
Suppose $G$ is a planar $3$-connected triangulation with $\delta_{\max} \le \delta_0$ and $R_{\mathrm{can}}(G) \le R_0$.
Then with $x_{\min}(\delta_0, R_0)$ from \Cref{eq:xmin-explicit}, every adjacent vertex pair satisfies
\begin{equation}\label{eq:explicit-ring-R0}
\max_{uv \in E} \frac{t_u}{t_v}
\le \kappa_{\mathrm{ring}}(\delta_0, R_0)
:= \frac{R_0}{x_{\min}(\delta_0, R_0)}
< \infty.
\end{equation}

\item \emph{Uniform circumradius bound under bounded degree.}
For every integer $\delta_0 \ge 3$, set $X_*(\delta_0) := 12(\delta_0 - 1)$, $x_*(\delta_0) := x_{\min}(\delta_0, X_*(\delta_0))$, $c_1(\delta_0) := 2 x_*(\delta_0) / (1 + x_*(\delta_0))$, and
\begin{equation}\label{eq:Rmax-delta0}
R_{\max}(\delta_0) := \max\!\left\{4,\; \frac{4\,\delta_0}{3\,c_1(\delta_0)}\right\}.
\end{equation}
Then every planar $3$-connected triangulation $G$ with $\delta_{\max} \le \delta_0$ satisfies
\begin{equation}\label{eq:bounded-degree-Rcan}
R_{\mathrm{can}}(G) \le R_{\max}(\delta_0)
\end{equation}
and unconditionally obeys the edgewise Ring-Lemma bound
\begin{equation}\label{eq:unconditional-ring}
\max_{uv \in E} \frac{t_u}{t_v}
\le \kappa_{\mathrm{ring}}(\delta_0)
:= \kappa_{\mathrm{ring}}\bigl(\delta_0,\, R_{\max}(\delta_0)\bigr).
\end{equation}
\end{enumerate}
\end{MainTheorem}

\begin{proof}
For Part~(1), fix any vertex $v \in V$ of degree $k = \deg_G(v)$.
In \Cref{eq:stereo-xi-formula}, because $\sqrt{1 + t_v^2} > 1$ and $t_v / t_{w_i} \le \tau(G)$, every neighbor ratio satisfies $x_i > t_{w_i} / (t_v + t_{w_i}) \ge (1 + \tau(G))^{-1}$.
By \Cref{lem:cap-packing-dual-cover}(2), $\sin(\Delta\theta_i / 2) \ge \sqrt{x_i x_{i+1}} > (1 + \tau(G))^{-1}$, so summing $\Delta\theta_i > 2\arcsin((1 + \tau(G))^{-1})$ over $1 \le i \le k$ establishes \Cref{eq:cap-degree-bound}.
Next, each primal cap has spherical area $\mathcal{H}^2(\mathcal{V}_v) = 2\pi(1 - (1 + t_v^2)^{-1/2})$.
Summing over all $N_V \ge 4$ disjoint open caps gives $N_V\bigl(1 - (1 + t_{\min}^2)^{-1/2}\bigr) \le 2$, hence $(1 + t_{\min}^2)^{-1/2} \ge 1 - 2 / N_V \ge 1/2$.
Squaring and inverting produces $t_{\min}(G)^2 \le \frac{4(N_V - 1)}{(N_V - 2)^2}$; because $(2 N_V - 3)(N_V - 4) \ge 0$ for all $N_V \ge 4$, this is at most $12 / N_V$, proving \Cref{eq:cap-tmin-bound} and \Cref{eq:cap-Rcan-bound}.

Now assume $G$ is a triangulation, so $n_{\mathcal{F}} = 2 N_V - 4$.
Each primal cap satisfies $\mathcal{H}^2(\mathcal{V}_v) = \frac{2\pi t_v^2}{\sqrt{1 + t_v^2}(1 + \sqrt{1 + t_v^2})} \le \pi t_v^2$, and summing the covering $S^2(0, 1) = \bigcup_{v \in V} \mathcal{V}_v \cup \bigcup_{F \in \mathcal{F}} \mathcal{U}_F$ of \Cref{lem:cap-packing-dual-cover}(3) with \Cref{eq:dual-cap-area-ub} we obtain
\[
4\pi \le \pi\sum_{v \in V} t_v^2 + \frac{2\pi}{3}\sum_{F = uvw} (t_u^2 + t_v^2 + t_w^2)
\le \pi\left(1 + \frac{2\delta_{\max}}{3}\right)\sum_{v \in V} t_v^2,
\]
proving the first bound in \Cref{eq:cap-tmax-sum-bounds}.
Using instead $\mathcal{H}^2(\mathcal{U}_F) \le \frac{2\pi}{3} t_{\max}^2$ across all $n_{\mathcal{F}} = 2 N_V - 4$ facets, we find
\[
4\pi
\le \pi N_V t_{\max}^2 + \frac{2\pi}{3}(2 N_V - 4) t_{\max}^2
= \frac{\pi}{3}(7 N_V - 8) t_{\max}^2,
\]
proving the second bound in \Cref{eq:cap-tmax-sum-bounds}.
Finally, when $R_{\mathrm{can}}(G) \le R_0$, every vertex obeys $\sqrt{1 + t_v^2} \le R_0$, so $\mathcal{H}^2(\mathcal{V}_v) \ge \frac{2\pi t_v^2}{R_0(R_0 + 1)}$ and summing over disjoint caps implies $\sum_{v \in V} t_v^2 \le 2 R_0(R_0 + 1)$.

For Part~(2), fix any edge $vw \in E$.
At vertex $v$, \Cref{eq:stereo-xi-formula} implies $x_w = \frac{t_w\sqrt{1 + t_v^2}}{t_v + t_w} < \sqrt{1 + t_v^2} \le R_0$ for every neighbor of $v$.
Applying \Cref{lem:explicit-horocycle-ring} at threshold $X = R_0$ forces $x_w \ge x_{\min}(\delta_0, R_0)$.
Because $x_w = \frac{t_w\sqrt{1 + t_v^2}}{t_v + t_w} < R_0 \frac{t_w}{t_v}$, rearranging implies $t_v / t_w < R_0 / x_{\min}(\delta_0, R_0)$, establishing \Cref{eq:explicit-ring-R0}.

For Part~(3), suppose for contradiction that some planar $3$-connected triangulation $G$ with $\delta_{\max} \le \delta_0$ satisfies $R_{\mathrm{can}}(G) > R_{\max}(\delta_0)$.
Pick a vertex $v_* \in V$ attaining $\norm{v_*}_2 = R_{\mathrm{can}}(G) > 4$, write $\alpha_{v_*} = \frac{\pi}{2} - \varepsilon$ so $s := \sin\varepsilon = R_{\mathrm{can}}(G)^{-1} < 1/4$, and rotate $P_{\mathrm{can}}(G)$ so that $\hat{v}_* = +e_3$.
Let $w_1, \dots, w_k$ ($3 \le k \le \delta_0$) be the cyclic neighbors of $v_*$, indexed so $x_1 = \max_{1 \le i \le k} x_i$ under the rescaled stereographic projection of \Cref{lem:cap-packing-dual-cover}(2) with scale parameter
\[
r := \tan\!\left(\frac{\alpha_{v_*}}{2}\right) = \sqrt{\frac{1 - s}{1 + s}} \in \left(\sqrt{\frac{3}{5}},\, 1\right).
\]
Its inverse $\Psi_r \colon \overline{\mathbf{D}} \to S^2(0, 1) \setminus \mathcal{V}_{v_*}^\circ$ is given by 
$$\Psi_r(z) = (2 r z,\, \abs{z}^2 - r^2) / (\abs{z}^2 + r^2),$$ whose differential on $\overline{\mathbf{D}}$ has Euclidean operator norm 
$$2 r / (\abs{z}^2 + r^2) \le 2 / r < 2\sqrt{5 / 3} < 3.$$
Because $G$ is a triangulation on $N_V \ge 4$ vertices, we have $\abs{E} = 3 N_V - 6 \ge 6$ and $k \le N_V - 1$, so $\abs{E} - k \ge 2 N_V - 5 \ge 3$.
The $k$ curvilinear triangles bounded by $\partial \mathbf{D}$ and adjacent disks $B_i', B_{i+1}'$ correspond to the empty triangular faces $(v_*, w_i, w_{i+1})$ of $G$.
Let $\Omega^{\mathrm{in}} \subset \mathbf{D} \setminus \bigcup_{i=1}^k B_i'$ be the remaining open region (empty if $N_V = 4$) bounded by the inner arcs $\alpha_i^{\mathrm{in}} \subset \partial B_i'$ connecting $q_{i-1}$ to $q_i$ and avoiding $e^{i\theta_i}$.
We split into two cases according to $X_* := 12(\delta_0 - 1)$.

\emph{Case 1: $x_1 \ge X_*$.}
Then $\rho_1' = x_1 / (1 + x_1) > 1/2$.
For every $2 \le i \le k$, interior disjointness of $B_i' \subset \overline{\mathbf{D}} \setminus (B_1')^\circ$ implies $\abs{z_i'} \le 1 - \rho_i'$ and $\abs{z_i' - (1 - \rho_1') e^{i\theta_1}} \ge \rho_1' + \rho_i'$, so the triangle inequality implies $\rho_1' + \rho_i' \le (1 - \rho_i') + (1 - \rho_1')$, hence $\rho_i' \le 1 - \rho_1' = (1 + x_1)^{-1}$.
Setting $L_{\mathrm{chain}} := 2\sum_{i=2}^k \rho_i' \le 2(\delta_0 - 1) / (1 + x_1) < 1/6$, the connected union $K_{\mathrm{chain}} := \bigcup_{i=2}^k B_i'$ contains $q_1$ and $q_k$ and lies inside $\overline{B_{\R^2}(q_1, L_{\mathrm{chain}})}$.
In particular, $\abs{q_k - q_1} \le L_{\mathrm{chain}} < 1/6 < \rho_1'$, and $e^{i\theta_1} \notin K_{\mathrm{chain}}$ because each $B_i'$ ($i \ge 2$) meets $\partial \mathbf{D}$ solely at $e^{i\theta_i} \neq e^{i\theta_1}$.
Radial projection $\pi_{z_1'} \colon \overline{\mathbf{D} \setminus (B_1')^\circ} \to \partial B_1'$ from the center $z_1' = (1 - \rho_1') e^{i\theta_1}$ is $1$-Lipschitz and satisfies $\pi_{z_1'}^{-1}(\{e^{i\theta_1}\}) \cap \overline{\mathbf{D}} = \{e^{i\theta_1}\}$.
Hence $\pi_{z_1'}(K_{\mathrm{chain}}) \subset \partial B_1' \setminus \{e^{i\theta_1}\}$ is a connected arc joining $q_1$ to $q_k$ of diameter at most $L_{\mathrm{chain}} < 1/6$.
Because the longer arc of $\partial B_1'$ between $q_1$ and $q_k$ has diameter $2\rho_1' > 1$, the arc avoiding $e^{i\theta_1}$ is the short arc $\gamma_< = \alpha_1^{\mathrm{in}}$, every point of which lies within distance $\abs{q_k - q_1} \le L_{\mathrm{chain}}$ of $q_1$.
Therefore $\partial \Omega^{\mathrm{in}} \subset K_{\mathrm{chain}} \cup \gamma_< \subset \overline{B_{\R^2}(q_1, L_{\mathrm{chain}})}$, and convexity of the ball forces $\overline{\Omega^{\mathrm{in}}} \subset \overline{B_{\R^2}(q_1, L_{\mathrm{chain}})}$.
Every edge $e \in E \setminus \{v_* w_1\}$ thus has $p_e = \Psi_r(z_e)$ with $z_e \in K_{\mathrm{chain}} \cup \overline{\Omega^{\mathrm{in}}} \subset \overline{B_{\R^2}(q_1, L_{\mathrm{chain}})}$.
Setting $q_* := \Psi_r(q_1) \in S^2(0, 1)$, the $3$-Lipschitz bound on $\Psi_r$ ensures $\norm{p_e - q_*}_2 \le 3 L_{\mathrm{chain}} < 1/2$, whence $\inner{p_e, q_*} = 1 - \frac{1}{2}\norm{p_e - q_*}_2^2 > 7/8$.
Summing over all $\abs{E} \ge 6$ edges produces
\[
\inner{\sum_{e \in E} p_e,\, q_*}
> -1 + (\abs{E} - 1)\,\frac{7}{8}
\ge -1 + \frac{35}{8}
= \frac{27}{8} > 0,
\]
contradicting $\sum_{e \in E} p_e = 0$.

\emph{Case 2: $x_1 < X_*$.}
Applying \Cref{lem:explicit-horocycle-ring} at $X = X_*$ implies $x_i \ge x_*(\delta_0)$ for every $1 \le i \le k$.
Inserting this lower bound into \Cref{eq:stereo-tangency-radius}, we obtain
\[
1 - \abs{q_i}^2 = \frac{4}{2 + x_i^{-1} + x_{i+1}^{-1}} \ge \frac{2 x_*(\delta_0)}{1 + x_*(\delta_0)} = c_1(\delta_0) > 0
\]
for all $1 \le i \le k$.
Parameterizing each circle $\partial B_i'$ as $z(\psi) = (1 - \rho_i') e^{i\theta_i} + \rho_i' e^{i(\theta_i + \psi)}$ ($\psi \in [-\pi, \pi]$) implies $\abs{z(\psi)}^2 = 1 - 2\rho_i'(1 - \rho_i')(1 - \cos\psi)$, which decreases away from $\psi = 0$.
Because the inner arc $\alpha_i^{\mathrm{in}}$ avoids $\psi = 0$, $\abs{z}^2$ attains its maximum on $\alpha_i^{\mathrm{in}}$ at $\{q_{i-1}, q_i\}$, and thus 
$$\partial \Omega^{\mathrm{in}} \subset \{z \in \overline{\mathbf{D}} : \abs{z}^2 \le 1 - c_1(\delta_0)\}.$$
By convexity of that closed disk, every edge $e \in E$ not incident to $v_*$ has $p_e = \Psi_r(z_e)$ with $\abs{z_e}^2 \le 1 - c_1(\delta_0)$.
Because $R_{\mathrm{can}}(G) > R_{\max}(\delta_0)$ forces $s < \frac{3 c_1(\delta_0)}{4\delta_0} \le \frac{c_1(\delta_0)}{4}$, we have $r^2 = \frac{1 - s}{1 + s} \ge 1 - 2s > 1 - c_1(\delta_0) \ge \abs{z_e}^2$, so $\abs{z_e}^2 - r^2 < 0$ and $\abs{z_e}^2 + r^2 \le 2$.
Consequently, every edge $e \not\ni v_*$ obeys
\[
p_e \cdot e_3
= \frac{\abs{z_e}^2 - r^2}{\abs{z_e}^2 + r^2}
\le \frac{(1 - c_1(\delta_0)) - (1 - 2s)}{2}
= s - \frac{c_1(\delta_0)}{2}
< -\frac{c_1(\delta_0)}{4}.
\]
Because the $k \le \delta_0$ edges incident to $v_*$ satisfy $p_e \cdot e_3 = s$ while $\abs{E} - k \ge 3$, summing over all $e \in E$ produces
\[
0 = \sum_{e \in E} p_e \cdot e_3 < \delta_0 s - \frac{3\,c_1(\delta_0)}{4} < 0,
\]
again a contradiction.
This proves \Cref{eq:bounded-degree-Rcan}, and substituting $R_0 = R_{\max}(\delta_0)$ into Part~(2) establishes \Cref{eq:unconditional-ring}.
\end{proof}

\section{Combinatorial theory of $\log\tau(G)$ and spectral geometry}\label{sec:combinatorial-tau-spectral}

We now establish two-sided combinatorial bounds on the logarithm of packing distortion $\log\tau(G)$ in \Cref{subsec:combinatorial-tau}.
We shall then derive realization-independent spectral bounds, unconditional bounded-degree conformal Poincar\'e inequalities, and sharp sharpness examples in \Cref{subsec:spectral-bounds}.

\subsection{Separating-cycle conformal modulus and combinatorial bounds on $\log\tau(G)$}\label{subsec:combinatorial-tau}

We first prove the rigorous spherical cap-containment and isoperimetric area-contraction lemma for an arbitrary simple cycle in $G$.

\begin{Lemma}[Cycle-polygon cap separation and spherical isoperimetric contraction]\label{lem:cycle-cap-isoperimetric}
Let $G = (V, E)$ be a planar $3$-connected graph with $N_V \ge 4$ and centered canonical realization $P_{\mathrm{can}}(G) \subset \R^3$.
Let $C = (u_0, u_1, \dots, u_{\ell - 1})$ be a simple cycle in $G$ of length $\ell \ge 3$.
\begin{enumerate}
\item The closed spherical geodesic polygon $\Gamma(C) := \bigcup_{i=0}^{\ell-1} [\hat{u}_i, \hat{u}_{i+1}] \subset S^2(0, 1)$ (indices modulo $\ell$) is a simple closed curve contained in $\bigcup_{u \in V(C)} \mathcal{V}_u$ of total spherical length
\[
L\bigl(\Gamma(C)\bigr) = 2\sum_{u \in V(C)} \alpha_u.
\]
\item Let $\Omega^+(C)$ and $\Omega^-(C)$ be the two open disk components of $S^2(0, 1) \setminus \Gamma(C)$, corresponding to the complementary vertex sets $U^+(C)$ and $U^-(C)$ of $V \setminus V(C)$ in the planar embedding of $G$.
Then every vertex $w \in U^\pm(C)$ satisfies $\mathcal{V}_w^\circ \subset \Omega^\pm(C)$.
\item Whenever $\Omega \in \{\Omega^+(C), \Omega^-(C)\}$ obeys $\mathcal{H}^2(\Omega) \le 2\pi$ with corresponding vertex set $U(\Omega) \in \{U^+(C), U^-(C)\}$, one has
\begin{equation}\label{eq:cycle-isoperimetric-cap-bound}
\sum_{w \in U(\Omega)} \mathcal{H}^2(\mathcal{V}_w)
\le \mathcal{H}^2(\Omega)
\le \frac{\ell}{4}\sum_{u \in V(C)} \mathcal{H}^2(\mathcal{V}_u).
\end{equation}
\end{enumerate}
\end{Lemma}

\begin{proof}
For Part~(1), each edge $u_i u_{i+1} \in E(C)$ projects radially from $0 \in \operatorname{int}(P_{\mathrm{can}}(G))$ onto the minimizing great-circle arc $[\hat{u}_i, \hat{u}_{i+1}] = [\hat{u}_i, p_{u_i u_{i+1}}] \cup [p_{u_i u_{i+1}}, \hat{u}_{i+1}]$, which lies in $\mathcal{V}_{u_i} \cup \mathcal{V}_{u_{i+1}}$ and has length $\alpha_{u_i} + \alpha_{u_{i+1}}$.
Because radial projection maps $G(P_{\mathrm{can}}(G))$ homeomorphically into $S^2(0, 1)$, $\Gamma(C)$ is a simple closed curve in $\bigcup_{u \in V(C)} \mathcal{V}_u$.
Summing $\alpha_{u_i} + \alpha_{u_{i+1}}$ over $0 \le i < \ell$ establishes $L(\Gamma(C)) = 2\sum_{u \in V(C)} \alpha_u$.

For Part~(2), by the Jordan curve theorem on $S^2(0, 1)$, $S^2(0, 1) \setminus \Gamma(C)$ decomposes into two disjoint open disks $\Omega^+(C)$ and $\Omega^-(C)$ containing $\{\hat{w} : w \in U^+(C)\}$ and $\{\hat{w} : w \in U^-(C)\}$.
Fix any $w \in U^\pm(C)$.
Because $w \notin V(C)$, \Cref{lem:cap-packing-dual-cover}(1) shows that the open cap $\mathcal{V}_w^\circ$ is disjoint from $\mathcal{V}_u$ for every $u \in V(C)$ and hence avoids $\Gamma(C) \subset \bigcup_{u \in V(C)} \mathcal{V}_u$.
As $\mathcal{V}_w^\circ$ is connected and contains $\hat{w} \in \Omega^\pm(C)$, it follows that $\mathcal{V}_w^\circ \subset \Omega^\pm(C)$.

For Part~(3), pairwise disjointness of $\{\mathcal{V}_w^\circ\}_{w \in U(\Omega)}$ inside $\Omega$ implies the first inequality in \Cref{eq:cycle-isoperimetric-cap-bound}.
Write $A := \mathcal{H}^2(\Omega) \le 2\pi$ and $L := L(\Gamma(C))$.
By the classical spherical isoperimetric inequality on $S^2(0, 1)$ in Osserman \cite{Osserman:78} and Burago and Zalgaller \cite[Theorem~10.2.1]{Burago-Zalgaller:88}, one has $A(4\pi - A) \le L^2$.
The bound $A \le 2\pi$ implies $4\pi - A \ge 2\pi$, so by Cauchy--Schwarz it follows that
\[
2\pi A
\le A(4\pi - A)
\le 4\left(\sum_{u \in V(C)} \alpha_u\right)^2
\le 4\ell \sum_{u \in V(C)} \alpha_u^2.
\]
Concavity of $\sin$ on $[0, \pi / 4]$ implies $\sin(\alpha / 2) \ge (\sqrt{2} / \pi)\,\alpha$ for every $\alpha \in [0, \pi / 2]$, so $\mathcal{H}^2(\mathcal{V}_u) = 4\pi\sin^2(\alpha_u / 2) \ge (8 / \pi)\,\alpha_u^2$.
Substituting $\alpha_u^2 \le (\pi / 8)\,\mathcal{H}^2(\mathcal{V}_u)$ and dividing by $2\pi$ proves \Cref{eq:cycle-isoperimetric-cap-bound}.
\end{proof}

A family $(C_1, \dots, C_m)$ of $m \ge 3$ pairwise vertex-disjoint simple cycles in a planar $3$-connected graph $G$ is \textbf{nested} if the cycles bound strictly nested open disks $\Omega_1^{\mathrm{in}} \supset \Omega_2^{\mathrm{in}} \supset \dots \supset \Omega_m^{\mathrm{in}}$ in the unique planar embedding of $G$ on $S^2$.
Define the \textbf{nested-cycle conformal modulus}
\[
\mathcal{M}_{\mathrm{nest}}(G)
:= \sup_{(C_1, \dots, C_m)} \sum_{r=2}^{m-1} \log\!\left(1 + \frac{4}{\abs{C_r}}\right),
\]
taking the supremum over all nested families $(C_1, \dots, C_m)$ with $m \ge 3$ (and setting $\mathcal{M}_{\mathrm{nest}}(G) := 0$ if no such family exists).
For each integer $\ell \ge 3$, define the \textbf{$\ell$-cycle nesting depth} $\nu_\ell(G)$ as the maximum integer $m \ge 0$ for which $G$ contains a nested family $(C_1, \dots, C_m)$ of pairwise vertex-disjoint cycles with $\abs{C_r} \le \ell$ for all $1 \le r \le m$.

\begin{MainTheorem}[Two-sided combinatorial theory of $\log\tau(G)$]\label{thm:combinatorial-log-tau}
Let $G = (V, E)$ be a planar $3$-connected triangulation with $N_V = \abs{V} \ge 4$, maximum degree $\delta_{\max}$, and combinatorial diameter $\Delta = \Delta(G)$.
\begin{enumerate}
\item \emph{Nested-cycle conformal-modulus lower bound.}
Without any degree hypothesis, the canonical packing distortion $\tau(G)$ satisfies
\begin{equation}\label{eq:log-tau-modulus-lb}
\log\tau(G)
\ge \frac{1}{4}\,\mathcal{M}_{\mathrm{nest}}(G) - \frac{1}{2}\log\!\left(\frac{7 N_V - 8}{3}\right).
\end{equation}
In particular, whenever $\nu_\ell(G) \ge 3$ for some integer $\ell \ge 3$,
\begin{equation}\label{eq:log-tau-depth-lb}
\tau(G)^2
\ge \frac{3}{7 N_V - 8}\left(1 + \frac{4}{\ell}\right)^{\lfloor (\nu_\ell(G) - 1) / 2 \rfloor}.
\end{equation}
\item \emph{Diameter upper bound under bounded degree.}
Whenever $\delta_{\max} \le \delta_0$, with $\kappa_{\mathrm{ring}}(\delta_0)$ from \Cref{eq:unconditional-ring} (or $\kappa_{\mathrm{ring}}(\delta_0, R_0)$ whenever $R_{\mathrm{can}}(G) \le R_0$), one has
\begin{equation}\label{eq:log-tau-diameter-ub}
\log\tau(G)
\le d_G(v_{\min}, v_{\max})\,\log\kappa_{\mathrm{ring}}(\delta_0)
\le \Delta(G)\,\log\kappa_{\mathrm{ring}}(\delta_0),
\end{equation}
where $v_{\min}, v_{\max} \in V$ attain $t_{\min}(G)$ and $t_{\max}(G)$.
\end{enumerate}
\end{MainTheorem}

\begin{proof}
For Part~(1), let $(C_1, \dots, C_m)$ ($m \ge 3$) be any nested family of pairwise vertex-disjoint simple cycles in $G$.
By \Cref{lem:cycle-cap-isoperimetric}, their geodesic polygons $\Gamma(C_1), \dots, \Gamma(C_m)$ are pairwise disjoint simple closed curves on $S^2(0, 1)$ bounding nested open disks $\Omega_1^{\mathrm{in}} \supset \dots \supset \Omega_m^{\mathrm{in}}$ and complementary outer disks $\Omega_r^{\mathrm{out}} := S^2(0, 1) \setminus \overline{\Omega_r^{\mathrm{in}}}$, which satisfy $\Omega_1^{\mathrm{out}} \subset \dots \subset \Omega_m^{\mathrm{out}}$.
Let $U_r^{\mathrm{in}}$ and $U_r^{\mathrm{out}}$ be the corresponding vertex sets in $V \setminus V(C_r)$, and define the cumulative primal cap areas
\[
S_r^{\mathrm{in}} := \sum_{v \in V(C_r) \cup U_r^{\mathrm{in}}} \mathcal{H}^2(\mathcal{V}_v),
\qquad
S_r^{\mathrm{out}} := \sum_{v \in V(C_r) \cup U_r^{\mathrm{out}}} \mathcal{H}^2(\mathcal{V}_v).
\]
Set $w_r := \log(1 + 4 / \abs{C_r}) > 0$ for $2 \le r \le m - 1$ and $W := \sum_{r=2}^{m-1} w_r$.
Choose $r_* \in \{2, \dots, m - 1\}$ minimal such that $\sum_{r=2}^{r_*} w_r \ge W / 2$.
Minimality of $r_*$ ensures $\sum_{r=2}^{r_* - 1} w_r < W / 2$, so we also have $\sum_{r=r_*}^{m-1} w_r = W - \sum_{r=2}^{r_* - 1} w_r > W / 2$.

Because $\mathcal{H}^2(\Omega_{r_*}^{\mathrm{in}}) + \mathcal{H}^2(\Omega_{r_*}^{\mathrm{out}}) = 4\pi$, at least one of the two domains has area at most $2\pi$.
If $\mathcal{H}^2(\Omega_{r_*}^{\mathrm{in}}) \le 2\pi$, then $\mathcal{H}^2(\Omega_r^{\mathrm{in}}) \le 2\pi$ for every $r \in \{r_*, \dots, m - 1\}$.
Because $V(C_{r+1}) \cup U_{r+1}^{\mathrm{in}} \subset U_r^{\mathrm{in}}$, \Cref{eq:cycle-isoperimetric-cap-bound} implies
\[
S_{r+1}^{\mathrm{in}}
\le \sum_{w \in U_r^{\mathrm{in}}} \mathcal{H}^2(\mathcal{V}_w)
\le \frac{\abs{C_r}}{4}\sum_{u \in V(C_r)} \mathcal{H}^2(\mathcal{V}_u)
\le \frac{\abs{C_r}}{4}\bigl(S_r^{\mathrm{in}} - S_{r+1}^{\mathrm{in}}\bigr).
\]
Rearranging implies $S_{r+1}^{\mathrm{in}} \le (1 + 4 / \abs{C_r})^{-1} S_r^{\mathrm{in}} = e^{-w_r} S_r^{\mathrm{in}}$.
Iterating from $r = r_*$ to $m - 1$ and using $S_{r_*}^{\mathrm{in}} \le 4\pi$ produces
\[
S_m^{\mathrm{in}}
\le 4\pi \exp\!\left(-\sum_{r=r_*}^{m-1} w_r\right)
\le 4\pi\, e^{-W / 2}.
\]
Because $C_m$ has at least $3$ vertices, 
$$\min_{v \in V} \mathcal{H}^2(\mathcal{V}_v) \le \frac{1}{3} S_m^{\mathrm{in}} \le \frac{4\pi}{3} e^{-W / 2}.$$

In the complementary case $\mathcal{H}^2(\Omega_{r_*}^{\mathrm{out}}) \le 2\pi$, every $r \in \{2, \dots, r_*\}$ obeys $\mathcal{H}^2(\Omega_r^{\mathrm{out}}) \le 2\pi$ and $V(C_{r-1}) \cup U_{r-1}^{\mathrm{out}} \subset U_r^{\mathrm{out}}$.
The identical calculation implies $S_{r-1}^{\mathrm{out}} \le e^{-w_r} S_r^{\mathrm{out}}$, hence $$S_1^{\mathrm{out}} \le 4\pi \exp(-\sum_{r=2}^{r_*} w_r) \le 4\pi e^{-W / 2},$$ and $\min_{v \in V} \mathcal{H}^2(\mathcal{V}_v) \le \frac{4\pi}{3} e^{-W / 2}$.

Next, by \Cref{eq:cap-tmin-bound} every $N_V \ge 4$ obeys $t_{\min}(G)^2 \le \frac{4(N_V - 1)}{(N_V - 2)^2} \le 3$, so $\sqrt{1 + t_{\min}^2}(1 + \sqrt{1 + t_{\min}^2}) \le 2(1 + 2) = 6$.
Consequently $\mathcal{H}^2(\mathcal{V}_{v_{\min}}) \ge \frac{\pi}{3} t_{\min}(G)^2$, which implies 
$$t_{\min}(G)^2 \le \frac{3}{\pi} \cdot \frac{4\pi}{3} e^{-W / 2} = 4 e^{-W / 2}.$$

Combining this estimate with $t_{\max}(G)^2 \ge 12 / (7 N_V - 8)$ from \Cref{eq:cap-tmax-sum-bounds}, we obtain
\[
\tau(G)^2
= \frac{t_{\max}(G)^2}{t_{\min}(G)^2}
\ge \frac{3}{7 N_V - 8}\, e^{W / 2}.
\]
Taking logarithms and the supremum over nested families establishes \Cref{eq:log-tau-modulus-lb}.

When every $\abs{C_r} \le \ell$ with $m = \nu_\ell(G) \ge 3$, setting instead $r_* := \lfloor (m + 1) / 2 \rfloor$ ensures that both $m - r_*$ and $r_* - 1$ are at least $\lfloor (m - 1) / 2 \rfloor$, proving the sharper uniform-length form \Cref{eq:log-tau-depth-lb}.

For Part~(2), choose a shortest path $v_{\min} = y_0, y_1, \dots, y_q = v_{\max}$ in $G$ of length $q = d_G(v_{\min}, v_{\max}) \le \Delta(G)$.
Applying \Cref{eq:unconditional-ring} along every edge of the path implies
\[
\tau(G)
= \frac{t_{\max}(G)}{t_{\min}(G)}
= \prod_{j=0}^{q-1} \frac{t_{y_{j+1}}}{t_{y_j}}
\le \kappa_{\mathrm{ring}}(\delta_0)^q
\le \kappa_{\mathrm{ring}}(\delta_0)^{\Delta(G)},
\]
and taking logarithms establishes \Cref{eq:log-tau-diameter-ub}.
\end{proof}

\Cref{thm:combinatorial-log-tau} clarifies why short separating cycles, rather than large graph diameter alone, drive exponential packing distortion.
On concentric subdivisions of a sphere or grid (such as $I_k$), nested rings around a vertex grow linearly in length as $\abs{C_r} = \Theta(r)$ up to $r \asymp \sqrt{N_V}$, so the harmonic sum $\sum_{r} \log(1 + 4 / \abs{C_r}) \asymp \log N_V$ cancels the $-\frac{1}{2}\log N_V$ term in \Cref{eq:log-tau-modulus-lb}.
By contrast, whenever a bounded-degree triangulation contains a tube or tentacle of nested bounded-length cycles with $\nu_\ell(G) \asymp \Delta(G) \gg \log N_V$ (as in $A_L$ and $H_{n, n}$ below), \Cref{eq:log-tau-depth-lb,eq:log-tau-diameter-ub} pin down $\log\tau(G)$ up to constant factors.

\subsection{Spectral bounds, conformal Poincar\'e inequality, and distortion regimes}\label{subsec:spectral-bounds}

Let $G = (V, E)$ be a planar $3$-connected graph with centered canonical realization $P_{\mathrm{can}}(G) \subset \R^3$.
Denote by $\mathcal{T}_{\mathrm{Del}}^{\mathrm{can}}(G)$ the intrinsic Delaunay $\Delta$-complex of Bobenko and Springborn \cite{Bobenko-Springborn:07} on $\partial P_{\mathrm{can}}(G)$, defining $\lambda_1^{P_1, \mathrm{can}}(G)$ and $\lambda_1^{\mathrm{cot, can}}(G)$ with non-negative conductances $w^{\mathrm{Del, can}}(G) \ge 0$.
Let $c^{\mathrm{can}}(G)$ and $m_{\mathrm{bar}}^{\mathrm{can}}$ be the $\Aut(P_{\mathrm{can}}(G))$-averaged pulling conductances and barycentric measure of \Cref{prop:surface-spectral-transfer}(3) and \Cref{rem:orbit-averaging-pulling} (coinciding with the facial pair when $G$ is a triangulation), defining $M_{\mathrm{deg}}^{\mathrm{can}}(G)$ and $K_{\mathrm{std}}^{\mathrm{can}}(G)$.
Define also the \textbf{conformal probability measure} $\mu_{\mathrm{conf}}(\{v\}) := t_v^2 / \sum_{w \in V} t_w^2$ on $V$.

\begin{MainTheorem}[Canonical spectral bounds and conformal Poincar\'e inequality]\label{thm:canonical-spectral-bounds}
Let $G = (V, E)$ be a planar $3$-connected graph with $N_V = \abs{V} \ge 4$, maximum degree $\delta_{\max}$, and realization $P_{\mathrm{can}}(G) \subset \R^3$.
\begin{enumerate}
\item \emph{Two-sided canonical spectral bounds.}
The simple random walk $K_{\mathrm{RW}}(G)$ satisfies $\gamma(K_{\mathrm{RW}}(G)) \le 8\delta_{\max} / (3 N_V)$.
Meanwhile, the canonical intrinsic Delaunay and $1$-skeleton operators satisfy
\begin{align}\label{eq:canonical-delaunay-lb}
\lambda_1^{P_1, \mathrm{can}}(G) &\ge \frac{\pi^2}{D_{\mathrm{can}}(G)^2} \ge \frac{1}{R_{\mathrm{can}}(G)^2}, \\
\lambda_1^{\mathrm{cot, can}}(G) &\ge \frac{\pi^2}{4\, D_{\mathrm{can}}(G)^2} \ge \frac{1}{4\, R_{\mathrm{can}}(G)^2},\nonumber
\end{align}
and, whenever $G$ is a triangulation or $P_{\mathrm{can}}(G)$ admits a uniform-mass orbit average,
\begin{equation}\label{eq:canonical-std-lb}
\gamma\bigl(K_{\mathrm{std}}^{\mathrm{can}}(G)\bigr)
\ge \frac{\pi^2}{4\, M_{\mathrm{deg}}^{\mathrm{can}}(G)\, D_{\mathrm{can}}(G)^2}
\ge \frac{1}{4\, M_{\mathrm{deg}}^{\mathrm{can}}(G)\, R_{\mathrm{can}}(G)^2}.
\end{equation}

\item \emph{Distortion-controlled simple random-walk lower bound.}
When $G$ is a planar $3$-connected triangulation on $N_V \ge 4$ vertices, Rayleigh comparison between $\partial P_{\mathrm{can}}(G)$ and $K_{\mathrm{RW}}(G)$ implies
\begin{equation}\label{eq:canonical-tau-rw-lb}
\begin{split}
\gamma\bigl(K_{\mathrm{RW}}(G)\bigr)
&\ge \frac{\pi^2\, t_{\min}(G)^2}{4\, D_{\mathrm{can}}(G)^2\, \tau(G)} \\
&\ge \frac{3}{(7 N_V - 8)\,\tau(G)^3\,\bigl(1 + 12\,\tau(G)^2 / N_V\bigr)}.
\end{split}
\end{equation}
Moreover, $M_{\mathrm{deg}}^{\mathrm{can}}(G) \le 2\tau(G) / t_{\min}(G)^2$ satisfies the companion bound
\[
\gamma\bigl(K_{\mathrm{std}}^{\mathrm{can}}(G)\bigr)
\ge \frac{\pi^2\, t_{\min}(G)^2}{8\, D_{\mathrm{can}}(G)^2\, \tau(G)}.
\]
In particular, along any family of planar $3$-connected triangulations with $\tau(G) \le \tau_0$, both $\gamma(K_{\mathrm{RW}}(G))$ and $\gamma(K_{\mathrm{std}}^{\mathrm{can}}(G))$ scale as $\Theta_{\tau_0}(N_V^{-1})$ with no separate degree or circumradius hypothesis.

\item \emph{Unconditional bounded-degree conductance comparability and conformal Poincar\'e inequality.}
Suppose $G$ is a planar $3$-connected triangulation with $\delta_{\max} \le \delta_0$.
Set $R_0 := R_{\max}(\delta_0)$ from \Cref{eq:Rmax-delta0} and $\kappa := \kappa_{\mathrm{ring}}(\delta_0)$ from \Cref{eq:unconditional-ring} (or let $R_0$ be any tighter known upper bound on $R_{\mathrm{can}}(G)$ with $\kappa := \kappa_{\mathrm{ring}}(\delta_0, R_0)$).
Then every triangular facet $\sigma = uvw$ of $P_{\mathrm{can}}(G)$ obeys
\begin{align}
\mathcal{H}^2(\sigma)\sum_{z \in V(\sigma)} a_z(\sigma)^{-2}
&= \frac{(t_u + t_v)^2 + (t_v + t_w)^2 + (t_w + t_u)^2}{4\sqrt{(t_u + t_v + t_w)\, t_u t_v t_w}} \nonumber\\
&\in \bigl[\sqrt{3},\; \sqrt{3}\,\kappa\bigr], \label{eq:ring-conductance-identity}
\end{align}
and every edge $uv \in E$ satisfies
\[
\frac{2}{\sqrt{3}}
\le \mathcal{H}^2\bigl(\partial P_{\mathrm{can}}(G)\bigr)\, c_{uv}^{\mathrm{can}}(G)
\le \frac{2}{\sqrt{3}}\,\kappa.
\]
Consequently, $(G, c^{\mathrm{can}}, m_{\mathrm{bar}}^{\mathrm{can}})$ is uniformly comparable within explicit factors depending solely on $\delta_0$ to the unweighted Dirichlet form over $\Var_{\mu_{\mathrm{conf}}}$, and every function $f \colon V \to \R$ obeys
\begin{equation}\label{eq:canonical-conformal-poincare}
\sum_{uv \in E}\bigl(f(u) - f(v)\bigr)^2
\ge c_{\mathrm{conf}}(\delta_0, R_0)\,\Var_{\mu_{\mathrm{conf}}}(f),
\end{equation}
where
\[
c_{\mathrm{conf}}(\delta_0, R_0)
:= \frac{9}{2(3 + 2\delta_0)\,R_0^2\,\kappa^{5/2}} > 0.
\]
\end{enumerate}
\end{MainTheorem}

\begin{proof}
For Part~(1), Theorem~4.2 of Spielman and Teng \cite{Spielman-Teng:07} establishes $\lambda_1(L_{\mathrm{comb}}(G)) \le 8\delta_{\max} / N_V$ for the combinatorial Laplacian of any planar graph; see Theorem~2.3 of Kelner \cite{Kelner:06} for bounded genus.
Let $f_1$ be a Fiedler eigenvector of $L_{\mathrm{comb}}(G)$ with $\sum_{v \in V} f_1(v) = 0$, and shift it to $g := f_1 - \bar{f}_1$ of $\pi_{\mathrm{RW}}$-mean zero.
Because $G$ is $3$-connected, every vertex has $\deg_G(v) \ge 3$.
Therefore
\[
\sum_{v \in V} \deg_G(v)\, g(v)^2
\ge 3\sum_{v \in V} g(v)^2
\ge 3\sum_{v \in V} f_1(v)^2,
\]
and it follows that $\gamma(K_{\mathrm{RW}}(G)) \le 8\delta_{\max} / (3 N_V)$.
The lower bounds \Cref{eq:canonical-delaunay-lb,eq:canonical-std-lb} follow directly from \Cref{prop:surface-spectral-transfer,lem:planar-slice-diameter} applied to $P_{\mathrm{can}}(G) \subset B^3(0, R_{\mathrm{can}}(G))$.

For Part~(2), fix a triangular facet $\sigma = uvw$ of $P_{\mathrm{can}}(G)$ with side lengths $t_u + t_v$, $t_v + t_w$, and $t_w + t_u$.
Heron's formula establishes the area identity $\mathcal{H}^2(\sigma) =\allowbreak \sqrt{(t_u + t_v + t_w)\, t_u t_v t_w}$.
Because $a_z(\sigma) = 2\mathcal{H}^2(\sigma) / \ell_{xy}$ for the side $xy$ opposite $z$, summing $a_z(\sigma)^{-2}$ proves the algebraic identity in \Cref{eq:ring-conductance-identity}.
Set $S_\sigma :=\allowbreak \mathcal{H}^2(\sigma)\,\allowbreak\sum_{z \in V(\sigma)} a_z(\sigma)^{-2}$.
By homogeneity, rescale so $1 = t_u \le x := t_v \le r := t_w \le \tau(G)$.
Differentiating $\log S_\sigma$ with respect to $x$, we find that its numerator has the sign of $x^2 + (r + 1) x - (r^2 + r + 1)$, which changes sign once from negative to positive on $(1, r)$, so $S_\sigma$ is maximized at $x \in \{1, r\}$.
Expanding the two endpoint differences produces
\begin{align*}
3(r^2 + 1)^2(r + 2) - r(r^2 + 2r + 3)^2 &= 2(r - 1)^2(r^3 + 3r^2 + 3r + 3) \ge 0, \\
3(r^2 + 1)^2(2r + 1) - (3r^2 + 2r + 1)^2 &= 2(r - 1)^2(3r^3 + 3r^2 + 3r + 1) \ge 0,
\end{align*}
proving $S_\sigma \le \frac{\sqrt{3}}{2}(\tau(G) + \tau(G)^{-1}) \le \sqrt{3}\,\tau(G)$.

Next, let $B_\sigma := [\grad \beta_u, \grad \beta_v, \grad \beta_w] \in \R^{2 \times 3}$ in orthonormal coordinates on $\aff(\sigma)$, and set $M_\sigma := \mathcal{H}^2(\sigma) B_\sigma B_\sigma^T \in \R^{2 \times 2}$.
Directly $\operatorname{tr}(M_\sigma) = S_\sigma$, and by the Cauchy--Binet formula the three $2 \times 2$ minors of $B_\sigma$ each have magnitude $(2\mathcal{H}^2(\sigma))^{-1}$, so $\det(M_\sigma) = \frac{3}{4}$.
Hence the larger eigenvalue of $\mathcal{H}^2(\sigma) B_\sigma^T B_\sigma$ equals $\frac{1}{2}(S_\sigma + \sqrt{S_\sigma^2 - 3}) \le \frac{\sqrt{3}}{2}\tau(G)$.
Given $f \colon V \to \R$, the centered vector $(f(u) - \bar{f}_\sigma, f(v) - \bar{f}_\sigma, f(w) - \bar{f}_\sigma)$ has squared norm $\frac{1}{3}\sum_{xy \subset \sigma}(f(x) - f(y))^2$.
Summing over both facets incident to each edge $xy \in E$ and dividing by $A_{\mathrm{can}} := \mathcal{H}^2(\partial P_{\mathrm{can}}(G))$ produces
\[
\mathcal{E}_{P_1}^{\mathcal{F}}(f)
\le \frac{\tau(G)}{\sqrt{3}\,A_{\mathrm{can}}}\sum_{xy \in E}\bigl(f(x) - f(y)\bigr)^2
= \frac{2\abs{E}\,\tau(G)}{\sqrt{3}\,A_{\mathrm{can}}}\,\mathcal{E}_{\mathrm{RW}}(f).
\]
On the other hand, every triangle $\sigma$ obeys $\mathcal{H}^2(\sigma) \ge \sqrt{3}\,t_{\min}(G)^2$, so every vertex $v \in V$ satisfies
\[
\begin{aligned}
m_{\mathrm{bar}}^{\mathrm{can}}(\{v\})
&= \frac{1}{3 A_{\mathrm{can}}}\sum_{\sigma \ni v} \mathcal{H}^2(\sigma) \\
&\ge \frac{\deg_G(v)\, t_{\min}(G)^2}{\sqrt{3}\,A_{\mathrm{can}}}
= \frac{2\abs{E}\, t_{\min}(G)^2}{\sqrt{3}\,A_{\mathrm{can}}}\,\pi_{\mathrm{RW}}(\{v\}).
\end{aligned}
\]
Cancelling $2\abs{E} / (\sqrt{3}\,A_{\mathrm{can}})$ inside \Cref{eq:prop-cot} at $d = 3$, it follows that the first inequality in \Cref{eq:canonical-tau-rw-lb} holds.
Substituting $D_{\mathrm{can}}(G) \le \pi R_{\mathrm{can}}(G)$ from \Cref{lem:planar-slice-diameter} together with \Cref{eq:cap-Rcan-bound,eq:cap-tmax-sum-bounds} proves the second inequality in \Cref{eq:canonical-tau-rw-lb}.
Similarly, each edge conductance obeys $c_{uv}^{\mathrm{can}} \le\allowbreak 2\tau(G) / (\sqrt{3}\,A_{\mathrm{can}})$, so $M_{\mathrm{deg}}^{\mathrm{can}}(G)$ is at most $2\tau(G) / t_{\min}(G)^2$, establishing the companion bound on $\gamma(K_{\mathrm{std}}^{\mathrm{can}}(G))$ via \Cref{eq:canonical-std-lb}.
When $\tau(G) \le \tau_0$, \Cref{eq:cap-degree-bound,eq:cap-tmin-bound,eq:cap-tmax-sum-bounds} ensure $\delta_{\max} < \pi(1 + \tau_0)$ and $t_v = \Theta_{\tau_0}(N_V^{-1/2})$, proving $\Theta_{\tau_0}(N_V^{-1})$ scaling for both chains and matching the quasi-uniform sphere scaling of Chavel \cite{Chavel:84}, Kanai \cite{Kanai:85}, and Mantuano \cite{Mantuano:05}.

For Part~(3), \Cref{thm:canonical-midsphere-ring-circumradius}(3) supplies the unconditional bounds $R_{\mathrm{can}}(G) \le R_0$ and $\max_{uv \in E} t_u / t_v \le \kappa$ at $R_0 = R_{\max}(\delta_0)$, while Part~(2) applies to any tighter $R_0$.
In \Cref{eq:ring-conductance-identity}, Weitzenb\"ock's inequality provides the lower bound $\sqrt{3}$, while the two-variable estimate from Part~(2) with local ratio $r := \max_{x, y \in V(\sigma)} t_x / t_y \le \kappa$ establishes $S_\sigma \le \sqrt{3}\,\kappa$.
Summing over both facets incident to $uv \in E$ gives $\frac{2}{\sqrt{3}} \le A_{\mathrm{can}}\, c_{uv}^{\mathrm{can}}(G) \le \frac{2}{\sqrt{3}}\kappa$.
Set $S_2(G) := \sum_{w \in V} t_w^2$.
On every triangle $\sigma \ni v$, $\max_{z \in V(\sigma)} t_z / t_v \le \kappa$ and $\min_{z \in V(\sigma)} t_z / t_v \ge \kappa^{-1}$ imply $\sqrt{3}\,\kappa^{-3/2} t_v^2 \le \mathcal{H}^2(\sigma) \le \sqrt{3}\,\kappa^{3/2} t_v^2$.
Using $3 \le \deg_G(v) \le \delta_0$ in $m_{\mathrm{bar}}^{\mathrm{can}}(\{v\}) =\allowbreak (3 A_{\mathrm{can}})^{-1}\sum_{\sigma \ni v}\mathcal{H}^2(\sigma)$, we obtain
\[
\frac{\sqrt{3}\,S_2(G)}{\kappa^{3/2}\,A_{\mathrm{can}}}\,\mu_{\mathrm{conf}}(\{v\})
\le m_{\mathrm{bar}}^{\mathrm{can}}(\{v\})
\le \frac{\delta_0\,\kappa^{3/2}\,S_2(G)}{\sqrt{3}\,A_{\mathrm{can}}}\,\mu_{\mathrm{conf}}(\{v\}).
\]
Finally, combining $\lambda_1(G, c^{\mathrm{can}}, m_{\mathrm{bar}}^{\mathrm{can}}) \ge\allowbreak 1 / (4 R_0^2)$ from \Cref{prop:surface-spectral-transfer}(3) and \Cref{lem:planar-slice-diameter} with $c_{uv}^{\mathrm{can}} \le 2\kappa / (\sqrt{3}\,A_{\mathrm{can}})$, the lower bound on $m_{\mathrm{bar}}^{\mathrm{can}}(\{v\})$ above, and $S_2(G) \ge 12 / (3 + 2\delta_0)$ from \Cref{eq:cap-tmax-sum-bounds} cancels $A_{\mathrm{can}}$; it follows that \Cref{eq:canonical-conformal-poincare} holds.
\end{proof}

\begin{Remark}[Comparison with the Diaconis--Stroock bound and distortion regimes]\label{rem:diaconis-stroock-comparison}
On any connected simple graph $G = (V, E)$ with $N_V = \abs{V} \ge 4$ and combinatorial diameter $\Delta < N_V$, shortest-path congestion in Diaconis and Stroock \cite[Proposition~1]{Diaconis-Stroock:91} provides the universal canonical-path bound $\gamma(K_{\mathrm{RW}}(G)) \ge (\abs{E}\Delta)^{-1}$.
On planar triangulations, Euler's identity $\abs{E} = 3 N_V - 6 < 3 N_V$ implies $(\abs{E}\Delta)^{-1} > (3 N_V \Delta)^{-1}$.
Comparing $(3 N_V \Delta)^{-1}$ directly with the right-hand side of \Cref{eq:canonical-tau-rw-lb}, we obtain an asymptotic strict improvement whenever $\tau(G)^3(1 + 12\tau(G)^2 / N_V) \ll \Delta$, which is equivalent to
\[
\tau(G) \ll \min\bigl\{\Delta^{1/3},\; (N_V \Delta)^{1/5}\bigr\}.
\]
Because $\Delta < N_V < N_V^{3/2}$ always holds, one has $\Delta^{1/3} < (N_V \Delta)^{1/5}$, so this crossover threshold simplifies cleanly to $\tau(G) \ll \Delta^{1/3}$.
In particular, on quasi-uniform triangulations where $\Delta \asymp N_V^{1/2}$ the improvement regime is $\tau(G) \ll N_V^{1/6}$, whereas on high-diameter triangulations where $\Delta \asymp N_V$ it extends up to $\tau(G) \ll N_V^{1/3}$.

Accordingly, planar $3$-connected triangulations separate into three canonical packing-distortion regimes.
First, in the \emph{quasi-uniform regime} where $\tau(G) \le \tau_0 = O(1)$, we have $\delta_{\max} < \pi(1 + \tau_0)$ and \Cref{eq:canonical-tau-rw-lb} achieves optimal $\Theta_{\tau_0}(N_V^{-1})$ spectral-gap scaling.
Second, in the \emph{moderate-distortion regime} where $1 \ll \tau(G) \ll \Delta^{1/3}$, packing radii vary across scales, yet \Cref{eq:canonical-tau-rw-lb} remains asymptotically sharper than $(\abs{E}\Delta)^{-1}$ and certifies $\gamma(K_{\mathrm{RW}}(G)) \gg (N_V \Delta)^{-1}$.
Third, in the \emph{high-distortion regime} where $\tau(G) \gtrsim \Delta^{1/3}$, the lower bound \Cref{eq:canonical-tau-rw-lb} drops below canonical paths and decays exponentially whenever $\tau(G) = \exp(\Theta(N_V))$.
\Cref{ex:canonical-bipyramid-and-antiprism} isolates the three distinct obstructions: bipyramids $B_q$ obstruct the canonical finite-element-to-walk transfer, stacked antiprisms $A_L$ obstruct the $\Theta(N_V^{-1})$ mixing rate, and antiprism-tentacle triangulations $H_{n, s}$ demonstrate that bounded $\tau(G)$ is not necessary for $\Theta(N_V^{-1})$ mixing.
\end{Remark}

\begin{Example}[Sharpness trichotomy: bipyramids $B_q$, stacked antiprisms $A_L$, and tentacle triangulations $H_{n, s}$]\label{ex:canonical-bipyramid-and-antiprism}
We examine all three sharpness regimes for \Cref{thm:canonical-midsphere-ring-circumradius,thm:combinatorial-log-tau,thm:canonical-spectral-bounds}.
\begin{enumerate}
\item \emph{Unbounded-degree bipyramids $B_q$ ($q \ge 4$): obstruction to FEM-to-walk transfer.}
Let $B_q$ with $q \ge 4$ be the $q$-gonal bipyramid on $N_V = q + 2$ vertices with $3q$ edges, $2q$ triangular facets, and maximum degree $\delta_{\max} = q$.
Placing polar vertices $v_\pm := (0, 0, \pm \csc(\pi / q))$ and equatorial vertices
\[
v_j := \bigl(\sec(\pi / q)\cos(2\pi j / q),\; \sec(\pi / q)\sin(2\pi j / q),\; 0\bigr)
\]
for $0 \le j < q$ makes every edge tangent to $S^2(0, 1)$ at an interior point with $D_{qh}$-symmetric tangency centroid $0$.
Hence this polyhedron is $P_{\mathrm{can}}(B_q)$, with $t_{v_j} = \tan(\pi / q)$, $t_{v_\pm} = \cot(\pi / q)$, $R_{\mathrm{can}}(B_q) = \csc(\pi / q) \asymp N_V$, and $\tau(B_q) = \cot^2(\pi / q) \asymp N_V^2$.
The equitable equator--pole partition of $K_{\mathrm{RW}}(B_q)$ has eigenvalues $1$ and $-1/2$, the polar mode $f(v_\pm) = \pm 1, f(v_j) = 0$ has eigenvalue $0$, and the equatorial modes $f(v_\pm) = 0, f(v_j) = e^{2\pi i r j / q}$ ($1 \le r < q$) have eigenvalues $\frac{1}{2}\cos(2\pi r / q)$, so $\gamma(K_{\mathrm{RW}}(B_q)) = 1 - \frac{1}{2}\cos(2\pi / q) > 1/2$ for all $q \ge 4$.
By contrast, testing the polar mode with polar altitude $a_\pm = \sqrt{2 + \cot^2(\pi / q)}$ inside \Cref{lem:triangle-fem-identities,eq:canonical-delaunay-lb} yields
\[
\sin^2(\pi / q)
\le \lambda_1^{P_1, \mathrm{can}}(B_q)
\le \frac{6\sin^2(\pi / q)}{1 + \sin^2(\pi / q)}
= \Theta(N_V^{-2}).
\]
Thus unbounded degree leaves $K_{\mathrm{RW}}(B_q)$ rapidly mixing while driving the canonical $P_1$ eigenvalue to $\Theta(N_V^{-2})$; it follows that direct finite-element transfer to $K_{\mathrm{RW}}$ fails without degree control.
Note also that $R_{\mathrm{can}}(B_q) = \csc(\pi / q)$ shows that the bounded-degree circumradius function $R_{\max}(\delta_0)$ in \Cref{thm:canonical-midsphere-ring-circumradius}(3) must grow at least linearly in $\delta_0$.

\item \emph{Bounded-degree stacked triangular antiprisms $A_L$ ($L \ge 3$): obstruction to $\Theta(N_V^{-1})$ mixing.}
Let $A_L$ consist of $L$ triangular layers $V_\ell = \{v_{\ell, 0}, v_{\ell, 1}, v_{\ell, 2}\}$ for $0 \le \ell < L$, where each consecutive pair $(V_\ell, V_{\ell+1})$ is joined by an antiprism belt of six triangles, closed at top and bottom by $V_{L-1}$ and $V_0$.
Then $N_V = 3L$, $\abs{E(A_L)} = 9L - 6$, $n_{\mathcal{F}} = 6L - 4$, $\Delta(A_L) = L - 1$, and $\delta_{\max} = 6$, with $\deg_G = 4$ on $V_0 \cup V_{L-1}$ and $\deg_G = 6$ internally.
Under $\pi_{\mathrm{RW}}(v) = \deg_G(v) / (18L - 12)$, the layer coordinate $f(v_{\ell, j}) := \ell - \frac{L - 1}{2}$ has $\pi_{\mathrm{RW}}$-mean zero, Dirichlet sum $\sum_{uv \in E(A_L)} (f(u) - f(v))^2 = 6(L - 1)$, and degree-weighted variance
\begin{equation}\label{eq:antiprism-deg-var}
\begin{split}
\sum_{v \in V(A_L)} \deg_G(v)\, f(v)^2
&= 18\sum_{\ell=0}^{L-1}\bigl(\ell - \tfrac{L - 1}{2}\bigr)^2 - 3(L - 1)^2 \\
&= \tfrac{3}{2}(L - 1)(L^2 - L + 2),
\end{split}
\end{equation}
implying $\gamma(K_{\mathrm{RW}}(A_L)) \le 4 / (L^2 - L + 2) = O(N_V^{-2})$.
Combining this upper bound with the Diaconis--Stroock estimate $(\abs{E}\Delta)^{-1}$ of \Cref{rem:diaconis-stroock-comparison} establishes $\gamma(K_{\mathrm{RW}}(A_L)) = \Theta(N_V^{-2})$, obstructing $\Theta(N_V^{-1})$ mixing despite $\delta_{\max} = 6$.
As proved algebraically over $\mathbf{Q}(\sqrt{2}, \sqrt{3})$ in \Cref{prop:canonical-AL-witness}, $P_{\mathrm{can}}(A_L)$ has bounded circumradius $R_{\mathrm{can}}(A_L) \in \{\sqrt{2}, 2\}$ and exponential distortion
\[
\log\tau(A_L) = (L - 1)\log(\sqrt{3} + \sqrt{2}) - O(1) = \Theta(L),
\]
matching both bounds of \Cref{thm:combinatorial-log-tau} (with $\nu_3(A_L) = L$ and $\Delta(A_L) = L - 1$).
Because $\delta_{\max} = 6$ and $R_{\mathrm{can}}(A_L) \le 2$, \Cref{eq:canonical-conformal-poincare} holds with the uniform constant $c_{\mathrm{conf}}(6, 2) > 0$ for all $L \ge 3$, isolating the exponential Radon--Nikodym blow-up $\pi_{\mathrm{RW}} / \mu_{\mathrm{conf}} \asymp (N_V t_\ell^2)^{-1}$ near the end caps $\ell \in \{0, L - 1\}$.

\item \emph{Antiprism-tentacle triangulations $H_{n, s}$: bounded $\tau(G)$ is not necessary for $\Theta(N_V^{-1})$ mixing.}
For $n \ge 2$, subdividing each triangular facet of the unit regular octahedron $\beta_3 \subset B^3(0, 1)$ into $n^2$ congruent equilateral triangles produces an intrinsic $\Delta$-complex $\mathcal{T}_n$ whose $1$-skeleton $H_n$ is a planar $3$-connected triangulation on $N_0 = 4n^2 + 2$ vertices with $\abs{E(H_n)} = 12n^2$, $\Delta(H_n) = 2n$, and $\delta_{\max}(H_n) = 6$.
Here $m_{\mathrm{bar}}^{\mathcal{T}_n} = \pi_{\mathrm{RW}}^{H_n}$ and $\mathcal{E}_{P_1}^{\mathcal{T}_n}(f) = 2n^2\,\mathcal{E}_{\mathrm{RW}}^{H_n}(f)$, so \Cref{lem:planar-slice-diameter,eq:prop-cot} imply $\gamma(K_{\mathrm{RW}}(H_n)) \ge 1 / (8n^2)$.
Splicing $s \ge 2$ nested triangular antiprism layers $V_r = \{v_{r, 0}, v_{r, 1}, v_{r, 2}\}$ ($1 \le r \le s$) inside one facet $T_0 = (u_0, u_1, u_2)$ of $H_n$ while keeping $E(H_n)$ yields a planar $3$-connected triangulation $H_{n, s}$ on $N_V = N_0 + 3s$ vertices with $\delta_{\max}(H_{n, s}) = 8$.

For any $f \colon V(H_{n, s}) \to \R$ with $\pi_{\mathrm{RW}}^{H_n}$-mean $\bar{f}_0$, the degree bound $\deg_{H_{n, s}} \le \frac{3}{2}\deg_{H_n}$ on $V(H_n)$ controls the base variance sum by $12n^2 \sum_{xy \in E(H_n)}(f(x) - f(y))^2$.
Meanwhile, Jensen's inequality with $\Delta(H_n) = 2n$ and Cauchy--Schwarz along the three edge-disjoint paths $u_j = v_{0, j}, \dots, v_{s, j}$ ($j = 0, 1, 2$) imply
\[
\bigl(f(u_j) - \bar{f}_0\bigr)^2
\le 2n\sum_{xy \in E(H_n)}\bigl(f(x) - f(y)\bigr)^2
\]
and
\begin{align*}
&12\sum_{j=0}^2\sum_{r=1}^s\bigl(f(v_{r, j}) - f(u_j)\bigr)^2 \\
&\qquad \le 12 s^2\sum_{xy \in E(H_{n, s}) \setminus E(H_n)}\bigl(f(x) - f(y)\bigr)^2.
\end{align*}
Combining these bounds via $(a + b)^2 \le 2 a^2 + 2 b^2$ establishes, for all $2 \le s \le n$,
\[
\frac{1}{84 n^2}
\le \frac{1}{12n^2 + 72 n s}
\le \gamma\bigl(K_{\mathrm{RW}}(H_{n, s})\bigr)
\le \frac{64}{3 N_V},
\]
so $\gamma(K_{\mathrm{RW}}(H_{n, s})) = \Theta(N_V^{-1})$.
On the other hand, the $s + 1$ pairwise vertex-disjoint nested triangles $T_0, V_1, \dots, V_s$ satisfy $\nu_3(H_{n, s}) \ge s + 1 \ge 3$.
Applying \Cref{eq:log-tau-depth-lb} at $\ell = 3$ directly furnishes
\[
\tau(H_{n, s})^2
\ge \frac{3}{7 N_V - 8}\left(\frac{7}{3}\right)^{\lfloor s / 2 \rfloor}.
\]
Choosing $s = \lceil \alpha\log N_0 \rceil$ with large $\alpha > 2 / \log(7 / 3)$ produces arbitrarily fast polynomial growth of $\tau(H_{n, s})$, while the simple random walk keeps $\gamma(K_{\mathrm{RW}}(H_{n, s})) =\allowbreak \Theta(N_V^{-1})$.
At $s = n$, $\Delta(H_{n, n}) = \Theta(\sqrt{N_V})$, so \Cref{eq:log-tau-depth-lb,eq:log-tau-diameter-ub} jointly establish the matching stretched-exponential law $\log\tau(H_{n, n}) = \Theta(\sqrt{N_V})$.
\end{enumerate}
\end{Example}

\begin{figure}[p]
\centering
\includegraphics[width=0.96\textwidth]{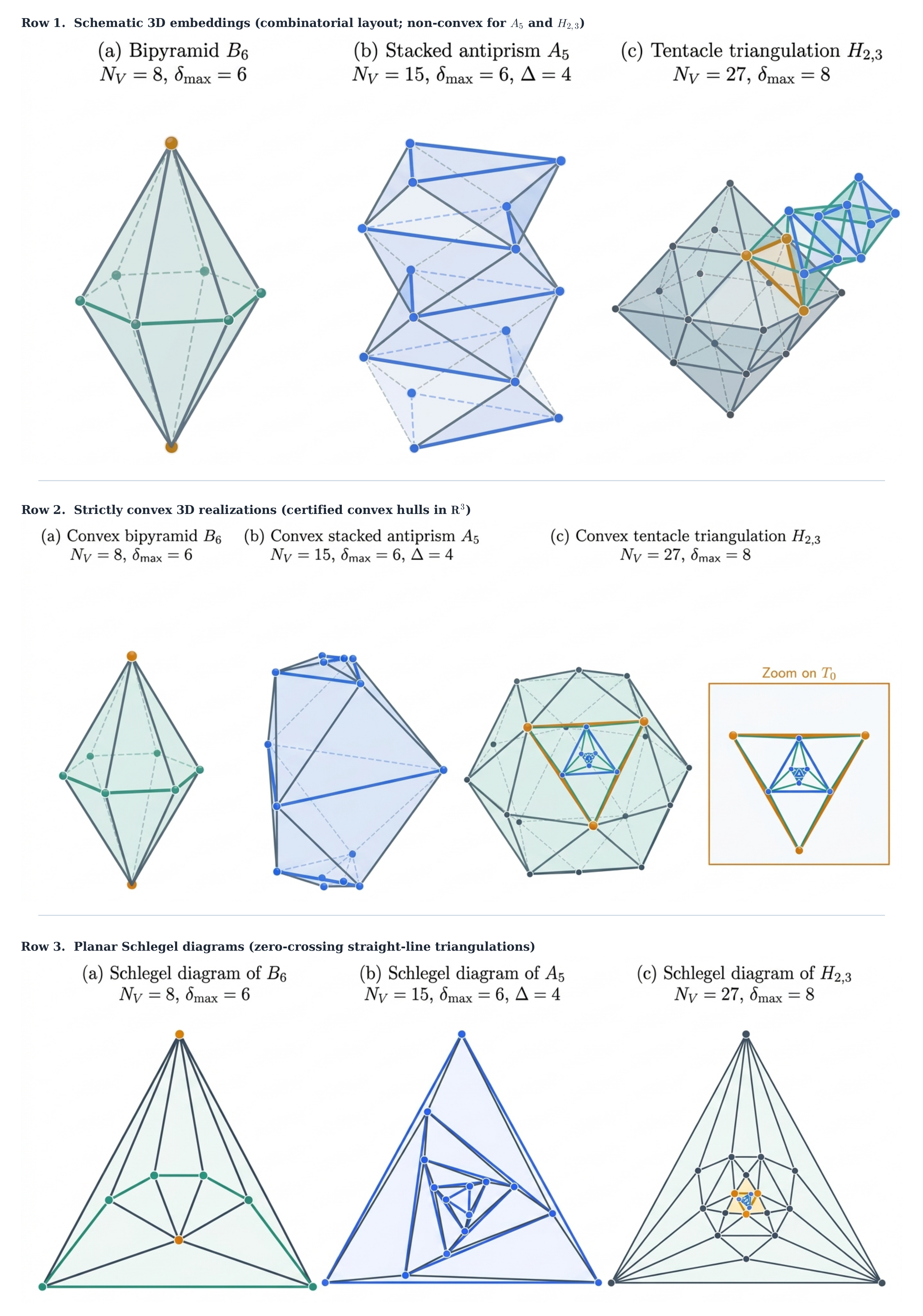}
\caption{Three representations of the families $B_6$, $A_5$, and $H_{2, 3}$ from \Cref{ex:canonical-bipyramid-and-antiprism}: schematic combinatorial 3D embeddings (top), strictly convex 3D polytope realizations with an inset magnifying $T_0$ (middle), and planar Schlegel diagrams (bottom).}
\label{fig:example1-comparison}
\end{figure}

\section{Exact canonical realizations and acute geodesic subdivisions}\label{sec:exact-realizations}

We now construct explicit canonical midsphere realizations with exact algebraic or Krawczyk interval certificates for all stacked triangular antiprisms $A_L$ (\Cref{subsec:exact-AL}) and the first three geodesic icosahedra $I_1, I_2, I_3$ (\Cref{subsec:exact-Ik}).
We then prove uniform strict acuteness of all dyadic geodesic icosahedra $I_k$, in contrast to geodesic octahedra $O_k$ (\Cref{subsec:icosahedron-acuteness}).

\subsection{Exact canonical realization $P_{\mathrm{can}}(A_L)$ over $\mathbf{Q}(\sqrt{2}, \sqrt{3})$}\label{subsec:exact-AL}

\begin{Proposition}[Exact algebraic realization of $P_{\mathrm{can}}(A_L)$]\label{prop:canonical-AL-witness}
Fix an integer $L \ge 3$ and set $u_* := \log(\sqrt{3} + \sqrt{2})$ and $d_* := 2 u_* = \operatorname{arccosh}(5)$.
Then $\cosh u_* = \sqrt{3}$, $\sinh u_* = \sqrt{2}$, $\cosh d_* = 5$, and $\sinh d_* = 2\sqrt{6}$.
For each layer $0 \le \ell \le L - 1$ and index $j \in \{0, 1, 2\}$, define
\[
u_\ell := \bigl(2\ell - (L - 1)\bigr) u_*,
\qquad
z_\ell := \tanh u_\ell,
\qquad
r_\ell := 2\operatorname{sech} u_\ell,
\]
azimuths $\theta_{\ell, j} := \frac{\pi}{3}(\ell \bmod 2) + \frac{2\pi j}{3}$, and vertices
\[
v_{\ell, j} := \bigl(r_\ell \cos\theta_{\ell, j},\; r_\ell \sin\theta_{\ell, j},\; z_\ell\bigr) \in \mathbf{Q}(\sqrt{2}, \sqrt{3})^3.
\]
Then the convex hull $P_L := \conv\{v_{\ell, j} : 0 \le \ell < L,\, 0 \le j \le 2\} \subset \R^3$ satisfies:
\begin{enumerate}
\item Every vertex $v_{\ell, j}$ lies on the oblate ellipsoid $\frac{1}{4}(x^2 + y^2) + z^2 = 1$ with tangent length $t_\ell = \sqrt{3}\operatorname{sech} u_\ell \in \mathbf{Q}(\sqrt{2}, \sqrt{3})$.
\item $P_L$ has exact face lattice $A_L$, all $9L - 6$ edges are tangent to $S^2(0, 1)$ at strict interior points, and the tangency centroid $\sum_{e \in E(A_L)} p_e$ vanishes.
Hence $P_L$ is the unique centered canonical realization $P_{\mathrm{can}}(A_L)$.
\item For even $L \ge 4$, one has $R_{\mathrm{can}}(A_L) = \sqrt{2}$ and
\[
\tau(A_L)
= \frac{\cosh\bigl((L - 1) u_*\bigr)}{\sqrt{3}}
= \frac{(\sqrt{3} + \sqrt{2})^{L - 1} + (\sqrt{3} - \sqrt{2})^{L - 1}}{2\sqrt{3}}.
\]
For odd $L \ge 3$, one has $R_{\mathrm{can}}(A_L) = 2$ and $\tau(A_L) = \cosh\bigl((L - 1) u_*\bigr)$, with $\tau(A_3) = 5$.
\end{enumerate}
\end{Proposition}

\begin{proof}
Because $e^{u_\ell} = (\sqrt{3} + \sqrt{2})^{2\ell - (L - 1)} \in \mathbf{Q}(\sqrt{2}, \sqrt{3})$ and $\cos\theta_{\ell, j}, \sin\theta_{\ell, j} \in \mathbf{Q}(\sqrt{3})$, every coordinate of $v_{\ell, j}$ lies in $\mathbf{Q}(\sqrt{2}, \sqrt{3})$.
Directly $\frac{1}{4} r_\ell^2 + z_\ell^2 = \operatorname{sech}^2 u_\ell + \tanh^2 u_\ell = 1$ and $\norm{v_{\ell, j}}_2^2 = 4\operatorname{sech}^2 u_\ell + \tanh^2 u_\ell = 1 + 3\operatorname{sech}^2 u_\ell$, proving Part~(1).

For Part~(2), recall that two points $a, b \in \R^3$ outside $B^3(0, 1)$ with $t_a := \sqrt{\norm{a}_2^2 - 1}$ and $t_b := \sqrt{\norm{b}_2^2 - 1}$ have segment $[a, b]$ tangent to $S^2(0, 1)$ at an interior point $p_{ab} = (t_b a + t_a b) / (t_a + t_b)$ if and only if $\inner{a, b} = 1 - t_a t_b$.

On any intra-layer edge $(v_{\ell, j}, v_{\ell, j+1})$, the azimuth difference is $2\pi / 3$, so
\[
\inner{v_{\ell, j}, v_{\ell, j+1}}
= -\frac{1}{2} r_\ell^2 + z_\ell^2
= \tanh^2 u_\ell - 2\operatorname{sech}^2 u_\ell
= 1 - 3\operatorname{sech}^2 u_\ell
= 1 - t_\ell^2.
\]
On any inter-layer edge joining layer $\ell$ to layer $\ell + 1$, the azimuth difference is $\pm \pi / 3$ and $u_{\ell+1} - u_\ell = d_*$ obeys $\cosh u_\ell \cosh u_{\ell+1} - \sinh u_\ell \sinh u_{\ell+1} = \cosh d_* = 5$.
Therefore
\[
\begin{aligned}
\inner{v_{\ell, j}, v_{\ell+1, j'}}
&= \frac{1}{2} r_\ell r_{\ell+1} + z_\ell z_{\ell+1}
= \frac{2 + \sinh u_\ell \sinh u_{\ell+1}}{\cosh u_\ell \cosh u_{\ell+1}} \\
&= 1 - 3\operatorname{sech} u_\ell \operatorname{sech} u_{\ell+1}
= 1 - t_\ell t_{\ell+1}.
\end{aligned}
\]
Thus all $9L - 6$ edges of $A_L$ touch $S^2(0, 1)$ at strict interior points.

To certify the exact face structure and outer convexity of $P_L$, observe first that $z_\ell = \tanh u_\ell$ increases strictly with $\ell$, so the horizontal planes $z = z_{L-1}$ and $z = z_0$ strictly support the top and bottom triangular caps $V_{L-1}$ and $V_0$.
For an upward lateral triangle $F = (v_{\ell, 0}, v_{\ell, 1}, v_{\ell+1, 0})$ (rotating around the $z$-axis so $v_{\ell, 0}, v_{\ell, 1}$ sit at azimuths $0, 2\pi / 3$ and $v_{\ell+1, 0}$ sits at $\pi / 3$), define the vector $n_F \in \mathbf{Q}(\sqrt{2}, \sqrt{3})^3$ by
\[
n_F := \frac{1}{2\sqrt{6}\cosh u_\ell + 3\sinh u_\ell}\Bigl(\sqrt{6},\; 3\sqrt{2},\; 2\sqrt{6}\sinh u_\ell + 3\cosh u_\ell\Bigr).
\]
Its denominator $D(u_\ell) := 2\sqrt{6}\cosh u_\ell + 3\sinh u_\ell$ is strictly positive because $2\sqrt{6} = \sqrt{24} > 3$.
For any vertex $v_{\ell', j'}$ with layer offset $k := \ell' - \ell \in \mathbf{Z}$ and azimuth offset $\delta := \theta_{\ell', j'} - \pi / 3$, we have $\sqrt{6}\cos(\pi / 3 + \delta) + 3\sqrt{2}\sin(\pi / 3 + \delta) = 2\sqrt{6}\cos\delta$.
Applying the hyperbolic addition identities $\cosh u_\ell \cosh u_{\ell'} - \sinh u_\ell \sinh u_{\ell'} = \cosh(k d_*)$ and $\sinh u_\ell \cosh u_{\ell'} - \cosh u_\ell \sinh u_{\ell'} = -\sinh(k d_*)$ establishes
\begin{equation}\label{eq:AL-supporting-margin}
\cosh u_{\ell'}\bigl(1 - \inner{n_F, v_{\ell', j'}}\bigr)
= \frac{2\sqrt{6}\cosh(k d_*) - 3\sinh(k d_*) - 4\sqrt{6}\cos\delta}{2\sqrt{6}\cosh u_\ell + 3\sinh u_\ell}.
\end{equation}
Denote the numerator of \Cref{eq:AL-supporting-margin} by $N(k, \delta)$.
We verify strict positivity off $V(F)$ across all layer offsets $k$:
\begin{enumerate}
\item At $k = 0$, $\delta \in \{\pm \pi / 3, \pi\}$, so $N(0, \delta) = 2\sqrt{6}(1 - 2\cos\delta)$ vanishes on $\{v_{\ell, 0}, v_{\ell, 1}\}$ and equals $6\sqrt{6} > 0$ at $v_{\ell, 2}$.
\item At $k = 1$, $\cosh d_* = 5$, $\sinh d_* = 2\sqrt{6}$, and $\delta \in \{0, \pm 2\pi / 3\}$, so $N(1, \delta) = 4\sqrt{6}(1 - \cos\delta)$ vanishes at $v_{\ell+1, 0}$ and equals $6\sqrt{6} > 0$ at $\{v_{\ell+1, 1}, v_{\ell+1, 2}\}$.
\item For $k \ge 2$, the function $t \mapsto 2\sqrt{6}\cosh t - 3\sinh t$ increases strictly for $\tanh t > 3 / (2\sqrt{6})$, and $\tanh d_* = 2\sqrt{6} / 5 > 3 / (2\sqrt{6})$.
Using $\cosh(2 d_*) = 49$ and $\sinh(2 d_*) = 20\sqrt{6}$, we obtain
\[
N(k, \delta) \ge 98\sqrt{6} - 60\sqrt{6} - 4\sqrt{6} = 34\sqrt{6} > 0.
\]
\item For $k \le -1$, $\sinh(k d_*) < 0$ implies
\[
N(k, \delta) \ge 10\sqrt{6} + 6\sqrt{6} - 4\sqrt{6} = 12\sqrt{6} > 0.
\]
\end{enumerate}
Thus $n_F$ strictly supports $F$.
Write $R_z(\phi)$ for rotation around the $z$-axis by angle $\phi$, and set $\phi_L := \frac{\pi}{3}((L - 1) \bmod 2)$.
The $C_3$ rotation $R_z(2\pi / 3)$ and the vertical orientation-reversing isometry $(x, y, z) \mapsto (R_z(\phi_L)(x, y),\, -z)$, which maps layer $\ell$ to layer $L - 1 - \ell$, certify every lateral triangle of $A_L$.
These same two isometries force $\sum_{e \in E(A_L)} p_e = 0$, so Springborn's uniqueness theorem \cite{Springborn:05} identifies $P_L = P_{\mathrm{can}}(A_L)$.

Finally, for Part~(3), $t_\ell = \sqrt{3}\operatorname{sech} u_\ell$ is minimized at the end layers $\abs{u_\ell} = (L - 1) u_*$ and maximized at $\abs{u_\ell} = 0$ for odd $L$ (where $t_{\max} = \sqrt{3}$, $R_{\mathrm{can}} = 2$) and at $\abs{u_\ell} = u_*$ for even $L$ (where $\cosh u_* = \sqrt{3}$, $t_{\max} = 1$, $R_{\mathrm{can}} = \sqrt{2}$).
\end{proof}

\Cref{tab:antiprism-distortion} lists exact circumradii, distortion values, and random-walk spectral gaps for $P_{\mathrm{can}}(A_L)$, illustrating \Cref{thm:combinatorial-log-tau} and \Cref{ex:canonical-bipyramid-and-antiprism}(2).

\begin{table}[!htbp]
\centering
\caption{Canonical midsphere circumradius $R_{\mathrm{can}}(A_L)$, exact packing distortion $\tau(A_L)$ from \Cref{prop:canonical-AL-witness}, and random-walk spectral gap $\gamma(K_{\mathrm{RW}}(A_L))$ on stacked triangular antiprisms $A_L$ ($N_V = 3L$, $\delta_{\max} = 6$, $\Delta = L - 1$).}
\label{tab:antiprism-distortion}
\footnotesize
\renewcommand{\arraystretch}{0.95}
\setlength{\tabcolsep}{6pt}
\begin{tabular}{@{}rrrrrr@{}}
\toprule
$L$ & $N_V$ & $R_{\mathrm{can}}(A_L)$ & $\tau(A_L)$ & $\gamma(K_{\mathrm{RW}}(A_L))$ & $N_V^2 \gamma(K_{\mathrm{RW}}(A_L))$ \\
\midrule
$3$ & $9$ & $2$ & $5$ & $4.8000 \times 10^{-1}$ & $38.88$ \\
$4$ & $12$ & $\sqrt{2} \approx 1.4142$ & $9$ & $2.7129 \times 10^{-1}$ & $39.07$ \\
$8$ & $24$ & $\sqrt{2} \approx 1.4142$ & $881$ & $6.0171 \times 10^{-2}$ & $34.66$ \\
$16$ & $48$ & $\sqrt{2} \approx 1.4142$ & $8{,}459{,}361$ & $1.3942 \times 10^{-2}$ & $32.12$ \\
$32$ & $96$ & $\sqrt{2} \approx 1.4142$ & $7.7994 \times 10^{14}$ & $3.3481 \times 10^{-3}$ & $30.86$ \\
$64$ & $192$ & $\sqrt{2} \approx 1.4142$ & $6.6299 \times 10^{30}$ & $8.2002 \times 10^{-4}$ & $30.23$ \\
\bottomrule
\end{tabular}
\end{table}

\subsection{Exact $P_{\mathrm{can}}(I_1)$ over $\mathbf{Q}(\sqrt{5})$ and interval-certified $P_{\mathrm{can}}(I_2), P_{\mathrm{can}}(I_3)$}\label{subsec:exact-Ik}

Let $I_k$ ($k \ge 0$) denote the $k$-th dyadic geodesic icosahedron obtained by $k$ spherical midpoint subdivisions of the regular icosahedron $I_0$ inscribed in $S^2$ (\Cref{lem:geodesic-icosahedron-acuteness}).
We first record the exact closed-form canonical realization of $G(I_1)$ over $\mathbf{Q}(\sqrt{5})$.

\begin{Proposition}[Exact closed-form canonical realization $P_{\mathrm{can}}(I_1)$]\label{prop:canonical-I1-witness}
Let $U = \{u_1, \dots, u_{12}\} \subset S^2$ be the unit vertices of the regular icosahedron $I_0$, where adjacent vertices satisfy $\inner{u_i, u_j} = 1 / \sqrt{5} = \cos(2\alpha)$ with $\alpha = \frac{1}{2}\arccos(1 / \sqrt{5})$ and $\tan\alpha = \phi^{-1}$ for $\phi := (1 + \sqrt{5}) / 2$.
Let $W = \{w_e : e \in E(I_0)\} \subset S^2$ be the $30$ unit edge midpoints $w_{ij} := (u_i + u_j) / \norm{u_i + u_j}_2$ of $I_0$, and define
\begin{align}\label{eq:canonical-I1-radii}
R_2 &:= \sec\!\left(\frac{\pi}{10}\right) = \sqrt{\frac{8}{5 + \sqrt{5}}} \approx 1.051462, \\
R_1 &:= \sec\!\left(\alpha - \frac{\pi}{10}\right)
= \frac{R_2 \cos\alpha - \sqrt{R_2^2 \cos^2\alpha - R_2^2(1 - R_2^2 \sin^2\alpha)}}{1 - R_2^2 \sin^2\alpha}.\nonumber
\end{align}
Then $R_1 \approx 1.029361$ and $P_{\mathrm{can}}(I_1) := \conv(R_1 U \cup R_2 W) \subset \R^3$ is the unique centered canonical realization of $G(I_1)$ at $r_{\mathrm{mid}} = 1$, with tangent lengths $t_{w_e} = \tan(\pi / 10) = \sqrt{1 - 2 / \sqrt{5}} \approx 0.324920$,
\[
t_{u_i} = \tan\!\left(\alpha - \frac{\pi}{10}\right) = \frac{\phi^{-1} - t_{w_e}}{1 + \phi^{-1} t_{w_e}} \approx 0.244097,
\]
and packing distortion $\tau(I_1) = t_{w_e} / t_{u_i} \approx 1.331110$.
All $80$ triangular facets are strictly acute: the $20$ central $W$--$W$--$W$ facets are equilateral of area $A_{\mathrm{cent}} = \sqrt{3}\,t_{w_e}^2 \approx 0.182857$ and altitude $\sqrt{3}\,t_{w_e} \approx 0.562777$, while the $60$ corner $U$--$W$--$W$ facets are isosceles of area $A_{\mathrm{corn}} = t_{w_e}\sqrt{(t_{u_i} + 2 t_{w_e})\,t_{u_i}} \approx 0.151779$, base altitude $a_{\min} = \sqrt{(t_{u_i} + 2 t_{w_e})\,t_{u_i}} \approx 0.467126$, and maximum interior angle $\approx 69.64^\circ$.
Moreover, the canonical degree-conditioning ratio obeys
\[
M_{\mathrm{deg}}^{\mathrm{can}}\bigl(P_{\mathrm{can}}(I_1)\bigr)
= \frac{2 t_{w_e}^2 + (t_{u_i} + t_{w_e})^2}{(t_{u_i} + 2 t_{w_e})\,t_{u_i}\,t_{w_e}^2}
\approx 23.220547.
\]
\end{Proposition}

\begin{proof}
For $w_{ij}, w_{ik} \in W$ sharing a face $(u_i, u_j, u_k)$ of $I_0$, $\inner{u_i, u_j} = 1 / \sqrt{5}$ implies $\norm{u_i + u_j}_2^2 = 2(1 + 1 / \sqrt{5}) = 4\cos^2\alpha$ and $\inner{u_i + u_j, u_i + u_k} = 1 + 3 / \sqrt{5}$, so $\inner{w_{ij}, w_{ik}} = (1 + \sqrt{5}) / 4 = \cos(\pi / 5)$ and $[R_2 w_{ij}, R_2 w_{ik}]$ touches $S^2(0, 1)$ at $p_e := \frac{1}{2} R_2(w_{ij} + w_{ik})$.
On $[R_1 u_i, R_2 w_{ij}]$ in $\Pi_{ij} := \mathrm{span}(u_i, u_j)$, $\cos\alpha = \sqrt{(5 + \sqrt{5}) / 10} < \cos(\pi / 10)$ implies $\alpha \in (\pi / 10, \pi / 4)$ and $\tan\alpha = \phi^{-1}$.
Rotating $w_{ij}$ toward $u_i$ in $\Pi_{ij}$ by $\pi / 10$ produces $p_e \in \Pi_{ij}$ with $\inner{p_e, R_2 w_{ij}} = R_2 \cos(\pi / 10) = 1$ and $\inner{p_e, R_1 u_i} = R_1 \cos(\alpha - \pi / 10) = 1$.
Rationalizing $\cos(\alpha - \pi / 10) = (\cos\alpha + \sin\alpha\sqrt{R_2^2 - 1}) / R_2$ establishes \Cref{eq:canonical-I1-radii}, and $I_h$-symmetry forces $\sum_{e \in E} p_e = 0$.

For outer convexity, each central triangle $(R_2 w_{ij}, R_2 w_{jk}, R_2 w_{ki})$ has outward normal $s_{ijk} := u_i + u_j + u_k$ obeying
\[
\inner{s_{ijk}, R_1 u_i} < \frac{R_2}{\cos\alpha}\!\left(1 + \frac{2}{\sqrt{5}}\right) = \inner{s_{ijk}, R_2 w_{ij}}.
\]
Across $[R_1 u_i, R_2 w_{ij}]$, reflection in $\Pi_{ij}$ places $q_{k\ell} := \frac{1}{2} R_2(w_{ik} + w_{i\ell})$ in $\Pi_{ij}$; because the radius-$\pi / 10$ caps around $w_{ij}$ and $w_{ik}$ meet only outside $\Pi_{ij}$, we obtain $\inner{p_e, q_{k\ell}} < 1 = \inner{p_e, R_1 u_i} = \inner{p_e, R_2 w_{ij}}$, so Springborn's uniqueness theorem \cite{Springborn:05} identifies $P_{\mathrm{can}}(I_1)$.
Heron's formula establishes $A_{\mathrm{cent}}$, $A_{\mathrm{corn}}$, and the altitudes.
By \Cref{eq:routed-conductances}, the facet stiffness traces are $S_{\mathrm{cent}} = \sqrt{3}$ and $S_{\mathrm{corn}} = (2 t_{w_e}^2 + (t_{u_i} + t_{w_e})^2) / (2 A_{\mathrm{corn}})$, so the degree ratio at $u_i$ exceeds that at $w_e$:
\[
\frac{2 S_{\mathrm{corn}}}{A_{\mathrm{corn}}} \approx 23.220547
> \frac{2(S_{\mathrm{cent}} + 2 S_{\mathrm{corn}})}{A_{\mathrm{cent}} + 2 A_{\mathrm{corn}}} \approx 21.612970,
\]
completing the proof.
\end{proof}

For higher subdivisions $I_2$ and $I_3$, $I_h$-equivariant reduction replaces the full tangency system by a small square polynomial system that we certify rigorously with $50$-digit Krawczyk interval arithmetic.

\begin{Proposition}[Interval certification of $P_{\mathrm{can}}(I_2)$ and $P_{\mathrm{can}}(I_3)$]\label{prop:canonical-I2-I3-interval}
Under the full icosahedral symmetry group $I_h$ (order $120$), the $I_h$-invariant vertex configurations of $G(I_k)$ have $d_k$ scalar parameters subject to $d_k$ edge-orbit quartic tangency equations
\[
F_e(x) := \norm{v_a(x)}_2^2\,\norm{v_b(x)}_2^2 - \inner{v_a(x), v_b(x)}^2 - \norm{v_b(x) - v_a(x)}_2^2 = 0,
\]
with $d_2 = 6$ ($4$ vertex orbits, $5$ face orbits) for $I_2$ and $d_3 = 20$ ($10$ vertex orbits, $15$ face orbits) for $I_3$.
Using $50$-digit outward-rounded interval arithmetic around a Newton approximate root $\hat{x}_k$ on the closed box $B_k := \hat{x}_k + [-10^{-30}, 10^{-30}]^{d_k}$, the Krawczyk operator contracts strictly into $B_k$:
\begin{itemize}
\item For $P_{\mathrm{can}}(I_2)$ ($N_V = 162$, $\abs{E} = 480$, $n_{\mathcal{F}} = 320$), one has
\[
\begin{aligned}
\norm{J(\hat{x}_2)^{-1} F(\hat{x}_2)}_\infty &< 5.3 \times 10^{-48}, \\
\norm{I - J(\hat{x}_2)^{-1} J(B_2)}_\infty &< 4.1 \times 10^{-27} < 1.
\end{aligned}
\]
\item For $P_{\mathrm{can}}(I_3)$ ($N_V = 642$, $\abs{E} = 1920$, $n_{\mathcal{F}} = 1280$), one has
\[
\begin{aligned}
\norm{J(\hat{x}_3)^{-1} F(\hat{x}_3)}_\infty &< 1.1 \times 10^{-46}, \\
\norm{I - J(\hat{x}_3)^{-1} J(B_3)}_\infty &< 1.2 \times 10^{-25} < 1.
\end{aligned}
\]
\end{itemize}
Every point in $B_k$ satisfies strict interior tangency $\inner{v_a, v_b} <\allowbreak \min(\norm{v_a}_2^2,\allowbreak \norm{v_b}_2^2)$ on all edge orbits, strict outer supporting-hyperplane margins on all face orbits, vanishing centroid $\sum_e p_e = 0$ by $I_h$-symmetry, and strict facet acuteness, certifying the enclosures in \Cref{tab:canonical-ico-summary}.
\end{Proposition}

\begin{table}[!htbp]
\centering
\caption{Certified canonical midsphere parameters for $P_{\mathrm{can}}(I_1)$ (exact over $\mathbf{Q}(\sqrt{5})$) and $P_{\mathrm{can}}(I_2), P_{\mathrm{can}}(I_3)$ (Krawczyk interval-certified to error $< 10^{-14}$ in \Cref{prop:canonical-I2-I3-interval}).}
\label{tab:canonical-ico-summary}
\scriptsize
\renewcommand{\arraystretch}{0.95}
\setlength{\tabcolsep}{4pt}
\begin{tabular}{@{}lrrrrrrr@{}}
\toprule
Polyhedron & $N_V$ & $R_{\mathrm{can}}$ & $t_{\min}$ & $t_{\max}$ & $\tau$ & Max angle & $\gamma(K_{\mathrm{RW}})$ \\
\midrule
$P_{\mathrm{can}}(I_1)$ & $42$ & $1.05146222$ & $0.24409717$ & $0.32491970$ & $1.33110971$ & $69.64^\circ$ & $0.17004$ \\
$P_{\mathrm{can}}(I_2)$ & $162$ & $1.01247269$ & $0.10458318$ & $0.15843277$ & $1.51489727$ & $71.55^\circ$ & $0.04463$ \\
$P_{\mathrm{can}}(I_3)$ & $642$ & $1.00314967$ & $0.04534670$ & $0.07943083$ & $1.75163422$ & $71.91^\circ$ & $0.01129$ \\
\bottomrule
\end{tabular}
\end{table}

\begin{Remark}[Conformal cone scaling along $P_{\mathrm{can}}(I_k)$]\label{rem:icosahedron-conformal-cone}
The certified ratios shown in \Cref{tab:canonical-ico-summary}, $\tau(I_2) / \tau(I_1) \approx 1.138$ and $\tau(I_3) / \tau(I_2) \approx 1.156$ sit close to $2^{1/5} \approx 1.149$.
Heuristically, the twelve degree-$5$ vertices of $I_k$ act as discrete conformal cone points of total angle $5\pi / 3$ in an otherwise flat hexagonal lattice, suggesting slow power-law distortion $\tau(I_k) \asymp N_V^{1/10}$ well inside the moderate-distortion regime $\tau \ll N_V^{1/6}$ of \Cref{rem:diaconis-stroock-comparison}.
\end{Remark}

\subsection{Facet coincidence and uniform strict acuteness of $I_k$}\label{subsec:icosahedron-acuteness}

We also record the elementary recursive proof that every dyadic spherical subdivision $I_k$ of the regular icosahedron inscribed in $S^2$ has convex hull facets coinciding with the subdivided triangulation and uniformly bounded away from right angles.

\begin{Proposition}[Facet coincidence and strict acuteness of $I_k$]\label{lem:geodesic-icosahedron-acuteness}
For each $k \ge 0$, let $(V_k, \mathcal{T}_k)$ be obtained from the regular icosahedron $I_0$ inscribed in $S^2$ by $k$ dyadic spherical midpoint subdivisions, replacing each $(a, b, c) \in \mathcal{T}_{k-1}$ by $(a, m_{ab}, m_{ca})$, $(b, m_{bc}, m_{ab})$, $(c, m_{ca}, m_{bc})$, and $(m_{ab}, m_{bc}, m_{ca})$ with $m_{xy} := (x + y) / \norm{x + y}_2 \in S^2$.
Then $I_k := \conv(V_k) \subset \R^3$ has $V(I_k) = V_k$, facet set $\mathcal{F}(I_k) = \mathcal{T}_k$ of $20 \cdot 4^k$ triangles, edge-length ratio $\ell_{\max}(I_k) / \ell_{\min}(I_k) < 4 / 3$, and facet interior angles obeying $\cos\theta > 1 / 12 > 0$.
\end{Proposition}

\begin{proof}
Every $v \in V_k \subset S^2$ is exposed, so $V(I_k) = V_k$.
On any triangle $(a, b, c) \in \mathcal{T}_k$ with spherical side lengths $\alpha, \beta, \gamma \in (0, \pi / 2)$, set half-chords $s_\alpha := \sin(\alpha / 2) = \frac{1}{2}\norm{b - c}_2$ and $c_\alpha := \cos(\alpha / 2) = \frac{1}{2}\norm{b + c}_2$.
Because $\inner{b + c, c + a} = 2 c_\alpha^2 + 2 c_\beta^2 - 2 s_\gamma^2$, the midline $m_{bc} m_{ca}$ and halved edges satisfy
\[
s_{\mathrm{mid}}^2 = \frac{s_\gamma^2 - (c_\alpha - c_\beta)^2}{4 c_\alpha c_\beta},
\qquad
\sin\!\left(\frac{\alpha}{4}\right) = \frac{s_\alpha}{2\cos(\alpha / 4)}.
\]
At $k = 0$, $\ell_{\max} / \ell_{\min} = 1$ with $\alpha = \arccos(1 / \sqrt{5})$.
At $k = 1$, $S_1 = \sin(\pi / 10) = (\sqrt{5} - 1) / 4 < 0.31$, $s_1 = \sin(\frac{1}{4}\arccos(1 / \sqrt{5})) > 0.273$, and $\rho_1 := S_1 / s_1 < 1.131$.
For $j \ge 1$, the bound $\abs{c_\alpha - c_\beta} \le S_j^2 / (2\sqrt{1 - S_j^2})$ propagates half-chord brackets $s_j \le S_j$ with $\rho_j := S_j / s_j$ via
\[
S_{j+1} := \frac{S_j}{2\sqrt{1 - S_j^2}},
\qquad
s_{j+1} := \frac{1}{2} s_j \sqrt{1 - \frac{\rho_j^2 S_j^2}{4(1 - S_j^2)}}.
\]
Whenever $\rho_j \le 4 / 3$, we have $S_{j+1} \le 0.54\, S_j$ and $\rho_{j+1} \le \rho_j (1 - \frac{13}{9} S_j^2)^{-1/2}$.
Combining $(1 - u)^{-1/2} \le e^{3u / 5}$ on $[0, 0.14]$ with $\sum_{j=1}^\infty \frac{13}{9} S_j^2 < 0.197$ yields $\rho_k \le 1.131\,e^{0.119} < 1.28 < 4 / 3$ for all $k \ge 1$.
By the law of cosines, every facet angle obeys $\cos\theta > (2 - 16 / 9) / (8 / 3) = 1 / 12 > 0$.

For any adjacent pair $(p, q, r), (p, q, s) \in \mathcal{T}_k$ sharing edge $pq$, define $L_2(x) := \inner{p \times q, x}$ (oriented so $L_2(r) > 0 > L_2(s)$) and $L_1(x) := \inner{p + q, x} - (1 + \inner{p, q})$.
Strict acuteness implies $-L_1(r) > 0$ and $-L_1(s) > 0$, so the linear functional $\Phi_{pqr}(x) := -L_2(r) L_1(x) + L_1(r) L_2(x)$ vanishes on $\{p, q, r\}$, satisfies $\Phi_{pqr}(0) > 0$, and obeys $\Phi_{pqr}(s) > 0$.
Thus every dihedral angle of the polyhedral surface $\mathcal{T}_k$ is strictly convex.
Because $\mathcal{T}_k$ is a closed triangulated sphere enclosing $0$, local convexity across every edge implies global convexity of the bounded region enclosed by $\mathcal{T}_k$, proving $\mathcal{F}(I_k) = \mathcal{T}_k$.
\end{proof}

\begin{Remark}[Contrast with dyadic geodesic octahedra $O_k$]\label{rem:octahedron-subdivision-degeneration}
Unlike the icosahedral family $I_k$, dyadic spherical midpoint subdivisions $O_k$ of the regular octahedron $\beta_3$ do not maintain a uniform acuteness bound as $k \to \infty$.
At the six degree-$4$ octahedral vertices, the four incident triangles project into the tangent plane as four quadrants meeting at $90^\circ$, driving the maximal facet angles of $O_k$ monotonically upward to $81.58^\circ$, $87.82^\circ$, $89.45^\circ$, $89.86^\circ$, and $89.97^\circ$ for $k = 1, \dots, 5$.
Thus each finite $O_k$ has strictly acute facets, yet $\min \cos\theta \to 0$ as $k \to \infty$ and no uniform lower bound $\cos\theta > c > 0$ holds along the family.
\end{Remark}

\section{Intrinsic boundary diameters of regular polytopes}\label{sec:intrinsic-diameters}

\begin{figure}[!htbp]
\centering
\includegraphics[width=0.40\textwidth]{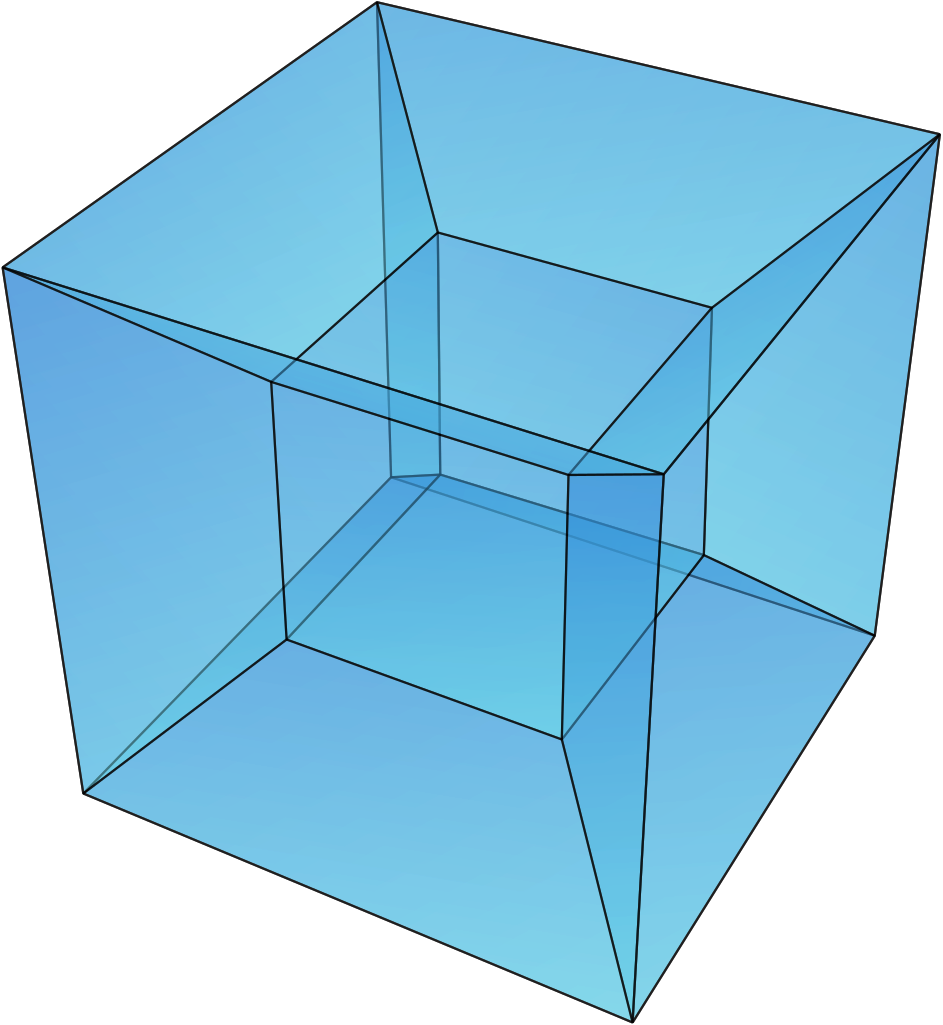}
\caption{Schlegel projection of the $4$-dimensional hypercube $Q_4$ ($N_V = 16$, $n_{\mathcal{F}} = 8$, $\Delta = 4$), whose exact intrinsic boundary diameter $D_{\partial Q_4} = \sqrt{6}$ strictly exceeds its Euclidean diameter $\diam_{\R^4}(Q_4) = 2$.}
\label{fig:hypercube}
\end{figure}

The intrinsic boundary diameter $D_{\partial P}$ governs the continuum spectral bound \Cref{eq:continuum-alexandrov-gap} and is bounded above for every convex $d$-polytope by $\pi R_{\mathrm{out}}(P)$ in \Cref{lem:planar-slice-diameter}.
In this short section we collect exact intrinsic boundary diameters and unfolding brackets for the three infinite families of regular convex polytopes: hypercubes $Q_d = [0, 1]^d$ (\Cref{fig:hypercube}), cross-polytopes $\beta_d = \conv\{\pm e_1, \dots, \pm e_d\}$, and unit-edge simplices $T_d$.

\begin{Theorem}[Intrinsic boundary diameters of $Q_d$, $\beta_d$, and $T_d$]\label{thm:regular-intrinsic-diameters}
For every ambient dimension $d \ge 3$, the following intrinsic boundary diameter formulas and brackets hold:
\begin{enumerate}
\item \emph{Hypercubes $Q_d = [0, 1]^d$.}
Every $d \ge 3$ satisfies the exact identity
\begin{equation}\label{eq:diam-Qd}
D_{\partial Q_d} = D_V(Q_d) = \sqrt{d + 2},
\end{equation}
attained between opposite vertices $0$ and $\mathbf{1} = (1, \dots, 1)$.

\item \emph{Regular cross-polytopes $\beta_d = \conv\{\pm e_1, \dots, \pm e_d\}$.}
Every $d \ge 3$ satisfies $D_V(\beta_d) = 2\sqrt{d / (d - 1)}$ and
\begin{equation}\label{eq:diam-betad}
2\sqrt{\frac{d}{d - 1}} \le D_{\partial \beta_d} \le 2\sqrt{2},
\end{equation}
and in dimension $d = 3$ the exact value is $D_{\partial \beta_3} = D_V(\beta_3) = \sqrt{6}$.

\item \emph{Unit-edge regular simplices $T_d$.}
Every $d \ge 3$ satisfies
\begin{equation}\label{eq:diam-Td}
\max\!\left\{1,\; \frac{d + 1}{\sqrt{2d(d - 1)}}\right\}
\le D_{\partial T_d}
\le \sqrt{\frac{2d}{d - 1}},
\end{equation}
and in dimension $d = 3$ the exact value is $D_{\partial T_3} = 2 / \sqrt{3}$.
\end{enumerate}
\end{Theorem}

\begin{proof}
For Part~(1), write $F_{i, \varepsilon} := \{x \in Q_d : x_i = \varepsilon\}$ ($1 \le i \le d$, $\varepsilon \in \{0, 1\}$) and set $A_\varepsilon := \bigcup_{i=1}^d F_{i, \varepsilon}$.
Because $\partial Q_d = A_0 \cup A_1$ is a union of closed sets with $0 \in A_0 \setminus A_1$ and $\mathbf{1} \in A_1 \setminus A_0$, every continuous curve in $\partial Q_d$ from $0$ to $\mathbf{1}$ meets $A_0 \cap A_1$ at some point $z$ having $z_i = 0$ and $z_j = 1$ for distinct indices $i \neq j$.
By Minkowski's inequality in $\R^{d-1}$, the curve length is at least
\[
\begin{aligned}
\norm{z - 0}_2 + \norm{\mathbf{1} - z}_2
&= \sqrt{1 + \sum_{k \neq i, j} z_k^2} + \sqrt{1 + \sum_{k \neq i, j} (1 - z_k)^2} \\
&\ge \sqrt{2^2 + \sum_{k \neq i, j} 1^2}
= \sqrt{d + 2},
\end{aligned}
\]
proving $D_{\partial Q_d} \ge d_{\partial Q_d}(0, \mathbf{1}) \ge \sqrt{d + 2}$.

Conversely, fix arbitrary points $x, y \in \partial Q_d$.
If $x$ and $y$ lie on a common facet $F_{i, \varepsilon}$, convexity implies $d_{\partial Q_d}(x, y) = \norm{x - y}_2 \le \sqrt{d - 1} < \sqrt{d + 2}$.
If $x$ and $y$ lie on perpendicular facets, hypercube symmetry reduces to $x \in F_{1, 0}$ and $y \in F_{2, 0}$.
Unfolding $F_{1, 0} \cup F_{2, 0}$ across $\{z \in Q_d : z_1 = z_2 = 0\}$ onto $[-1, 1] \times [0, 1]^{d-2}$ yields
\[
d_{\partial Q_d}(x, y)
\le \sqrt{(x_2 + y_1)^2 + \sum_{k=3}^d (x_k - y_k)^2}
\le \sqrt{4 + (d - 2)}
= \sqrt{d + 2}.
\]
If $x \in F_{1, 0}$ and $y \in F_{1, 1}$ lie on opposite facets, set $\delta_k := \abs{x_k - y_k}$ and $s_j := \min(x_j + y_j, 2 - x_j - y_j) \in [0, 1]$ for $2 \le j \le d$, so $\delta_j \le s_j$.
Unfolding $F_{1, 0} \cup F_{j, 0} \cup F_{1, 1}$ across $F_{j, 0}$ onto $[-1, 2] \times [0, 1]^{d-2}$ maps $x$ to $(-x_j, (x_k)_{k \neq 1, j})$ and $y$ to $(1 + y_j, (y_k)_{k \neq 1, j})$, while unfolding across $F_{j, 1}$ produces horizontal shift $3 - x_j - y_j$.
The shorter of the two unfolded segments stays inside $F_{1, 0} \cup F_{j, 0} \cup F_{j, 1} \cup F_{1, 1}$ and has squared length $(1 + s_j)^2 + \sum_{k \neq 1, j} \delta_k^2$.
Averaging over $j \in \{2, \dots, d\}$, we obtain
\[
\begin{aligned}
d_{\partial Q_d}(x, y)^2
&\le \frac{1}{d - 1}\sum_{j=2}^d \left((1 + s_j)^2 + \sum_{k \neq 1, j} \delta_k^2\right) \\
&= \frac{1}{d - 1}\sum_{j=2}^d \bigl(1 + 2 s_j + s_j^2 + (d - 2)\delta_j^2\bigr) \\
&\le \frac{1}{d - 1}\sum_{j=2}^d \bigl(1 + 2 s_j + (d - 1) s_j^2\bigr)
\le d + 2,
\end{aligned}
\]
proving \Cref{eq:diam-Qd}.

For Part~(2), every boundary curve from $e_1$ to $-e_1$ on $\partial \beta_d$ meets the equatorial slice $\{z_1 = 0\} \cap \partial \beta_d$ at a point $p$ with $\sum_{j=2}^d \abs{p_j} = 1$, hence $\sum_{j=2}^d p_j^2 \ge (d - 1)^{-1}$ and $\norm{e_1 - p}_2 + \norm{p + e_1}_2 \ge 2\sqrt{d / (d - 1)}$, with equality via $\frac{1}{d - 1}\sum_{j=2}^d e_j$.
Because non-antipodal vertices of $\beta_d$ share an edge of length $\sqrt{2}$, we obtain $D_V(\beta_d) = 2\sqrt{d / (d - 1)}$.
To prove $D_{\partial \beta_d} \le 2\sqrt{2}$ for arbitrary $x, y \in \partial \beta_d$, suppose first that $\varepsilon x_k \ge 0$ and $\varepsilon y_k \ge 0$ for some $k \in \{1, \dots, d\}$ and $\varepsilon \in \{\pm 1\}$.
Then $\varepsilon e_k$ belongs to facets containing $x$ and $y$, implying $d_{\partial \beta_d}(x, y) \le \norm{x - \varepsilon e_k}_2 + \norm{y - \varepsilon e_k}_2 \le 2\sqrt{2}$.
Otherwise $x$ and $y$ lie in opposite orthants; by hyperoctahedral symmetry take $x, u := -y$ in the standard $(d - 1)$-simplex $\{z \in [0, 1]^d : \sum_{j=1}^d z_j = 1\}$ and select $k$ with $x_k \ge u_k$.
Then $\norm{x - e_k}_2 \le \sqrt{2}(1 - x_k)$.
Unfolding the facet of $-u$ across $\{z_k = 0\}$ into the adjacent facet containing $e_k$ maps $e_k$ to $\hat{e}_k := \frac{2}{d - 1}\sum_{j \neq k} e_j - e_k$ in $u$-coordinates.
Along $(1 - s)\hat{e}_k + s u$, the $k$-th coordinate vanishes at $s = (1 + u_k)^{-1} \in [1 / 2, 1]$, where every $j \neq k$ has non-negative coordinate $(u_j + 2 u_k / (d - 1)) / (1 + u_k)$, so $[\hat{e}_k, u]$ crosses $\{z_k = 0\}$ inside the two unfolded facets.
Maximizing the convex function 
$$\norm{u - \hat{e}_k}_2^2 = (1 + u_k)^2 + \sum_{j \neq k}(u_j - \frac{2}{d - 1})^2,$$
 at fixed $u_k$ at a single nonzero coordinate $u_{j_0} = 1 - u_k$ yields 
 $$\norm{u - \hat{e}_k}_2^2 \le 2 + 2 u_k^2 + \frac{4 u_k}{d - 1} \le 2(1 + u_k)^2$$
 for all $d \ge 3$.
Therefore 
$$d_{\partial \beta_d}(x, -u) \le \sqrt{2}(1 - x_k) + \sqrt{2}(1 + u_k) \le 2\sqrt{2},$$ establishing \Cref{eq:diam-betad}.

At $d = 3$, label the eight triangular facets of $\beta_3$ by sign vectors $\varepsilon = (\varepsilon_1, \varepsilon_2, \varepsilon_3) \in \{+, -\}^3$ via $F_\varepsilon := \conv\{\varepsilon_1 e_1, \varepsilon_2 e_2, \varepsilon_3 e_3\}$.
By octahedral symmetry, take $x \in F_{(+, +, +)}$ and $y \in F_\varepsilon$, where $\varepsilon$ has $r \in \{0, 1, 2, 3\}$ negative signs.
\begin{enumerate}
\item When $r = 0$, $\norm{x - y}_2 \le \sqrt{2}$; when $r = 1$, the two adjacent equilateral facets unfold onto a convex planar rhombus of diameter $\sqrt{6}$.
\item When $r = 2$, the two $3$-triangle fans around the shared vertex unfold onto convex half-hexagons whose averaged squared distance is convex on $F_{(+, +, +)} \times F_\varepsilon$ with values in $\{0, 2, 5, 6\}$ at all nine vertex pairs.
\item When $r = 3$, averaging squared distances over all six $4$-triangle convex parallelograms equals $6$ at every vertex pair, proving $D_{\partial \beta_3} = \sqrt{6}$.
\end{enumerate}

For Part~(3), realize the unit-edge regular $d$-simplex as 
\[
T_d := \left\{ z \in [0, \infty)^{d+1} : \sum_{i=0}^d z_i = 1 / \sqrt{2}\right\} \subset \R^{d+1},
\]
 with facets $F_i := \{z \in T_d : z_i = 0\}$.
For the lower bound, $D_V(T_d) = 1$, while any boundary curve from vertex $v_0 := (1 / \sqrt{2}, 0, \dots, 0)$ to the opposite facet barycenter $b_0 := \frac{1}{d\sqrt{2}}(0, 1, \dots, 1) \in F_0$ meets some ridge $R_{0j} := F_0 \cap F_j$ ($j \ge 1$) at a point $p$.
Unfolding $F_j$ across $R_{0j}$ into $\aff(F_0)$ maps $v_0$ isometrically to $\hat{v}_0$ with $\sqrt{2}\,\hat{v}_0$ having $0$ at coordinate $0$, $-1$ at coordinate $j$, and $2 / (d - 1)$ at every remaining coordinate.
We conclude 
\[
\norm{v_0 - p}_2 + \norm{p - b_0}_2
= \norm{\hat{v}_0 - p}_2 + \norm{p - b_0}_2
\ge \norm{\hat{v}_0 - b_0}_2
= \frac{d + 1}{\sqrt{2d(d - 1)}}.
\]
To obtain the upper bound, fix an arbitrary pair $x, y \in \partial T_d$.
If $x$ and $y$ share a facet $F_i$, convexity implies $d_{\partial T_d}(x, y) = \norm{x - y}_2 \le 1$.
Otherwise assume $x \in F_0$ and $y \in F_1$ with $x_1 + y_0 > 0$.
Unfolding $F_1$ across $R_{01} = F_0 \cap F_1$ into $\aff(F_0)$ maps $y$ isometrically to $\hat{y}$ given by
\[
\sqrt{2}\,\hat{y} := \Bigl(0,\; -y_0,\; y_2 + \frac{2 y_0}{d - 1},\; \dots,\; y_d + \frac{2 y_0}{d - 1}\Bigr).
\]
At $s = x_1 / (x_1 + y_0) \in (0, 1]$, $(1 - s) x + s\hat{y}$ has zero $0$-th and $1$-st coordinates and non-negative remaining coordinates, so $[x, \hat{y}]$ crosses $R_{01}$ inside $F_0 \cup F_1$.
By convexity of $(x, y) \mapsto \norm{x - \hat{y}}_2^2$ on $F_0 \times F_1$, its maximum occurs at a vertex pair in $V(F_0) \times V(F_1)$, where $\norm{u - \hat{w}}_2^2 \in \{0, 1, 2d / (d - 1)\}$, establishing \Cref{eq:diam-Td}.
Finally, at $d = 3$, folding $\conv\{0, 2 u_1, 2 u_2\}$ over the unit equilateral lattice $\Lambda_1 = \mathbf{Z} u_1 \oplus \mathbf{Z} u_2 \subset \R^2$ identifies $\partial T_3$ isometrically with $\R^2 / \Gamma$ under $\Gamma = \{z \mapsto \pm z + w : w \in 2\Lambda_1\}$.
Because $2\Lambda_1$ has covering radius $2 / \sqrt{3}$, every pair $[x], [y] \in \partial T_3$ satisfies
\[
d_{\partial T_3}\bigl([x], [y]\bigr)
\le \min_{w \in 2\Lambda_1} \norm{(x - y) - w}_2
\le \frac{2}{\sqrt{3}},
\]
attained between $[0]$ and $[\frac{2}{3}(u_1 + u_2)]$, proving $D_{\partial T_3} = 2 / \sqrt{3}$.
\end{proof}

\begin{Remark}[Unfolding literature and open higher-dimensional diameters]\label{rem:open-intrinsic-diameters}
In dimension $d = 3$, the cube intrinsic diameter $D_{\partial Q_3} = \sqrt{5}$ is classical folklore, and computing shortest paths and intrinsic diameters on convex $3$-polytopes is treated extensively via source and star unfoldings in Alexandrov \cite{Alexandrov:05}, Agarwal, Aronov, O'Rourke, and Schevon \cite{Agarwal-Aronov-ORourke-Schevon:97}, and Demaine and O'Rourke \cite{Demaine-ORourke:07}.
For $d \ge 4$, \Cref{thm:regular-intrinsic-diameters}(1) resolves $D_{\partial Q_d} = \sqrt{d + 2}$ completely, whereas the exact values of $D_{\partial \beta_d}$ and $D_{\partial T_d}$ remain open; in particular, it is open whether $D_{\partial \beta_d} = D_V(\beta_d) = 2\sqrt{d / (d - 1)}$ holds for all $d \ge 4$ as it does at $d = 3$.
\end{Remark}

\section{Relations to circle packings and polytope expansion}\label{sec:literature-open}

We situate \Cref{thm:canonical-midsphere-ring-circumradius,thm:combinatorial-log-tau,thm:canonical-spectral-bounds,thm:regular-intrinsic-diameters} within three active lines of research in discrete and computational geometry.

\subsection{Circle packings, Ring Lemma, and spectral uniformization}
Rodin and Sullivan \cite{Rodin-Sullivan:87} introduced the Ring Lemma to prove Thurston's conjecture on circle-packing convergence; see Stephenson \cite{Stephenson:05} for a comprehensive exposition.
Hansen \cite{Hansen:88} characterized the sharp Euclidean Ring Lemma constant via a recurrence, and Aharonov \cite{Aharonov:97} derived its closed form $(F_{2k - 3} - 1)^{-1}$ for a $k$-ring around a disk.
In \Cref{lem:explicit-horocycle-ring,thm:canonical-midsphere-ring-circumradius}, combining a Cayley transform with this sharp constant produces explicit spherical Ring-Lemma bounds.
Paired with Springborn's centering \cite{Springborn:05}, these bounds prove unconditionally that $\delta_{\max} \le \delta_0$ implies a uniform circumradius bound $R_{\mathrm{can}}(G) \le R_{\max}(\delta_0)$ for every planar $3$-connected triangulation.

On the spectral side, Spielman and Teng \cite{Spielman-Teng:07} used centered spherical circle packings to prove an $O(\delta_{\max} / N_V)$ upper bound on the first non-zero Laplacian eigenvalue of planar graphs.
Kelner \cite{Kelner:06} extended this circle-packing method to compact Riemann surfaces, proving an $O((g + 1)\delta_{\max} / N_V)$ bound for graphs of genus $g$.
Kelner, Lee, Price, and Teng \cite{Kelner-Lee-Price-Teng:11} subsequently developed a metric uniformization framework using conformal vertex weights to bound higher Laplacian eigenvalues on planar, bounded-genus, and minor-excluded graphs.
For planar $3$-connected triangulations, \Cref{thm:combinatorial-log-tau,thm:canonical-spectral-bounds} complement these upper bounds in the polyhedral setting.
The canonical midsphere provides a canonical conformal measure $\mu_{\mathrm{conf}}(\{v\}) \propto t_v^2$ satisfying the explicit bounded-degree Poincar\'e inequality in \Cref{eq:canonical-conformal-poincare}.
Moreover, \Cref{thm:combinatorial-log-tau} lower-bounds $\log\tau(G)$ from graph combinatorics via the nested-cycle conformal modulus $\mathcal{M}_{\mathrm{nest}}(G)$.
Finally, \Cref{eq:canonical-tau-rw-lb} quantifies how packing distortion degrades the simple random-walk spectral gap relative to the canonical-path bound of Diaconis and Stroock \cite{Diaconis-Stroock:91}.

\subsection{Discrete Laplace--Beltrami operators and polyhedral approximations}
In discrete differential geometry, Dziuk \cite{Dziuk:88} introduced conforming $P_1$ finite elements for the surface Laplace--Beltrami operator, and Pinkall and Polthier \cite{Pinkall-Polthier:93} formulated the cotangent Dirichlet energy.
Hildebrandt, Polthier, and Wardetzky \cite{Hildebrandt-Polthier-Wardetzky:06} analyzed metric and geometric convergence of polyhedral surface approximations, and Bobenko and Springborn \cite{Bobenko-Springborn:07} constructed the intrinsic Delaunay Laplacian with non-negative edge weights.
In the smooth setting, Chavel \cite{Chavel:84} develops continuum Riemannian eigenvalue theory, while Kanai \cite{Kanai:85} and Mantuano \cite{Mantuano:05} relate manifold geometry and spectra to discrete nets.
For convex polytopes, Alexandrov boundary curvature \cite{Buyalo:76, Burago-Burago-Ivanov:01, Alexandrov:05} provides sharp continuum spectral lower bounds \cite{Qian-Zhang-Zhu:13, Cavalletti-Mondino:17}.
\Cref{prop:surface-spectral-transfer} transfers these continuum bounds directly to the vertex set of $\partial P_{\mathrm{can}}(G)$ without adding auxiliary vertices.
In \Cref{lem:geodesic-icosahedron-acuteness}, uniform strict acuteness of the inscribed geodesic icosahedra $I_k$ ensures that the facial triangulation itself remains strictly intrinsic Delaunay at all refinement levels.
By contrast, the asymptotic $90^\circ$ degeneration of the inscribed geodesic octahedra $O_k$ in \Cref{rem:octahedron-subdivision-degeneration} highlights the subtlety of subdivision geometry near degree-$4$ vertices.

\subsection{Expansion and diameter of polytopal graphs}
Classical diameter questions for polytopal skeletons, motivated by Dantzig's simplex method \cite{Dantzig:63} and Klee--Minty cubes \cite{Klee-Minty:72}, have led to higher-dimensional diameter bounds via sub-determinants \cite{Bonifas:14}, shadow-simplex cone curvature \cite{Dadush-Hahnle:16}, slack Schr\"odinger operators \cite{Narayanan-Shah-Srivastava:24}, Gaussian concentration on random polytopes \cite{Bonnet:26}, and prismatoid counterexamples \cite{Santos:12}.
In the present paper the combinatorial diameter $\Delta(G)$ enters directly into our three-dimensional estimates.
In \Cref{thm:combinatorial-log-tau}(2), $\Delta(G)$ controls $\log\tau(G)$ from above under bounded degree.
In \Cref{rem:diaconis-stroock-comparison} it sets the crossover $\tau(G) \ll \Delta^{1/3}$ at which \Cref{thm:canonical-spectral-bounds}(2) improves on canonical-path bounds.
Moreover, in arbitrary dimensions $d \ge 3$, \Cref{thm:regular-intrinsic-diameters} studies the companion intrinsic boundary diameter $D_{\partial P}$.

In parallel, edge expansion of $0/1$-polytope skeletons in the Mihail--Vazirani setting \cite{Mihail:89} has been proved for several combinatorial classes by Kaibel \cite{Kaibel:04}, for random $0/1$-polytopes by Leroux and Rademacher \cite{Leroux-Rademacher:24}, and for matroid base polytopes by Anari, Liu, Oveis~Gharan, and Vinzant \cite{Anari-Liu-OveisGharan-Vinzant:24}.
In dimension $d = 3$, planar separator and circle-packing bounds \cite{Spielman-Teng:07} exclude bounded-degree expanders unconditionally; \Cref{thm:canonical-spectral-bounds}(2)--(3) supplies the complementary positive picture, showing that bounded packing distortion achieves the optimal planar gap $\Theta(N_V^{-1})$ and that every bounded-degree triangulation satisfies an unconditional conformal Poincar\'e inequality.
In dimensions $d \ge 4$, whether bounded-degree $1$-skeletons of convex $d$-polytopes can form an expander family remains an open question of Kalai \cite{Kalai:04}.

%
%
%
%
%

\providecommand{\bysame}{\leavevmode\hbox to3em{\hrulefill}\thinspace}


\begin{thebibliography}{99}

\bibitem{Agarwal-Aronov-ORourke-Schevon:97}
P. K. Agarwal, B. Aronov, J. O'Rourke, and C. A. Schevon, {\it Star unfolding of a polytope with applications}, SIAM J. Comput. 26 (1997), no.~6, 1689--1713, \href{https://doi.org/10.1137/S0097539793253371}{doi:10.1137/\allowbreak S0097539793253371}.

\bibitem{Aharonov:97}
D. Aharonov, {\it The sharp constant in the ring lemma}, Complex Variables Theory Appl. 33 (1997), no.~1--4, 27--31, \href{https://doi.org/10.1080/17476939708815003}{doi:10.1080/\allowbreak 17476939708815003}.

\bibitem{Alexandrov:05}
A. D. Alexandrov, {\it Convex Polyhedra}, Springer Monographs in Mathematics, Springer-Verlag, Berlin, 2005, translated from the 1950 Russian edition by N.~S. Dairbekov, S.~S. Kutateladze, and A.~B. Sossinsky, \href{https://doi.org/10.1007/b137434}{doi:10.1007/\allowbreak b137434}.

\bibitem{Anari-Liu-OveisGharan-Vinzant:24}
N. Anari, K. Liu, S. Oveis Gharan, and C. Vinzant, {\it Log-concave polynomials II: high-dimensional walks and an FPRAS for counting bases of a matroid}, Ann. of Math. (2) 199 (2024), no.~1, 259--299, \href{https://doi.org/10.4007/annals.2024.199.1.4}{doi:10.4007/\allowbreak annals.\allowbreak 2024.\allowbreak 199.\allowbreak 1.4}.

\bibitem{Bobenko-Springborn:07}
A. I. Bobenko and B. A. Springborn, {\it A discrete Laplace--Beltrami operator for simplicial surfaces}, Discrete Comput. Geom. 38 (2007), no.~4, 740--756, \href{https://doi.org/10.1007/s00454-007-9006-1}{doi:10.1007/\allowbreak s00454-\allowbreak 007-\allowbreak 9006-\allowbreak 1}.

\bibitem{Bonifas:14}
N. Bonifas, M. Di Summa, F. Eisenbrand, N. H\"ahnle, and M. Niemeier, {\it On sub-determinants and the diameter of polyhedra}, Discrete Comput. Geom. 52 (2014), no.~1, 102--115, \href{https://doi.org/10.1007/s00454-014-9601-x}{doi:10.1007/\allowbreak s00454-\allowbreak 014-\allowbreak 9601-\allowbreak x}.

\bibitem{Bonnet:26}
G. Bonnet, D. Dadush, U. Grupel, S. Huiberts, and G. Livshyts, {\it Asymptotic bounds on the combinatorial diameter of random polytopes}, Discrete Comput. Geom. 75 (2026), 667--708, \href{https://doi.org/10.1007/s00454-025-00814-6}{doi:10.1007/\allowbreak s00454-\allowbreak 025-\allowbreak 00814-\allowbreak 6}.

\bibitem{Brightwell-Scheinerman:93}
G. R. Brightwell and E. R. Scheinerman, {\it Representations of planar graphs}, SIAM J. Discrete Math. 6 (1993), no.~2, 214--229, \href{https://doi.org/10.1137/0406016}{doi:10.1137/\allowbreak 0406016}.

\bibitem{Burago-Burago-Ivanov:01}
D. Burago, Yu. Burago, and S. Ivanov, {\it A Course in Metric Geometry}, Graduate Studies in Mathematics, vol.~33, American Mathematical Society, Providence, RI, 2001, \href{https://doi.org/10.1090/gsm/033}{doi:10.1090/\allowbreak gsm/\allowbreak 033}.

\bibitem{Burago-Zalgaller:88}
Yu. D. Burago and V. A. Zalgaller, {\it Geometric Inequalities}, Grundlehren der mathematischen Wissenschaften, vol.~285, Springer-Verlag, Berlin, 1988, \href{https://doi.org/10.1007/978-3-662-07441-1}{doi:10.1007/\allowbreak 978-\allowbreak 3-\allowbreak 662-\allowbreak 07441-\allowbreak 1}.

\bibitem{Buyalo:76}
S. V. Buyalo, {\it Shortest paths on convex hypersurfaces of a Riemannian space} (Russian), Zap. Nauchn. Sem. Leningrad. Otdel. Mat. Inst. Steklov. (LOMI) 66 (1976), 114--132, 207; English transl. in J. Soviet Math. 12 (1979), 73--85.

\bibitem{Cavalletti-Mondino:17}
F. Cavalletti and A. Mondino, {\it Sharp geometric and functional inequalities in metric measure spaces with lower Ricci curvature bounds}, Geom. Topol. 21 (2017), no.~1, 603--645, \href{https://doi.org/10.2140/gt.2017.21.603}{doi:10.2140/\allowbreak gt.\allowbreak 2017.\allowbreak 21.\allowbreak 603}.

\bibitem{Chavel:84}
I. Chavel, {\it Eigenvalues in Riemannian Geometry}, Pure and Applied Mathematics, vol.~115, Academic Press, Inc., Orlando, FL, 1984, ISBN~978-0-12-170640-1.

\bibitem{Chen-Padrol:17}
H. Chen and A. Padrol, {\it Scribability problems for polytopes}, European J. Combin. 64 (2017), 1--26, \href{https://doi.org/10.1016/j.ejc.2017.02.006}{doi:10.1016/\allowbreak j.ejc.\allowbreak 2017.\allowbreak 02.\allowbreak 006}.

\bibitem{Dadush-Hahnle:16}
D. Dadush and N. H\"ahnle, {\it On the shadow simplex method for curved polyhedra}, Discrete Comput. Geom. 56 (2016), no.~4, 882--909, \href{https://doi.org/10.1007/s00454-016-9793-3}{doi:10.1007/\allowbreak s00454-\allowbreak 016-\allowbreak 9793-\allowbreak 3}.

\bibitem{Dantzig:63}
G. B. Dantzig, {\it Linear Programming and Extensions}, Princeton University Press, Princeton, NJ, 1963.

\bibitem{DeLoera-Rambau-Santos:10}
J. A. De Loera, J. Rambau, and F. Santos, {\it Triangulations: Structures for Algorithms and Applications}, Algorithms and Computation in Mathematics, vol.~25, Springer, Berlin, 2010, \href{https://doi.org/10.1007/978-3-642-12971-1}{doi:10.1007/\allowbreak 978-\allowbreak 3-\allowbreak 642-\allowbreak 12971-\allowbreak 1}.

\bibitem{Demaine-ORourke:07}
E. D. Demaine and J. O'Rourke, {\it Geometric Folding Algorithms: Linkages, Origami, Polyhedra}, Cambridge University Press, Cambridge, 2007, \href{https://doi.org/10.1017/CBO9780511735172}{doi:10.1017/\allowbreak CBO9780511735172}.

\bibitem{Diaconis-Stroock:91}
P. Diaconis and D. Stroock, {\it Geometric bounds for eigenvalues of Markov chains}, Ann. Appl. Probab. 1 (1991), no.~1, 36--61, \href{https://doi.org/10.1214/aoap/1177005980}{doi:10.1214/\allowbreak aoap/\allowbreak 1177005980}.

\bibitem{Dziuk:88}
G. Dziuk, {\it Finite elements for the Beltrami operator on arbitrary surfaces}, in Partial Differential Equations and Calculus of Variations, Lecture Notes in Math., vol.~1357, Springer, Berlin, 1988, pp.~142--155, \href{https://doi.org/10.1007/BFb0082865}{doi:10.1007/\allowbreak BFb0082865}.

\bibitem{Eppstein-Kuperberg-Ziegler:03}
D. Eppstein, G. Kuperberg, and G. M. Ziegler, {\it Fat $4$-polytopes and fatter $3$-spheres}, in Discrete Geometry, Monogr. Textbooks Pure Appl. Math., vol.~253, Marcel Dekker, New York, 2003, pp.~239--265, arXiv:math/0204007.

\bibitem{Gigli-Kuwada-Ohta:13}
N. Gigli, K. Kuwada, and S. Ohta, {\it Heat flow on Alexandrov spaces}, Comm. Pure Appl. Math. 66 (2013), no.~3, 307--331, \href{https://doi.org/10.1002/cpa.21431}{doi:10.1002/\allowbreak cpa.\allowbreak 21431}, arXiv:1008.1319.

\bibitem{Hansen:88}
L. J. Hansen, {\it On the Rodin and Sullivan ring lemma}, Complex Variables Theory Appl. 10 (1988), no.~1, 23--30, \href{https://doi.org/10.1080/17476938808814284}{doi:10.1080/\allowbreak 17476938808814284}.

\bibitem{Hildebrandt-Polthier-Wardetzky:06}
K. Hildebrandt, K. Polthier, and M. Wardetzky, {\it On the convergence of metric and geometric properties of polyhedral surfaces}, Geom. Dedicata 123 (2006), 89--112, \href{https://doi.org/10.1007/s10711-006-9109-5}{doi:10.1007/\allowbreak s10711-\allowbreak 006-\allowbreak 9109-\allowbreak 5}.

\bibitem{Kaibel:04}
V. Kaibel, {\it On the expansion of graphs of $0/1$-polytopes}, in The Sharpest Cut: The Impact of Manfred Padberg and His Work (M. Gr\"otschel, ed.), MOS-SIAM Ser. Optim., vol.~4, SIAM, Philadelphia, PA, 2004, pp.~199--216, \href{https://doi.org/10.1137/1.9780898718805.ch13}{doi:10.1137/\allowbreak 1.9780898718805.\allowbreak ch13}.

\bibitem{Kalai:04}
G. Kalai, {\it Polytope skeletons and paths}, in Handbook of Discrete and Computational Geometry, 2nd ed. (J. E. Goodman and J. O'Rourke, eds.), Chapman \& Hall/CRC, Boca Raton, FL, 2004, ch.~20, pp.~455--476, ISBN~978-1-58488-301-2.

\bibitem{Kanai:85}
M. Kanai, {\it Rough isometries, and combinatorial approximations of geometries of noncompact Riemannian manifolds}, J. Math. Soc. Japan 37 (1985), no.~3, 391--413, \href{https://doi.org/10.2969/jmsj/03730391}{doi:10.2969/\allowbreak jmsj/\allowbreak 03730391}.

\bibitem{Kelner:06}
J. A. Kelner, {\it Spectral partitioning, eigenvalue bounds, and circle packings for graphs of bounded genus}, SIAM J. Comput. 35 (2006), no.~4, 882--902, \href{https://doi.org/10.1137/S0097539705447244}{doi:10.1137/\allowbreak S0097539705447244}.

\bibitem{Kelner-Lee-Price-Teng:11}
J. A. Kelner, J. R. Lee, G. N. Price, and S.-H. Teng, {\it Metric uniformization and spectral bounds for graphs}, Geom. Funct. Anal. 21 (2011), no.~5, 1117--1143, \href{https://doi.org/10.1007/s00039-011-0132-9}{doi:10.1007/\allowbreak s00039-\allowbreak 011-\allowbreak 0132-\allowbreak 9}.

\bibitem{Klee-Minty:72}
V. Klee and G. J. Minty, {\it How good is the simplex algorithm?}, in Inequalities, III (O. Shisha, ed.), Academic Press, New York, 1972, pp.~159--175.

\bibitem{Kuwae-Machigashira-Shioya:01}
K. Kuwae, Y. Machigashira, and T. Shioya, {\it Sobolev spaces, Laplacian, and heat kernel on Alexandrov spaces}, Math. Z. 238 (2001), no.~2, 269--316, \href{https://doi.org/10.1007/s002090100252}{doi:10.1007/\allowbreak s002090100252}.

\bibitem{Lee:97}
C. W. Lee, {\it Subdivisions and triangulations of polytopes}, in Handbook of Discrete and Computational Geometry (J. E. Goodman and J. O'Rourke, eds.), CRC Press, Boca Raton, FL, 1997, ch.~14, pp.~271--290.

\bibitem{Leroux-Rademacher:24}
B. Leroux and L. Rademacher, {\it Expansion of random $0/1$ polytopes}, Random Structures Algorithms 64 (2024), no.~2, 309--319, \href{https://doi.org/10.1002/rsa.21184}{doi:10.1002/\allowbreak rsa.\allowbreak 21184}.

\bibitem{Mantuano:05}
T. Mantuano, {\it Discretization of compact Riemannian manifolds applied to the spectrum of Laplacian}, Ann. Global Anal. Geom. 27 (2005), no.~1, 33--46, \href{https://doi.org/10.1007/s10455-005-5215-0}{doi:10.1007/\allowbreak s10455-\allowbreak 005-\allowbreak 5215-\allowbreak 0}.

\bibitem{Mihail:89}
M. Mihail, {\it Conductance and convergence of Markov chains: a combinatorial treatment of expanders}, in Proc. 30th Annual Symposium on Foundations of Computer Science (FOCS 1989), IEEE, 1989, pp.~526--531, \href{https://doi.org/10.1109/SFCS.1989.63529}{doi:10.1109/\allowbreak SFCS.\allowbreak 1989.\allowbreak 63529}.

\bibitem{Narayanan-Shah-Srivastava:24}
H. Narayanan, R. Shah, and N. Srivastava, {\it A spectral approach to polytope diameter}, Discrete Comput. Geom. 72 (2024), no.~4, 1647--1674, \href{https://doi.org/10.1007/s00454-024-00636-y}{doi:10.1007/\allowbreak s00454-\allowbreak 024-\allowbreak 00636-\allowbreak y}.

\bibitem{Osserman:78}
R. Osserman, {\it The isoperimetric inequality}, Bull. Amer. Math. Soc. 84 (1978), no.~6, 1182--1238, \href{https://doi.org/10.1090/S0002-9904-1978-14553-4}{doi:10.1090/\allowbreak S0002-\allowbreak 9904-\allowbreak 1978-\allowbreak 14553-\allowbreak 4}.

\bibitem{Petrunin:11}
A. Petrunin, {\it Alexandrov meets Lott--Villani--Sturm}, M\"unster J. Math. 4 (2011), 53--64, arXiv:1003.5948.

\bibitem{Pinkall-Polthier:93}
U. Pinkall and K. Polthier, {\it Computing discrete minimal surfaces and their conjugates}, Experiment. Math. 2 (1993), no.~1, 15--36, \href{https://doi.org/10.1080/10586458.1993.10504266}{doi:10.1080/\allowbreak 10586458.\allowbreak 1993.\allowbreak 10504266}.

\bibitem{Qian-Zhang-Zhu:13}
Z. Qian, H.-C. Zhang, and X.-P. Zhu, {\it Sharp spectral gap and Li--Yau's estimate on Alexandrov spaces}, Math. Z. 273 (2013), no.~3-4, 1175--1195, \href{https://doi.org/10.1007/s00209-012-1049-1}{doi:10.1007/\allowbreak s00209-\allowbreak 012-\allowbreak 1049-\allowbreak 1}.

\bibitem{Rodin-Sullivan:87}
B. Rodin and D. Sullivan, {\it The convergence of circle packings to the Riemann mapping}, J. Differential Geom. 26 (1987), no.~2, 349--360, \href{https://doi.org/10.4310/jdg/1214441375}{doi:10.4310/\allowbreak jdg/\allowbreak 1214441375}.

\bibitem{Santos:12}
F. Santos, {\it A counterexample to the Hirsch conjecture}, Ann. of Math. (2) 176 (2012), no.~1, 383--412, \href{https://doi.org/10.4007/annals.2012.176.1.7}{doi:10.4007/\allowbreak annals.\allowbreak 2012.\allowbreak 176.\allowbreak 1.7}.

\bibitem{Schlegel:1886}
V. Schlegel, {\it Projectionsmodelle der sechs regelm\"assigen vier-dimensionalen K\"orper und des vier-dimensionalen vierseitigen Prismas}, Waren, 1886; listed in Catalog mathematischer Modelle f\"ur den h\"oheren mathematischen Unterricht, Verlag Martin Schilling, Leipzig, pp.~31--34.

\bibitem{Schneider:14}
R. Schneider, {\it Convex Bodies: The Brunn--Minkowski Theory}, 2nd expanded ed., Encyclopedia of Mathematics and its Applications, vol.~151, Cambridge University Press, Cambridge, 2014, \href{https://doi.org/10.1017/CBO9781139003858}{doi:10.1017/\allowbreak CBO9781139003858}.

\bibitem{Schramm:92}
O. Schramm, {\it How to cage an egg}, Invent. Math. 107 (1992), no.~3, 543--560, \href{https://doi.org/10.1007/BF01231901}{doi:10.1007/\allowbreak BF01231901}.

\bibitem{Schulte:87}
E. Schulte, {\it Analogues of Steinitz's theorem about non-inscribable polytopes}, in Intuitive Geometry (Si\'ofok, 1985), Colloq. Math. Soc. J\'anos Bolyai, vol.~48, North-Holland, Amsterdam, 1987, pp.~503--516.

\bibitem{Spielman-Teng:07}
D. A. Spielman and S.-H. Teng, {\it Spectral partitioning works: planar graphs and finite element meshes}, Linear Algebra Appl. 421 (2007), no.~2-3, 284--305, \href{https://doi.org/10.1016/j.laa.2006.07.020}{doi:10.1016/\allowbreak j.laa.\allowbreak 2006.\allowbreak 07.\allowbreak 020}.

\bibitem{Springborn:05}
B. Springborn, {\it A unique representation of polyhedral types. Centering via M\"obius transformations}, Math. Z. 249 (2005), no.~3, 513--517, \href{https://doi.org/10.1007/s00209-004-0713-5}{doi:10.1007/\allowbreak s00209-\allowbreak 004-\allowbreak 0713-\allowbreak 5}.

\bibitem{Steinitz:1922}
E. Steinitz, {\it Polyeder und Raumeinteilungen}, in Encyklop\"adie der mathematischen Wissenschaften mit Einschluss ihrer Anwendungen, Band 3 (Geometrie), Teil 3AB12, B.~G.~Teubner, Leipzig, 1922, pp.~1--139.

\bibitem{Stephenson:05}
K. Stephenson, {\it Introduction to Circle Packing: The Theory of Discrete Analytic Functions}, Cambridge University Press, Cambridge, 2005, ISBN~978-0-521-82356-2.

\bibitem{Zhang-Zhu:10}
H.-C. Zhang and X.-P. Zhu, {\it Ricci curvature on Alexandrov spaces and rigidity theorems}, Comm. Anal. Geom. 18 (2010), no.~3, 503--553, \href{https://doi.org/10.4310/CAG.2010.v18.n3.a4}{doi:10.4310/\allowbreak CAG.\allowbreak 2010.\allowbreak v18.\allowbreak n3.\allowbreak a4}.

\bibitem{Ziegler:95}
G. M. Ziegler, {\it Lectures on Polytopes}, Graduate Texts in Mathematics, vol.~152, Springer-Verlag, New York, 1995, \href{https://doi.org/10.1007/978-1-4613-8431-1}{doi:10.1007/\allowbreak 978-\allowbreak 1-\allowbreak 4613-\allowbreak 8431-\allowbreak 1}.

\end{thebibliography}
\end{document}